%% file: main.tex
\documentclass[final,onefignum,onetabnum]{siamonline250211}

\input{ASFTV_shared}
\usepackage{microtype}
\usepackage{float}

\ifpdf
\hypersetup{
  pdftitle={Adaptive Spherical Framelet-TV Regularization on Nested Spherical Designs},
  pdfauthor={Sebastian Neumayer, Yuchen Xiao, and Xiaosheng Zhuang}
}
\fi

\begin{document}

\maketitle

\begin{abstract}
We propose an adaptive spherical framelet-total variation (ASFTV) model for image restoration on the sphere $\mathbb S^2$, which splits the unknown signal into a bandlimited component regularized by framelet sparsity and a geometric component regularized by total variation.
Moreover, we discretize the model on a nested hierarchy of spherical $T$-designs, whose polynomial exactness degree is chosen relative to the harmonic bandlimit to ensure discretization consistency.
The framelet penalty carries data-dependent weights built from the local cap-averaged wavelet energy, which gives spatially adaptive shrinkage on the sphere.
Based on the frozen-weight convex surrogate of this nonconvex model, we develop a joint primal-dual algorithm of Loris-Verhoeven type in which both priors act on the same residual at every iteration, and we establish the existence of minimizers of the surrogate and the convergence of the joint iteration.
Numerical experiments demonstrate the effectiveness of our approach for spherical denoising, inpainting, deblurring, and super-resolution of ETOPO data.
\end{abstract}



\section{Introduction}
\label{intro}

Image restoration can be formulated as an inverse problem \cite{engl1996regularization}.
We represent an image as a vector $\mathbf u\in\mathbb R^n$ by concatenating its columns. The goal is to recover an unknown image $\mathbf u$ from a noisy observation (or measurement) $\mathbf f\in\mathbb R^m$ defined by
\begin{equation}
\label{prob}
\mathbf f = \mathbf A \mathbf u+ \boldsymbol \nu,
\end{equation}
where $\boldsymbol \nu$ is additive noise, and $\mathbf A\in\mathbb R^{m\times n}$ is a linear operator (not invertible in general) such as the identity for image denoising, a projection in image inpainting, a convolution for image deblurring/deconvolution, and a partial Radon/Fourier transform for CT/MR imaging.
Typically, $\mathbf A$ has a large or infinite condition number or even a nontrivial null space $\operatorname{ker}(\mathbf A)$, so that multiple solutions can satisfy $\mathbf f = \mathbf A \mathbf u$.
Thus, directly solving \eqref{prob} without further restrictions on $\mathbf u$ usually leads to undesirable solutions.
A common remedy is to impose additional structure on $\mathbf u$ via variational regularization \cite{scherzer2009variational}.
Throughout this work, we adopt the restoration model
\begin{equation}
\label{eq:var}
\min_{\mathbf u\in\mathbb{R}^n} \frac12\|\mathbf A \mathbf u-\mathbf f\|_2^2 + \mu\mathcal R(\mathbf u),
\end{equation}
with regularization parameter  $\mu>0$, where the quadratic data fidelity corresponds to additive Gaussian noise, and $\mathcal R$ is a regularizer encoding prior knowledge or desired structure of $\mathbf u$ (e.g., sparsity, smoothness, edges, positivity).
A proper choice of $\mathcal R$ is crucial for promoting realistic solutions while suppressing artifacts.

In this paper, we are primarily interested in inverse problems on the unit sphere $\mathbb S^2$.
Such problems arise in astronomy and cosmology \cite{gorski2005healpix,wallis2017sparse}, in geophysics and the environmental sciences \cite{amante2009etopo1}, in medical imaging \cite{tournier2007robust}, and in computer vision \cite{arican2011joint}. 
The unknown signal $u \colon \mathbb S^2\to\mathbb R$ is typically discretized as samples on spherical meshes or spherical point sets.
Here, spherical harmonics form a natural orthonormal basis for $L^2(\mathbb S^2)$ and efficiently capture frequency content.
For this, the discrete inner product should be consistent with the $L^2(\mathbb S^2)$ inner product.
Spherical $T$-designs provide a natural solution by yielding polynomial-exact quadrature rules on $\mathbb S^2$.
When arranged in a nested hierarchy, they also provide compatible sampling nodes across resolutions.
Unfortunately, spherical harmonic expansions are nonlocalized, making it challenging to represent local features or sharp transitions.
To capture localized multiscale structure while leveraging sparsity, we can instead employ spherical framelet systems (wavelet frames) \cite{xiao2023spherical}, which provide redundant but stable decompositions with fast analysis transforms and nested sampling compatibility.
These representations fit naturally into the variational model \eqref{eq:var}.
We write $\mathcal W$ for the framelet analysis operator used in the model, which leads to the analysis penalty $\mathcal R(u)=\|\mathcal W u\|_1$.

A second regularizer is total variation (TV) \cite{rudin1992nonlinear}, which promotes piecewise constant images by penalizing the gradient magnitude.
In the continuous setting, TV corresponds to the surface integral $
\mathrm{TV}_{\mathbb S^2}(u)
=\int_{\mathbb S^2}\|\nabla u(x)\|_2\mathrm d\Omega(x),
$
where $\nabla \coloneqq \nabla_{\mathbb S^2}$ is the spherical gradient and $\mathrm d\Omega$ is the surface element.
In practice, discrete TV regularization on the sphere can be implemented by approximating the spherical gradient and divergence operators.

Both regularizers are complementary.
Hybrid regularization models that combine framelet sparsity and TV have  proven to be effective for planar images \cite{cai2010split}.
Despite this success, their counterparts on spherical domains remain largely unexplored.
Several works have employed either a spherical TV prior or spherical harmonic based regularization for inverse problems on $\mathbb{S}^2$ \cite{mcewen2013sparse,mcewen2015directional,wallis2017sparse}, but to the best of our knowledge, no existing approach integrates a framelet sparsity and TV in a single variational model on the sphere.
In this work, we address this gap by developing a hybrid variational model on a \emph{nested} hierarchy of spherical designs, and our contributions lie in the following aspects.
\begin{itemize}
	\item We construct \emph{nested} spherical designs, in which each coarse design is frozen and only the added points are optimized, so that a coarse sample set is a subset of every finer one.
	We compute them from four families of initial point sets and up to exactness degree $T=1253$, and find that the nesting constraint is essentially free:
	the constructed sets remain numerical spherical $T$-designs to the same accuracy as the unconstrained ones, with small degree-$T$ quadrature residuals at the reported numerical tolerance.
	\item  We formulate an adaptive spherical framelet-TV (ASFTV) model on this hierarchy.
		For this, the measurements satisfy $\mathbf f = \mathbf A_1 \mathbf u_1 + \mathbf A_2 \mathbf u_2 + \boldsymbol\nu$, where $\mathbf u_1\in\Pi_L^N$ is regularized by an adaptively weighted framelet penalty, and $\mathbf u_2\in\mathbb R^N$ is regularized by graph-based total variation.
	\item We develop a numerical scheme based on the predictor-corrector primal-dual iteration of Loris-Verhoeven, equivalently the PDFP$^2$O and PAPC schemes \cite{loris2011generalization,chen2013primal,drori2015simple}, applied to the block operator that stacks the framelet analysis and the graph gradient.
	This enables joint optimization.
	\item We analyze the model and the scheme. The frozen-weight surrogates attain their minimum, and their minimizer set is a compact convex set plus the common nullspace of the operators; the joint inner iteration converges to a saddle point under explicit step-size conditions, which we obtain from the convergence theory of \cite{chen2013primal}; and, if the outer reweighting converges, its limit is a fixed point of the frozen-weight solution map.
	\item Numerical experiments are conducted to demonstrate the efficiency and effectiveness of the ASFTV model and its joint algorithm, including spherical denoising, inpainting, deblurring, and super-resolution of ETOPO topography data, on both nested and standard spherical designs.
\end{itemize}

\subsection{Related Work}
Over the past decades, a variety of multiresolution representation systems \cite{mallat1989multiresolution} including wavelets \cite{mallat1999wavelet}, framelets \cite{daubechies2003framelets,cai2016image,han2017framelets}, and shearlets \cite{kutyniok2012shearlets} have been extensively studied in Euclidean domains.
On $\mathbb R^d$, tight (Parseval) framelets can be constructed using the unitary or oblique extension principles, which the latter permitting higher vanishing moments, while dual framelet pairs follow from the mixed extension principle \cite{ron1997affine,daubechies2003framelets}.
Since dilation and translation have no direct analogue, spherical wavelet systems have instead been developed to provide localized multiscale decompositions on $\mathbb{S}^2$.
Early works include interpolatory and nonstationary constructions on the sphere \cite{potts1995interpolatory}.
Subsequently, localized tight frames and needlet systems were introduced \cite{le2008localized,mhaskar2005representation}, and more recent advances construct tight spherical framelet systems with desirable properties, such as localization, symmetry, and directionality, using polynomial exact quadratures for integration on $\mathbb{S}^2$ \cite{wang2020tight,xiao2023spherical}.
These developments, along with fast filter bank algorithms for spherical wavelet transforms, provide powerful tools for handling large scale spherical data.

\section{Preliminaries}
\subsection{Spherical Harmonics}
\label{sec:sph-harmonics}
We use spherical coordinates $(\theta,\phi)\in[0,\pi]\times[0,2\pi)$, which induce points $x(\theta,\phi)=(\sin\theta\cos\phi,\sin\theta\sin\phi,\cos\theta)^{\top}\in\mathbb S^2$.
A sampling set $\{(\theta_i,\phi_i)\}_{i=1}^{N}$ thus induces $X_{N}=\{x_i\}_{i=1}^{N}\subset\mathbb S^2$.
For degree $\ell\in\mathbb N_0$ and order $m\in\{-\ell,\dots,\ell\}$, the spherical harmonics are
\begin{equation}
\label{eq:sph}
Y_{\ell}^{m}(\theta,\phi)
=\sqrt{\frac{2\ell+1}{4\pi}\frac{(\ell-m)!}{(\ell+m)!}}
P_{\ell}^{m}(\cos\theta)e^{i m\phi},
\end{equation}
with associated Legendre function \smash{$P_{\ell}^{m}(z)=(-1)^{m}(1-z^{2})^{m/2}\tfrac{\mathrm d^{m}}{\mathrm d z^{m}}P_{\ell}(z)$}, $\ell \geq m \geq 0$, where $P_{\ell}(z)=\tfrac{1}{2^{\ell}\ell!}\tfrac{\mathrm d^{\ell}}{\mathrm d z^{\ell}}(z^{2}-1)^{\ell}$ is the Legendre polynomial.
This definition incorporates the Condon-Shortley phase and extends to $m<0$ through \smash{$Y_\ell^{m}=(-1)^{-m}\overline{Y_\ell^{-m}}$}, see \cite{freeden1998constructive,mhaskar2001spherical}.
The $Y_\ell^m$ form an orthonormal basis of $L^2(\mathbb S^2)$, so any $u\in L^2(\mathbb S^2)$ expands as $u=\sum_{\ell\ge0}\sum_{|m|\le\ell}c_\ell^m Y_\ell^m$ with
\begin{equation}
\label{eq:inprod}
c_\ell^m = \langle u,Y_\ell^m\rangle =\int_0^{2\pi}\int_0^{\pi}u(\theta,\phi)\,\overline{Y_\ell^m(\theta,\phi)}\sin\theta\,\mathrm{d}\theta\,\mathrm{d}\phi ,
\end{equation}
and we write $u_L$ for the truncation of this expansion to degrees $\ell\le L$. Given a spherical quadrature rule $\{x_i,w_i\}_{i=1}^N$, the coefficients of such a bandlimited $u_L$ are computed as $c_\ell^m=\sum_{i=1}^{N}w_i\,u_L(\theta_i,\phi_i)\,\overline{Y_{\ell}^{m}(\theta_i,\phi_i)}$ with the adjoint nonuniform fast spherical Fourier transform (NFSFT) \cite{keiner2008fast}, at arithmetic cost $\mathcal{O}(L^2\log^2{L}+N\log^2(1/\varepsilon))$ for accuracy $\varepsilon$.
Henceforth, we enumerate the $Y_\ell^m$ with $\ell\le L$ and $m \leq \ell$ by a single $j \leq (L+1)^2$ to simplify notation.
For $T\in\mathbb N_0$, let $\Pi_T\coloneqq\operatorname{span}_{\mathbb C}\{Y_\ell^m:0\le\ell\le T,\ |m|\le\ell\}$ denote the spherical polynomials of degree at most $T$.

\subsection{Nested Spherical Design Hierarchy}
\label{sec:nested-design}
A key ingredient of our method are nested spherical designs.
A finite point set $X_{N,T}=\{x_k\}_{k=1}^{N}\subset\mathbb S^2$ is a spherical $T$-design (see \cite{sloan2009variational,bannai2009survey}) if the equal-weight quadrature rule is exact for every $p\in\Pi_T$, namely
\begin{equation}
\label{eq:T-design}
\int_{\mathbb S^2} p(x)\,\mathrm d\Omega(x)
=
\frac{4\pi}{N}\sum_{k=1}^{N} p(x_k),
\qquad
\forall\, p\in \Pi_T.
\end{equation}
This leads to the quadrature rule $\{(x_k,w_k)\}_{k=1}^{N}$ with $w_k=4\pi/N$.
For multiresolution image restoration, we use a nested hierarchy
\begin{equation}
\label{eq:nested-design-hierarchy}
X_{N_0,T_0}\subset X_{N_1,T_1}\subset\cdots\subset X_{N_{J+1},T_{J+1}},
\qquad
T_0<T_1<\cdots<T_{J+1},
\end{equation}
so that a coarse-scale sample set is a subset of every finer one.
This ensures compatibility across resolutions, while the $T_j$-design property supplies polynomial-exact quadrature on each level.
Their numerical construction is described in Section~\ref{sec:res-nested-designs}, and we refer to \cite{sloan2009variational,graf2011computation,xiao2023spherical} for the variational characterization of spherical designs and its numerical solution.
In \cite{zheng2024existence}, the authors establish existence of nested spherical designs based on tools from \cite{bondarenko2010spherical,bondarenko2013optimal}.

If $u,v\in\Pi_L$, then $u\overline v\in\Pi_{2L}$.
Therefore, a spherical $T$-design with $T\ge 2L$ gives the exact discrete $L^2$ identity
\begin{equation}
\label{eq:discrete-L2-inner}
\langle u,v\rangle_{L^2(\mathbb S^2)}
=
\sum_{k=1}^{N} w_k\, u(x_k)\overline{v(x_k)},
\qquad
u,v\in\Pi_L .
\end{equation}
Consequently, the weighted spherical harmonic sampling matrix
\begin{equation}
	\widetilde {\mathbf Y}_{N,L}
	\coloneqq
	\operatorname{diag}(\sqrt{w_1},\ldots,\sqrt{w_N})  \mathbf Y_{N,L}
	\in\mathbb C^{N\times (L+1)^2}
\end{equation}
with $ \mathbf Y_{N,L} \in  \mathbb C^{N\times (L+1)^2}$ and $( \mathbf Y_{N,L})_{ij} =  Y_j(x_i)$ has orthonormal columns, namely $(\widetilde{\mathbf Y}_{N,L})^{*} \widetilde{\mathbf Y}_{N,L}=I_{(L+1)^2}$, whenever the quadrature is exact to degree $2L$.
Moreover, we define
\begin{equation}
	\label{eq:PiLN}
	\Pi_L^N\coloneqq \operatorname{range}( \mathbf Y_{N,L}) \cap \mathbb R^N.
\end{equation}
Inserting $u=v$ into \eqref{eq:discrete-L2-inner} gives the following.

\begin{prop}[Discrete harmonic consistency]
\label{prop:design-consistency}
Let $\{(x_k,w_k)\}_{k=1}^{N}$ be a positive quadrature rule that is exact on $\Pi_T$, and let $L$ satisfy $2L\le T$.
Then, the weighted sampling operator
\begin{equation}
	\mathcal S_L\colon\Pi_L\to\mathbb C^N,
	\qquad
	(\mathcal S_L u)_k=\sqrt{w_k}\,u(x_k),
\end{equation}
is an isometry, namely $\|\mathcal S_L u\|_2^2=\|u\|_{L^2(\mathbb S^2)}^2$ for all $u\in\Pi_L$.
Moreover, for every $u\in\Pi_L$, the harmonic coefficients of degrees $\ell\le L$ computed by the quadrature rule coincide with the corresponding continuous coefficients.
\end{prop}
\subsection{Framelet Systems}
\label{sec:unified}
We briefly recall tight spherical framelet systems \cite{xiao2023spherical}, with more technical details given in Appendix~\ref{sec:prelim_wavelet_frame}.
Such a system is induced by its filter bank $\eta = \{a, b_{1},\ldots,b_{n}\}\subset \ell^{1}(\mathbb Z)$, where $a$ is the low-pass filter and the $b_s$ are the high-pass filters, framelet scales $j=0,\ldots,J$, and the nested spherical design $\{X_{N_j,T_j}\}_{j=0}^{J+1}$ of \eqref{eq:nested-design-hierarchy}, with $T_0\in\mathbb N$ and $T_{j+1}=2T_j$. The harmonic bandlimit carried by level $j$ is $L_j=\lfloor T_j/2\rfloor$.
The associated scaling and wavelet functions $\varphi_{j,k}$ and \smash{$\psi^{(s)}_{j,k}$} are given in \eqref{eq:phi_atom}-\eqref{eq:psi_atom} of Appendix~\ref{sec:prelim_wavelet_frame}.
With these functions, any $u\in \Pi_{L_{J+1}}$ can be expanded as
\begin{equation}
    u= \sum_{k=1}^{N_0} \langle u,\varphi_{0,k}\rangle \varphi_{0,k} + \sum_{j=0}^{J} \sum_{k=1}^{N_{j+1}} \sum_{s=1}^{n} \langle u,\psi^{(s)}_{j,k}\rangle \psi^{(s)}_{j,k}.
\end{equation}
To simplify the notation, we introduce a unified index set $\Lambda \coloneqq \Llo\cup\Lhi$, where
\begin{equation}
  \Llo \coloneqq \{(0,k): k\in[N_0]\},
  \quad
  \Lhi \coloneqq \{(j,s,k): j=0,\dots,J, s\in[n], k\in[N_{j+1}]\},
\end{equation}
and define a single family of frame elements
\begin{equation}
  \psi_{\lambda}\coloneqq
  \begin{cases}
    \varphi_{0,k},      & \lambda=(0,k)\in \Llo,\\
    \psi^{(s)}_{j,k}, & \lambda=(j,s,k)\in \Lhi.
  \end{cases}
\end{equation}
The family $\{\psi_\lambda\}_{\lambda\in\Lambda}$ is a Parseval frame on $\Pi_{L_{J+1}}$ \cite[Thm.~4.3]{xiao2023spherical}, so
\begin{equation}
\sum_{\lambda\in\Lambda}|\langle u,\psi_\lambda\rangle|^2=\|u\|_{L^2(\mathbb S^2)}^2
\qquad (u\in\Pi_{L_{J+1}}).
\end{equation}
We work with raw samples $\mathbf u=(u(x_i))_{i=1}^N\in\Pi_L^N$ on the finest design, where $L=L_{J+1}$ and $N=N_{J+1}$; Proposition~\ref{prop:design-consistency} identifies them with a unique bandlimited $u$.
Following the denoising procedure of \cite[Sec.~5.2]{xiao2023spherical}, let $d_\lambda=\|\psi_\lambda\|_{L^2(\mathbb S^2)}>0$, constant within each subband on our equal-weight designs, and define the analysis operator used in our model by
\begin{equation}
\label{eq:normalized-analysis}
(\mathcal W\mathbf u)_\lambda\coloneqq\frac{\langle u,\psi_\lambda\rangle}{d_\lambda},
\qquad \lambda\in\Lambda.
\end{equation}
Dividing by the atom norm makes coefficient magnitudes comparable across subbands for thresholding; it is not needed for tightness.
The map $\mathcal W$ remains injective on $\Pi_L^N$ but need not be Parseval.
Its fast computation is detailed in Appendix~\ref{sec:prelim_wavelet_frame}.

\subsection{Total Variation Regularization}
\label{sec:tv-discretization-cap}

We now discretize the spherical total variation of Section~\ref{intro} on the design nodes.
The geodesic distance on $\mathbb S^2$ between points $x, x'\in\mathbb S^2$ is $\dist(x, x')\coloneqq \arccos(x^\top x')$.
For $r>0$, we define the spherical cap $\scap_r(x)\coloneqq \{x'\in\mathbb S^2:\dist(x, x')\le r\}$, and for each node $x_i \in X_N$, the neighbor set $\mathcal N_i\coloneqq \{j:j\neq i, x_j\in \scap_r(x_i)\}$, which defines an undirected graph on $X_N$.
Now, we approximate spherical derivatives by weighted finite differences on this graph, see \cite{gilboa2008nonlocal,elmoataz2008nonlocal,couprie2013dual} for details on graph TV.
For this, let $\Delta\phi_{ij} \coloneqq \phi_i - \phi_j \mod 2 \pi \in(-\pi,\pi]$ be the azimuth difference.
With a small $\varepsilon_{\mathrm d}>0$ and the local distance approximation
\begin{equation}
\label{eq:local-metric}
d_{ij}\coloneqq
\sqrt{(\theta_j-\theta_i)^2+\Delta\phi_{ij}^2 \sin^2\theta_i},
\approx \dist(x_i,x_j),
\end{equation}
we define weights $\omega_{ij}\coloneqq (d_{ij}+\varepsilon_{\mathrm d})^{-1}$ and the directional finite difference at $x_i$ toward $x_j$ with $j \in\mathcal N_i$ reads
\begin{equation}
\nabla_{ij} \mathbf u = \omega_{ij} \bigl(u_j-u_i\bigr).
\end{equation}
It holds $\omega_{ij}\neq\omega_{ji}$, so each edge is used in both directions with different weights.
Collecting all directed edges $e=(i\to j)$, $j\in\mathcal N_i$, $i\in[N]$, leads to the sparse graph-gradient matrix $\nabla\in\mathbb R^{E\times N}$, where $E=\sum_{i=1}^N|\mathcal N_i|$ is the number of directed edges.
We write $E(i)\coloneqq\{e=(i\to j):j\in\mathcal N_i\}$ for the group of edges leaving node $i$, and $z_{E(i)}$ for the corresponding block of a vector $z\in\mathbb R^{E}$.
This leads to the following graph-based approximation of TV on the sphere
\begin{equation}
\label{eq:tv-21}
\mathrm{TV}_{\mathbb S^2}(u) \approx \Vert \nabla \mathbf u \Vert_{2,1} \coloneqq \sum_{i=1}^N \|\nabla_{E(i)} \mathbf u\|_{2} = \sum_{i=1}^N  \Bigl(\sum_{j \in\mathcal N_i} \vert \nabla_{ij} \mathbf u\vert^2\Bigr)^{1/2}.
\end{equation}
The discrete divergence $\mathrm{div}\coloneqq -\nabla^{*}$ is the negative adjoint of $\nabla$.
For the spectral norm, we have
\begin{equation}
	\label{eq:K-bound}
	\Vert \nabla \Vert_2^2
	\le B_\nabla
	\coloneqq
	2\max_{i\in[N]}
	\sum_{j\in\mathcal N_i}
	\left(\omega_{ij}^2+\omega_{ji}^2\right).
\end{equation}
Here, both outgoing and incoming directed edges for node $i$ must be included. The bound follows from $|\omega_{ij}(u_j-u_i)|^2\le 2\omega_{ij}^2(u_i^2+u_j^2)$ by collecting all contributions involving each $u_i^2$.

\section{Hybrid Variational Model on the Sphere}
\label{sec:model}
We model the observed (noisy) measurements $\mathbf f\in \mathbb R^m$ as
\begin{equation}
\label{eq:data-model}
\mathbf f = A(\mathbf u_1, \mathbf u_2) + \boldsymbol \nu,
\end{equation}
where $\mathbf u_1\in\Pi_L^N$, $\mathbf u_2\in\mathbb R^N$, and $\boldsymbol \nu \sim\mathcal N(0,\sigma^2 I_m)$ is additive white Gaussian noise with standard deviation $\sigma$.
The forward operator $A\colon \mathbb R^{N}\times\mathbb R^{N}\to\mathbb R^{m}$ acts blockwise as
\begin{equation}
\label{eq:A-block}
A(\mathbf u_{1}, \mathbf u_{2})
\coloneqq \mathbf A_{1} \mathbf u_{1} + \mathbf A_{2} \mathbf u_{2}
\end{equation}
with $\mathbf A_1, \mathbf A_2\in\mathbb R^{m\times N}$.
By the Cauchy-Schwarz inequality on $\mathbb R^{N}\times\mathbb R^{N}$ (equipped with the product norm), we get that $\|A\|\le(\|\mathbf A_1\|^2+\|\mathbf A_2\|^2)^{1/2}$.

We propose the adaptive spherical framelet-TV (ASFTV) model, which decomposes $u$ into a bandlimited framelet component $u_1$ and a cartoon component $u_2$.
The model is given as
\begin{equation}
\label{eq:general-model}
\min_{\mathbf u_{1}\in\Pi_L^N,\ \mathbf u_{2}\in\mathbb R^N}
    \frac12 \| A(\mathbf u_{1}, \mathbf u_{2})- \mathbf f \|_{2}^{2}
    +
    \|\Gamma(\mathbf u_{1}) \mathcal W \mathbf u_{1}\|_{1}
    +
    \mu \|\nabla \mathbf u_{2}\|_{2,1}.
\end{equation}
We briefly discuss the components of the model.
\begin{enumerate}[label=(\roman*),widest=iii,leftmargin=*,labelsep=.5em,align=left]
\item{Bandlimited component $\mathbf u_1$.}
We regularize $\mathbf u_1\in\Pi_L^N$ by
$\|\Gamma(\mathbf u_1) \mathcal W \mathbf u_1\|_1$, where $\mathcal W$ is the normalized analysis operator derived from the tight spherical framelet system of Section~\ref{sec:unified}, and $\Gamma\colon \Pi_L^N \to \mathbb R^{|\Lambda|\times|\Lambda|}$ assigns a diagonal weighting matrix, see Section~\ref{sec:choice-gamma} for details.
This enables adaptive thresholding, with which we can efficiently reduce noise-dominated coefficients while better preserving salient details.

\item{Cartoon component $\mathbf u_2$.}
The graph-based TV term $\|\nabla \mathbf u_2\|_{2,1}$ with regularization weight $\mu>0$ promotes piecewise constant structure and preserves discontinuities.
Note that we do not impose $\mathbf u_2 \in \Pi_L^N$.

\item{Data fidelity.}
The quadratic data fidelity $\tfrac12\|A(\mathbf u_1,\mathbf u_2)-\mathbf f\|_2^2$ ensures that the reconstruction fits to the measurements $\mathbf f$.
\end{enumerate}

\paragraph{Related Models}
The spherical framelet denoising procedure of \cite{xiao2023spherical} splits the data into a bandlimited projection and its orthogonal residual, then applies local soft thresholds to the normalized framelet coefficients and the residual. In our model \eqref{eq:general-model}, the two components are optimized jointly without an orthogonality constraint; the framelet penalty uses data-dependent weights and the second component is regularized by graph TV.

In the Euclidean setting, Cai et al.~\cite{cai2016image} proposed a restoration model that jointly estimates the image $\mathbf u$ and a jump set (denoted $\Gamma$ in \cite{cai2016image}), penalizing the $\ell_2$ norm of wavelet coefficients away from $\Gamma$ and the $\ell_1$ norm on $\Gamma$.
This results in a geometry aware regularization for piecewise smooth images.
Our model \eqref{eq:general-model} follows a similar philosophy, but instead of introducing an explicit jump set, it uses a two-component decomposition $(u_1,u_2)$ with adaptive analysis $\ell^1$ regularization for $\mathbf u_1$ and TV regularization for $\mathbf u_2$ on $\mathbb S^2$.

\subsection{Structural Properties of the Model}
\label{sec:model:property}

To analyze the structural properties of the model~\eqref{eq:general-model}, we define shorthands $F\colon\Pi_L^N \times \mathbb R^N \to[0,+\infty]$, $R_1\colon\Pi_L^N\to[0,+\infty]$, and $R_2\colon\mathbb R^N\to[0,+\infty]$ via
\begin{equation}\label{eq:EnergyComponents}
F(\mathbf u_{1},\mathbf u_{2})
 \coloneqq \tfrac12\|A(\mathbf u_1,\mathbf u_2)-\mathbf f\|_{2}^{2},\quad
R_1(\mathbf u_{1})
 \coloneqq \|\Gamma(\mathbf u_{1})\mathcal W \mathbf u_{1}\|_{1},\quad
R_2(\mathbf u_{2})
 \coloneqq \mu\|\nabla \mathbf u_{2}\|_{2,1}.
\end{equation}
Next, we establish analytic properties of the regularization terms $R_1$ and $R_2$.

\begin{assump}[Adaptivity Mechanism]\label{ass:gamma}
Let $\Gamma\colon \Pi_L^N \to \mathbb R^{|\Lambda|\times|\Lambda|}$ be of the form $\Gamma(\mathbf u) = \operatorname{diag}(\gamma_\lambda(\mathbf u))_{\lambda\in\Lambda}$, with $\gamma_\lambda\equiv0$ for $\lambda\in\Llo$, so that only the high-pass coefficients are penalized.
Further, we assume the following:
\begin{enumerate}[label=(\alph*),leftmargin=*,widest=b]
\item \emph{Boundedness:} there exists $C>0$ such that
      $\max_{\lambda\in\Lambda}|\gamma_\lambda(\mathbf u)| \le C$ for all $\mathbf u\in\Pi_L^N$;
\item \emph{Continuity:} if $\mathbf u_k\to \mathbf u$ in $\Pi_L^N$, then
      $\max_{\lambda\in\Lambda}\vert \gamma_\lambda(\mathbf u_k)-\gamma_\lambda(\mathbf u)\vert \to 0$.
\end{enumerate}
\end{assump}

\begin{lem}[Basic properties of $R_1$ and $R_2$]
\label{lem:S-T-properties}
Let $\Gamma$ satisfy Assumption~\ref{ass:gamma}.
Then $R_1$ is proper and continuous on $\Pi_L^N$, and $R_2$ is proper and continuous on $\mathbb R^N$.
Moreover, $R_2$ is convex, and $R_1$ is convex if $\Gamma$ is constant.
\end{lem}

\begin{proof}
Both $R_1$ and $R_2$ are nonnegative.
Thus, since $R_1(0)=0$ and $R_2(0)=0$, they are proper.
Regarding the continuity of $R_1$, let $\mathbf u_k\to \mathbf u \in \Pi_L^N$.
Since $\mathcal W\colon\Pi_L^N\to\mathbb C^{|\Lambda|}$ is linear, we have that
$\mathcal W \mathbf u_k \to \mathcal W \mathbf u \in \mathbb C^{|\Lambda|}$.
By Assumption~\ref{ass:gamma},
we have that $\max_{\lambda\in\Lambda}
|\gamma_\lambda(\mathbf u_k)-\gamma_\lambda(\mathbf u)|\to0
$ and that the $\gamma_\lambda$ are uniformly bounded.
Thus, it holds for each $\lambda\in\Lambda$ that
$\gamma_\lambda(\mathbf u_k)(\mathcal W \mathbf u_k)_\lambda
\to
\gamma_\lambda(\mathbf u)(\mathcal W\mathbf u)_\lambda$.
Since $\vert \Lambda \vert < \infty$, this already implies
\begin{equation}
	\lim_{k\to\infty} R_1(\mathbf u_k)
	= \lim_{k\to\infty} \sum_{\lambda\in\Lambda}
	|(\Gamma(\mathbf u_k)\mathcal W \mathbf u_k)_\lambda|
	= \sum_{\lambda\in\Lambda}
	|(\Gamma(\mathbf u)\mathcal W \mathbf u)_\lambda|
	= R_1(\mathbf u).
\end{equation}
The functional $R_2(\mathbf u)= \mu\|\nabla \mathbf u\|_{2,1}$ is a \emph{finite} sum of Euclidean norms of groups of entries of the operator $\nabla\colon\mathbb R^N \to\mathbb R^{E}$.
Hence, $R_2$ is continuous.
Further, the composition of a convex function with a linear function is convex.
Hence, $R_1$ with $\Gamma$ constant, and $R_2$, are convex.
\end{proof}

\begin{rem}[Nonconvexity of $R_1$]
We can take $\mathcal W=I$ on $\mathbb R$ and
$\Gamma(u)=1/(|u|+\varepsilon)$ with $\varepsilon>0$.
Then $R_1(u)=\Gamma(u)|u|=\frac{|u|}{|u|+\varepsilon}$ is nonconvex on $u>0$ since $R_1''(u)=-2\varepsilon/(u+\varepsilon)^3<0$.
\end{rem}

\subsection{Adaptive Weights \texorpdfstring{$\Gamma(\mathbf u)$}{Gamma(u)}}
\label{sec:choice-gamma}
Now, we specify $\Gamma \colon \Pi_L^N \to \mathbb R^{|\Lambda| \times |\Lambda|}$.
Given a nested design $\{X_{N_j,T_j}\}_{j=0}^{J+1}$ as in \eqref{eq:nested-design-hierarchy} and the cap $\scap_r(x)= \{x'\in\mathbb S^2:\dist(x, x')\le r\}$, we define for $r_j >0$ the scale-wise cap index set and its normalization as
\begin{equation}
	K_{j,k}\coloneqq
	\bigl\{k'\in[N_{j+1}]:
	x_{j+1,k'}\in\scap_{r_j}(x_{j+1,k})\bigr\},
	\qquad
	Z_{j,k}\coloneqq\sum_{k'\in K_{j,k}}w_{j+1,k'}.
\end{equation}
The cap contains its centre, so $Z_{j,k}>0$.
For $\mathbf u\in\Pi_L^N$, let $u$ be its bandlimited interpolant and write $d_{j,s}$ for the common atom norm in subband $(j,s)$. The local energy for $\lambda=(j,s,k)\in\Lhi$ is the weighted cap average of the normalized coefficients within that subband:
\begin{equation}
	\label{eq:local-energy-unified-again}
	\overline E_\lambda(\mathbf u)\coloneqq
	\frac{1}{Z_{j,k}}
	\sum_{k'\in K_{j,k}}w_{j+1,k'}
	\left|\frac{\langle u,\psi^{(s)}_{j,k'}\rangle}{d_{j,s}}\right|^2.
\end{equation}
We use the measurement-noise variance $\sigma^2$ from \eqref{eq:data-model} as a heuristic scale, not as the exact variance of the normalized coefficients: for independent noise on raw samples, that variance is $w\sigma^2$ on the finest equal-weight design, and a general forward operator changes it further. With $\varepsilon_\Gamma>0$ for stabilization, we define
\begin{equation}
	\label{eq:threshold-map-general}
	\gamma_\lambda(\mathbf u)\coloneqq
	\frac{c\,\sigma^2}
	{\sqrt{\max \bigl\{\overline E_\lambda(\mathbf u)-\sigma^2, \varepsilon_\Gamma}\bigr\}},
	\qquad c>0,\quad \lambda\in\Lhi.
\end{equation}
For $\lambda\in\Llo$, set $\gamma_\lambda=0$, as in Assumption~\ref{ass:gamma}. 
The coefficients in \eqref{eq:local-energy-unified-again} depend linearly on $\mathbf u$.
Hence, $\overline E_\lambda$ is a continuous quadratic form.
The map \smash{$t\mapsto c\sigma^2/\sqrt{\max\{t-\sigma^2,\varepsilon_\Gamma\}}$} is
bounded by $c\sigma^2/\sqrt{\varepsilon_\Gamma}$ and locally Lipschitz.
Therefore, $\Gamma$ satisfies Assumption~\ref{ass:gamma} and is locally Lipschitz on bounded sets.
Given $\mathbf u$, evaluating
\eqref{eq:local-energy-unified-again} and assembling
$\Gamma(\mathbf u)$ via \eqref{eq:threshold-map-general} has cost
\begin{equation}
	\mathcal O\bigl(L^2\log^2 L+N\log^2(1/\varepsilon)\bigr)
	+\mathcal O(|E_{\mathrm{cap}}|)
	+\mathcal O(|\Lambda|),
\end{equation}
where $|E_{\mathrm{cap}}|
\coloneqq\sum_{(j,s,k)\in\Lhi}|K_{j,k}|$ counts the coefficient-neighborhood pairs used in
\eqref{eq:local-energy-unified-again}.
The three terms correspond to
the analysis transform, the weighted neighborhood sums, and the
assembly of the weights.
If the cap sizes remain uniformly bounded, then $|E_{\mathrm{cap}}|=\mathcal O(|\Lambda|)$, so the additional work
beyond the framelet analysis is linear in the number of coefficients.

\subsection{Frozen-Weight Outer Loop}
\label{sec:reweighted-framework}

Let $J(\mathbf u_1,\mathbf u_2)\coloneqq F(\mathbf u_1,\mathbf u_2)+R_1(\mathbf u_1)+R_2(\mathbf u_2)$ denote the  objective in \eqref{eq:general-model}.
As $J$ is in general nonconvex, we employ an iterative \emph{frozen-weight} strategy.
Given a current iterate $(\mathbf u_1^{k},\mathbf u_2^{k})$, we \emph{freeze} the weights $\boldsymbol{\Gamma}^{k}\coloneqq \Gamma(\mathbf u_1^{k})$ and minimize the convex surrogate
\begin{equation}
\label{eq:surrogate-Jk}
J^{k}(\mathbf u_1,\mathbf u_2)
\coloneqq \tfrac12\|\mathbf A_1\mathbf u_1+\mathbf A_2\mathbf u_2-\mathbf f\|_2^2
+\|\boldsymbol{\Gamma}^{k}\,\mathcal W \mathbf u_1\|_1
+\mu \|\nabla \mathbf u_2\|_{2,1}
\end{equation}
on $\Pi_L^N\times\mathbb R^N$ to obtain the next iterate $(\mathbf u_1^{k+1},\mathbf u_2^{k+1})$.
The outer loop is a fixed-point iteration for the frozen-weight solution map, rather than a minimization algorithm for the adaptive objective $J$.
The coefficients left unpenalized by Assumption~\ref{ass:gamma} are those in $\Llo$, which carry the coarse-scale content of $\mathbf u_1$.
The cap-energy weights are nonseparable, since each $\gamma_\lambda(\mathbf u)$ depends on a neighborhood of wavelet coefficients, so $J^k$ need not majorize $J$ and the outer loop is not a classical majorization-minimization scheme.
We minimize the surrogate \eqref{eq:surrogate-Jk} \emph{jointly} in $(\mathbf u_1,\mathbf u_2)$ by the primal-dual iteration of Section~\ref{sec:joint}.
Note that the pair $(\mathbf u_1,\mathbf u_2)$ may not be unique along common null directions, see Proposition~\ref{prop:existence}.
Algorithm~\ref{alg:mm-outer-inner} states the resulting outer loop.
The following result characterizes limiting points of Algorithm~\ref{alg:mm-outer-inner}.

\begin{algorithm}[tbp]
\caption{Frozen-weight outer loop with joint primal-dual inner solves}
\label{alg:mm-outer-inner}
\begin{algorithmic}[1]
\Require Data $\mathbf f$, operators $\mathbf A_1,\mathbf A_2$, framelet analysis operator $\mathcal W$, graph gradient $\nabla$, initial $(\mathbf u_1^0, \mathbf u_2^0)$ with $\mathbf u_1^0\in\Pi_L^N$, outer tolerance $\eta$, max outer iterations $K_{\max}$.
\For{$k=0$ \textbf{to} $K_{\max}-1$}
  \State $\boldsymbol{\Gamma}^k=\mathrm{diag}(\gamma_\lambda(\mathbf u_1^k))$ via \eqref{eq:threshold-map-general}
  \State $(\mathbf u_1^{k+1},\mathbf u_2^{k+1}) \in \argmin_{\mathbf u_1\in\Pi_L^N,\,\mathbf u_2\in\mathbb R^N} J^{k}(\mathbf u_1,\mathbf u_2)$ \Comment{Algorithm~\ref{alg:joint-lv}}\label{line:inner} 
  \If{$\frac{\|(\mathbf u_1^{k+1}-\mathbf u_1^{k},\mathbf u_2^{k+1}-\mathbf u_2^{k})\|_2}{\max\{\|(\mathbf u_1^{k},\mathbf u_2^{k})\|_2,1\}} < \eta$}
    \State \textbf{break}
  \EndIf
\EndFor
\Ensure $(\mathbf u_1^\star,\mathbf u_2^\star) \gets (\mathbf u_1^{k+1},\mathbf u_2^{k+1})$
\end{algorithmic}
\end{algorithm}

\begin{prop}[The reweighting limit]
\label{prop:reweighting-fixed-point}
Suppose that along a subsequence $k_j$ we have
$(\mathbf u_1^{k_j},\mathbf u_2^{k_j})\to(\mathbf u_1^\star,\mathbf u_2^\star)$ and $(\mathbf u_1^{k_j+1}-\mathbf u_1^{k_j},\mathbf u_2^{k_j+1}-\mathbf u_2^{k_j})\to(0,0)$, and that iterates satisfy
\begin{equation}\label{eq:ControlledInexactness}
	J^{k_j}(\mathbf u_1^{k_j+1},\mathbf u_2^{k_j+1})
	\le \inf_{\mathbf v_1\in\Pi_L^N,\,\mathbf v_2\in\mathbb R^N}J^{k_j}(\mathbf v_1,\mathbf v_2)+\delta_{k_j},
	\qquad \delta_{k_j}\to0.
\end{equation}
Then, $(\mathbf u_1^\star,\mathbf u_2^\star)$ minimizes \eqref{eq:surrogate-Jk} with $\boldsymbol{\Gamma}^k$ replaced by $\Gamma(\mathbf u_1^\star)$.
\end{prop}

\begin{proof}
For any admissible $(\mathbf v_1,\mathbf v_2)$, apply \eqref{eq:ControlledInexactness} with this pair.
The remaining assumptions give $(\mathbf u_1^{k_j+1},\mathbf u_2^{k_j+1})\to(\mathbf u_1^\star,\mathbf u_2^\star)$, and Assumption~\ref{ass:gamma} gives $\Gamma(\mathbf u_1^{k_j})\to\Gamma(\mathbf u_1^\star)$.
Passing to the limit in  \eqref{eq:ControlledInexactness} yields the minimizing inequality for every $(\mathbf v_1,\mathbf v_2)$.
\end{proof}

Next, we establish existence of minimizers for the frozen surrogate \eqref{eq:surrogate-Jk}.
\begin{prop}[Existence of minimizers]
\label{prop:existence}
Let
\begin{equation}
\mathcal N_k=\ker A\cap\bigl(\ker(\boldsymbol{\Gamma}^k\mathcal W)\times\ker\nabla\bigr),
\end{equation}
and we restrict orthogonal complements to $\Pi_L^N\times\mathbb R^N$.
Then $J^k$ attains a minimum, and its minimizer set is the sum of $\mathcal N_k$ and a compact convex set of minimizers in $\mathcal N_k^\perp$.
\end{prop}

\begin{proof}
Every $(\mathbf d_1,\mathbf d_2)\in\mathcal N_k$ is annihilated by $A$, $\boldsymbol{\Gamma}^k\mathcal W$, and $\nabla$, so $J^k$ is invariant under translation by $\mathcal N_k$.
In particular, the map
\begin{equation}
(\mathbf v_1,\mathbf v_2)\longmapsto
\bigl(A(\mathbf v_1,\mathbf v_2),\boldsymbol{\Gamma}^k\mathcal W\mathbf v_1,\nabla\mathbf v_2\bigr)
\end{equation}
has kernel $\mathcal N_k$, so its restriction to $\mathcal N_k^\perp$ is injective.
In finite dimensions, there is $c_k>0$ such that the sum $\|A(\mathbf v_1,\mathbf v_2)\|_2+\|\boldsymbol{\Gamma}^k\mathcal W\mathbf v_1\|_1+\mu\|\nabla\mathbf v_2\|_{2,1}$ is at least $c_k\|(\mathbf v_1,\mathbf v_2)\|$ on $\mathcal N_k^\perp$.
Since $\|A(\mathbf v_1,\mathbf v_2)-\mathbf f\|_2\ge\|A(\mathbf v_1,\mathbf v_2)\|_2-\|\mathbf f\|_2$, this bound makes $J^k$ coercive on $\mathcal N_k^\perp$.
Due to continuity and convexity, the direct method of calculus gives a nonempty compact convex set of minimizers for the restricted objective, and translation by $\mathcal N_k$ gives all minimizers.
\end{proof}

The forward operators of the four restoration tasks reported in Section~\ref{sec:experiments} all act nontrivially on constants, so $(0,c\mathbf 1)\notin\mathcal N_k$ for $c\ne0$. With the shared operator $\mathbf A_1=\mathbf A_2$ and the unpenalized low-pass block, $\mathcal N_k$ contains the constant transfer $(\mathbf 1,-\mathbf 1)$, which leaves $\mathbf u_1+\mathbf u_2$ and the fitted data unchanged and affects only the component representatives.

\section{A Joint Primal-Dual Algorithm on the Sphere}
\label{sec:joint}
In this section, we describe the solver for the frozen surrogate \eqref{eq:surrogate-Jk} at outer iterate $k$.
Throughout, write $\mathcal H\coloneqq\Pi_L^N\times\mathbb R^N$ for the primal space with the inner product inherited from $\mathbb R^N\times\mathbb R^N$, and $\mathbf U=(\mathbf u_1,\mathbf u_2)\in\mathcal H$.

\subsection{Composite form and operator facts}
\label{sec:joint:form}
The surrogate objective \eqref{eq:surrogate-Jk} has the composite form
\begin{equation}
\label{eq:joint-composite} J^k(\mathbf U) = F(\mathbf U)+G(\mathbf K\mathbf U),
\end{equation}
with the smooth fidelity, the block analysis operator, and the separable nonsmooth penalty
\begin{align}
F(\mathbf U)&\coloneqq\tfrac12\|\mathbf A_1\mathbf u_1+\mathbf A_2\mathbf u_2-\mathbf f\|_2^2,\qquad
\mathbf K\mathbf U\coloneqq(\mathcal W \mathbf u_1,\;\nabla \mathbf u_2),\\
G(\mathbf y,\mathbf z)&\coloneqq\|\boldsymbol{\Gamma}^k \mathbf y\|_1+\mu\|\mathbf z\|_{2,1}
=\sum_{\lambda\in\Lambda}\gamma_{\lambda}|y_{\lambda}|+\mu\sum_{i=1}^N\|\mathbf z_{E(i)}\|_2 .
\end{align}
Here, $F$ is convex and differentiable on $\mathcal H$ with
\begin{equation}
\nabla F(\mathbf U)=\bigl(\mathbf P_{\Pi_L^N}\mathbf A_1^{*}\mathbf r,\mathbf A_2^{*}\mathbf r\bigr),
\qquad \mathbf r\coloneqq \mathbf A_1\mathbf u_1+\mathbf A_2\mathbf u_2-\mathbf f,
\end{equation}
where \smash{$\mathbf P_{\Pi_L^N}$} denotes the orthogonal projection onto \smash{$\Pi_L^N$}, and $\nabla F$ is Lipschitz with constant \smash{$L_F \le \|\mathbf A_1\|^2+\|\mathbf A_2\|^2$}.
The operator $\mathbf K\colon \mathcal H\to\mathbb C^{|\Lambda|}\times\mathbb R^{E}$ is block diagonal, and $G$ is proper, convex, lower semicontinuous, and positively homogeneous.
We view the complex framelet coefficient space as a real Hilbert space, using the real part of its Hermitian inner product.
Then, $G^{*}=\iota_{\mathcal D_1\times\mathcal D_2}$ is the indicator of the product of the closed convex sets
\begin{equation}
\label{eq:dual-balls}
\mathcal D_1\coloneqq\{\mathbf y:|y_{\lambda}|\le\gamma_{\lambda}\ \ \forall\lambda\in\Lambda\},
\qquad
\mathcal D_2\coloneqq\{\mathbf z:\|\mathbf z_{E(i)}\|_2\le\mu\ \ \forall i\in[N]\}.
\end{equation}
Thus, the minimization of \eqref{eq:joint-composite} becomes the saddle point problem
\begin{equation}
\label{eq:joint-saddle}
\min_{\mathbf U\in \mathcal H}\ \max_{\mathbf q\in\mathcal D_1\times\mathcal D_2}\ F(\mathbf U)+\langle \mathbf K\mathbf U,\mathbf q\rangle.
\end{equation}

\subsection{The joint Loris-Verhoeven iteration}
\label{sec:joint:lv}

\begin{algorithm}[tbp]
	\caption{Loris-Verhoeven inner solve of the frozen-weight surrogate \eqref{eq:surrogate-Jk}}
	\label{alg:joint-lv}
	\begin{algorithmic}[1]
		\Require Data $\mathbf f$; operators $\mathbf A_1,\mathbf A_2$; framelet analysis operator $\mathcal W$; graph gradient $\nabla$; frozen weights $\boldsymbol{\Gamma}^{k}=\mathrm{diag}(\gamma_{\lambda})$; TV weight $\mu$; initialization $\mathbf U^{0}=(\mathbf u_1^{0},\mathbf u_2^{0})$ with $\mathbf u_1^0\in\Pi_L^N$; $\mathbf q^{0}=(\mathbf q_1^{0},\mathbf q_2^{0})$; maximum number of iterations $S_{\max}$; tolerance $\varepsilon_k$
		\State \label{line:steps} Choose $\tau,\sigma_1,\sigma_2>0$ satisfying \eqref{eq:lv-stepsizes} \Comment{default rule \eqref{eq:code-step-rule}}
		\State $\mathbf r \gets \mathbf A_1\mathbf u_1^{0}+\mathbf A_2\mathbf u_2^{0}-\mathbf f$;\quad $\mathbf d_1 \gets \mathbf P_{\Pi_L^N}\mathbf A_1^{*}\mathbf r$;\quad $\mathbf d_2 \gets \mathbf A_2^{*}\mathbf r$
		\For{$s=0$ \textbf{to} $S_{\max}-1$}
		\State $\mathbf w_1^{s} \gets \mathbf u_1^{s}-\tau(\mathbf d_1+\mathbf P_{\Pi_L^N}\mathcal W^{*}\mathbf q_1^{s})$;\quad
		$\mathbf w_2^{s} \gets \mathbf u_2^{s}-\tau(\mathbf d_2+\nabla^{*}\mathbf q_2^{s})$ \Comment{predictor}
		\State $\mathbf q_1^{s+1} \gets \Pi_{\mathcal D_1}(\mathbf q_1^{s}+\sigma_1\,\mathcal W \mathbf w_1^{s})$ \Comment{modulus clip, $|q_{1,\lambda}|\le\gamma_{\lambda}$}
		\State $\mathbf q_2^{s+1} \gets \Pi_{\mathcal D_2}(\mathbf q_2^{s}+\sigma_2\,\nabla \mathbf w_2^{s})$ \Comment{nodewise $\ell^2$ ball of radius $\mu$}
		\State $\mathbf u_1^{s+1} \gets \mathbf u_1^{s}-\tau(\mathbf d_1+\mathbf P_{\Pi_L^N}\mathcal W^{*}\mathbf q_1^{s+1})$;\quad
		$\mathbf u_2^{s+1} \gets \mathbf u_2^{s}-\tau(\mathbf d_2+\nabla^{*}\mathbf q_2^{s+1})$ \Comment{corrector}
		\State $\mathbf r \gets \mathbf A_1\mathbf u_1^{s+1}+\mathbf A_2\mathbf u_2^{s+1}-\mathbf f$;\quad $\mathbf d_1 \gets \mathbf P_{\Pi_L^N}\mathbf A_1^{*}\mathbf r$;\quad $\mathbf d_2 \gets \mathbf A_2^{*}\mathbf r$ \Comment{gradient update}
		\If{$\|\mathbf U^{s+1}-\mathbf U^{s}\|_2 \,/\, \max\{\|\mathbf U^{s}\|_2,1\} < \varepsilon_k$}
		\State \textbf{break}
		\EndIf
		\EndFor
		\Ensure $(\mathbf u_1,\mathbf u_2)$ and $(\mathbf q_1,\mathbf q_2)$ \Comment{warm start next outer sweep}
	\end{algorithmic}
\end{algorithm}

We solve \eqref{eq:joint-saddle} with the \emph{predictor-corrector} primal-dual iteration of Loris-Verhoeven \cite{loris2011generalization}, also known as PDFP$^2$O \cite{chen2013primal} and PAPC \cite{drori2015simple}, applied to the block operator $\mathbf K$.
With dual variables $\mathbf q=(\mathbf q_1,\mathbf q_2)\in\mathbb C^{|\Lambda|}\times\mathbb R^{E}$ and $\mathbf K^{*}\mathbf q=(\mathbf P_{\Pi_L^N}\mathcal W^{*}\mathbf q_1,\;\nabla^{*}\mathbf q_2)$, this scheme reads
\begin{align}
\label{eq:lv-iteration}
\begin{split}
\text{predictor:}\quad
& \mathbf w^{s} = \mathbf U^{s}-\tau\big(\nabla F(\mathbf U^{s}) + \mathbf K^{*} \mathbf q^{s}\big),\\
\text{dual:}\quad
& \mathbf q_1^{s+1} = \Pi_{\mathcal D_1}\big(\mathbf q_1^{s}+\sigma_1\,\mathcal W\,\mathbf w_1^{s}\big),
\qquad
\mathbf q_2^{s+1} = \Pi_{\mathcal D_2}\big(\mathbf q_2^{s}+\sigma_2\,\nabla\,\mathbf w_2^{s}\big),\\
\text{corrector:}\quad
& \mathbf U^{s+1} = \mathbf U^{s}-\tau\big(\nabla F(\mathbf U^{s}) + \mathbf K^{*} \mathbf q^{s+1}\big).
\end{split}
\end{align}
Since $\mathbf u_1^0\in\Pi_L^N$ and the first components of $\nabla F(\mathbf U)$ and $\mathbf K^*\mathbf q$ lie in $\Pi_L^N$, the predictor and all primal iterates remain in $\Pi_L^N$.
The projections are given by
\begin{equation}
(\Pi_{\mathcal D_1}\mathbf y)_\lambda=
\begin{cases}
y_\lambda,&|y_\lambda|\le\gamma_\lambda,\\
\gamma_\lambda y_\lambda/|y_\lambda|,&|y_\lambda|>\gamma_\lambda,
\end{cases}
\quad 
(\Pi_{\mathcal D_2}\mathbf z)_{E(i)}=
\begin{cases}
\mathbf z_{E(i)},&\|\mathbf z_{E(i)}\|_2\le\mu,\\
\mu\mathbf z_{E(i)}/\|\mathbf z_{E(i)}\|_2,&\|\mathbf z_{E(i)}\|_2>\mu.
\end{cases}
\end{equation}
Algorithm~\ref{alg:joint-lv} summarizes the scheme with separate dual steps for the framelet and TV blocks.
This is the inner solver invoked in line~\ref{line:inner} of Algorithm~\ref{alg:mm-outer-inner}, and its convergence is established in Theorem~\ref{thm:joint-conv}.
One iteration of Algorithm~\ref{alg:joint-lv} costs
\begin{equation}
	\mathcal O\bigl(C_A+L^2\log^2 L + N(\log^2(1/\varepsilon)+1)+E+|\Lambda|\bigr),
\end{equation}
with $C_A$ the cost of applying $\mathbf A_1,\mathbf A_2$ and their adjoints, which is one framelet step plus one graph TV step.
Tightness of the unnormalized frame gives $B_{\mathcal W}=w\max_{\lambda\in\Lambda}d_\lambda^{-2}$ as a valid norm bound.
Based on this, the default step rule is
\begin{equation}
\label{eq:code-step-rule}
\tau=0.9/L_F,\qquad
\sigma_1=0.9/(\tau B_{\mathcal W}),\qquad
\sigma_2=0.9/(\tau B_\nabla),
\end{equation}
which satisfies the conditions of Theorem~\ref{thm:joint-conv}.

\subsection{Convergence and stationarity diagnostic}
\label{sec:joint:analysis}

\begin{thm}[Convergence of the joint inner solver]
\label{thm:joint-conv}
Fix $k$ and consider \eqref{eq:joint-composite} with the iteration \eqref{eq:lv-iteration} using separate dual steps $\sigma_1,\sigma_2>0$ under
\begin{equation}
\label{eq:lv-stepsizes}
0<\tau<\frac{2}{L_F}
\qquad\text{and}\qquad
\tau\sigma_i\|\mathbf K_i\|^2<1\quad(i=1,2),
\qquad \mathbf K_1=\mathcal W|_{\Pi_L^N},\quad \mathbf K_2=\nabla.
\end{equation}
Then $(\mathbf U^{s},\mathbf q^{s})$ converges to a saddle point $(\mathbf U^{\star},\mathbf q^{\star})$ of \eqref{eq:joint-saddle}, and $\mathbf U^{\star}$ is a minimizer of \eqref{eq:joint-composite}.
\end{thm}

\begin{proof}
Proposition~\ref{prop:existence} supplies the minimizer assumed in \cite[Thm.~3.5]{chen2013primal}. To apply that theorem, rescale the dual space by setting
\begin{equation}
\mathbf S=\operatorname{diag}(\sigma_1 I,\sigma_2 I),\qquad
\mathbf B=\mathbf S^{1/2}\mathbf K,\qquad
h(\mathbf z)=G(\mathbf S^{-1/2}\mathbf z),\qquad
\mathbf v=\mathbf S^{-1/2}\mathbf q.
\end{equation}
Then $F+h\circ\mathbf B=F+G\circ\mathbf K$ and $h^*=\iota_C$ for $C=\mathbf S^{-1/2}(\mathcal D_1\times\mathcal D_2)$.
Since $\mathbf K$ is block diagonal,
\begin{equation}
\|\mathbf B\|^2=\max_{i=1,2}\sigma_i\|\mathbf K_i\|^2.
\end{equation}
With the source's parameters $\beta=1/L_F$ and $\gamma=\lambda=\tau$, \eqref{eq:lv-stepsizes} gives $0<\gamma<2\beta$ and $\lambda\|\mathbf B\|^2<1$, as required by \cite[Thm.~3.5]{chen2013primal}.
With $\gamma=\lambda=\tau$, Algorithm~4 of \cite{chen2013primal} reads
\begin{align}
\mathbf x^{s+1/2}&=\mathbf U^s-\tau\nabla F(\mathbf U^s),\\
\mathbf v^{s+1}&=(I-\operatorname{prox}_h)\bigl(\mathbf B\mathbf x^{s+1/2}+(I-\tau\mathbf B\mathbf B^*)\mathbf v^s\bigr),\\
\mathbf U^{s+1}&=\mathbf x^{s+1/2}-\tau\mathbf B^*\mathbf v^{s+1}.
\end{align}
First, it holds $I-\operatorname{prox}_h=\Pi_C$ because $h^*=\iota_C$.
Now, set $\mathbf w^s=\mathbf x^{s+1/2}-\tau\mathbf B^*\mathbf v^s$, which implies $\mathbf q^{s+1}=\mathbf S^{1/2}\mathbf v^{s+1}= \mathbf S^{1/2} \Pi_{C}(\mathbf v^s+\mathbf B \mathbf w^s)$.
Since $C=\mathbf S^{-1/2}(\mathcal D_1\times\mathcal D_2)$ and $\mathbf B=\mathbf S^{1/2}\mathbf K$, we then get $\mathbf q_i^{s+1}=\Pi_{\mathcal D_i}(\mathbf q_i^s+\sigma_i\mathbf K_i\mathbf w_i^s)$. Together with $\mathbf B^*\mathbf v^{s+1}=\mathbf K^*\mathbf q^{s+1}$, these are exactly the updates in \eqref{eq:lv-iteration}.
The cited theorem gives convergence of $(\mathbf U^s,\mathbf v^s)$, and therefore of $(\mathbf U^s,\mathbf q^s)$, to a fixed point. Its corrector and projection equations yield $\nabla F(\mathbf U^\star)+\mathbf K^*\mathbf q^\star=0$ and $\mathbf K_i\mathbf u_i^\star\in N_{\mathcal D_i}(\mathbf q_i^\star)$, respectively, which are the saddle-point conditions of \eqref{eq:joint-saddle}.
\end{proof}

To monitor the inner iteration, define $\boldsymbol{\rho}=\nabla F(\mathbf U)+\mathbf K^*\mathbf q=(\boldsymbol{\rho}_1,\boldsymbol{\rho}_2)$. We report the normalized stationarity diagnostic
\begin{equation}
\label{eq:stationarity-normalized}
\widehat\rho
\coloneqq
\frac{\|\boldsymbol{\rho}_1\|_2+\|\boldsymbol{\rho}_2\|_2}
     {\max\{\|\nabla_1F\|_2,\ \|\nabla_2F\|_2,\ \|\mathcal W^{*}\mathbf q_1\|_2,\ \|\nabla^{*}\mathbf q_2\|_2,\ 1\}},
\end{equation}
Its numerator vanishes exactly when $\boldsymbol{\rho}$ does, and Theorem~\ref{thm:joint-conv} implies $\widehat\rho^s\to0$ for each frozen surrogate.

\begin{rem}[Relation to other primal-dual schemes]
\label{rem:pd-family}
The iteration \eqref{eq:lv-iteration} belongs to the family of first-order primal-dual splitting methods that includes the Chambolle-Pock algorithm \cite{chambolle2011first} and the gradient-extrapolation scheme of Condat-V\~u \cite{condat2013primal,vu2013splitting}.
The Loris-Verhoeven scheme is chosen because its conditions \eqref{eq:lv-stepsizes} decouple the fidelity from the dual step, matching the step rule \eqref{eq:code-step-rule}.
The three-operator scheme PD3O \cite{yan2018new} contains it as the special case in which no additional proximable term is present, which is exactly the structure of \eqref{eq:joint-composite}. Larger dual steps are possible \cite{li2021new} but not deployed here.
\end{rem}

\section{Numerical Experiments}
\label{sec:experiments}

We first study the numerical construction of nested spherical designs,
then describe the restoration setup and comparison methods, and finally
present the image restoration results.
Additional experiments are provided in \cref{sec:additional-results}.

\subsection{Nested Spherical Designs}
\label{sec:res-nested-designs}
The nested hierarchy \eqref{eq:nested-design-hierarchy} is generated as follows: starting from a numerical spherical design $X_{N_b}$ of exactness degree $T_b$, we freeze its $N_b$ points and append $N-N_b$ new points, which are optimized so that  $X_N\supset X_{N_b}$ is a numerical spherical design of (approximately doubled) exactness degree $T$.
For this, we minimize the variational characterization functional \cite{sloan2009variational}
\begin{equation}
\label{eq:ANt}
A_{N,T}(X_N)\coloneqq \frac{4\pi}{N^2}\sum_{\ell=1}^{T}\sum_{m=-\ell}^{\ell}\Bigl|\sum_{i=1}^{N} Y_\ell^m(x_i)\Bigr|^2\ \ge\ 0
\end{equation}
over the added points only, using the trust-region method from \cite{xiao2023spherical,xiao2025spherical}.
Recall that it holds $A_{N,T}(X_N)=0$ if and only if $X_N$ is a spherical $T$-design.

We use four families of initial point sets with $N\approx(T+1)^2$ points: spiral (SP) Fibonacci points \cite{swinbank2006fibonacci}; HEALPix (HL) equal-area isolatitude points \cite{gorski2005healpix}; icosahedron-vertex (IV) subdivision meshes; and equal-area cube-centroid (EC) points, obtained by partitioning each face of the inscribed cube into pieces of equal spherical area and projecting their centroids onto $\mathbb S^2$.
For the SP family, the exactness degree doubles exactly, namely $T=2T_b$, so the chain $X_{N_{100}}\subset X_{N_{200}}\subset X_{N_{400}}$ of \cref{sec:setup} is realized.

\begin{figure}[htbp]
\centering
\begin{subfigure}{0.315\textwidth}\centering\includegraphics[width=\linewidth]{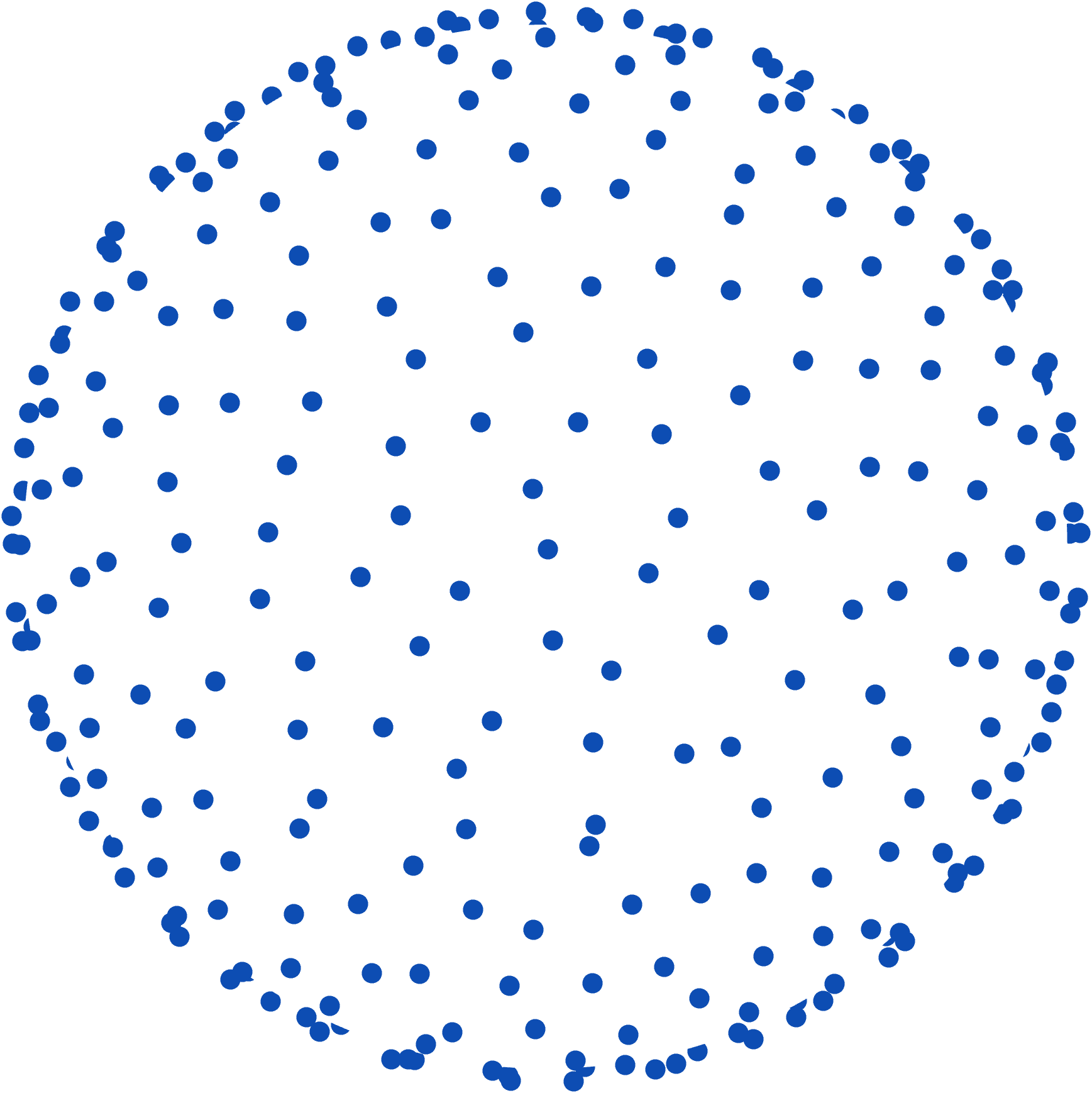}\caption{$T=20$, $441$ nodes.}\end{subfigure}\hfill
\begin{subfigure}{0.315\textwidth}\centering\includegraphics[width=\linewidth]{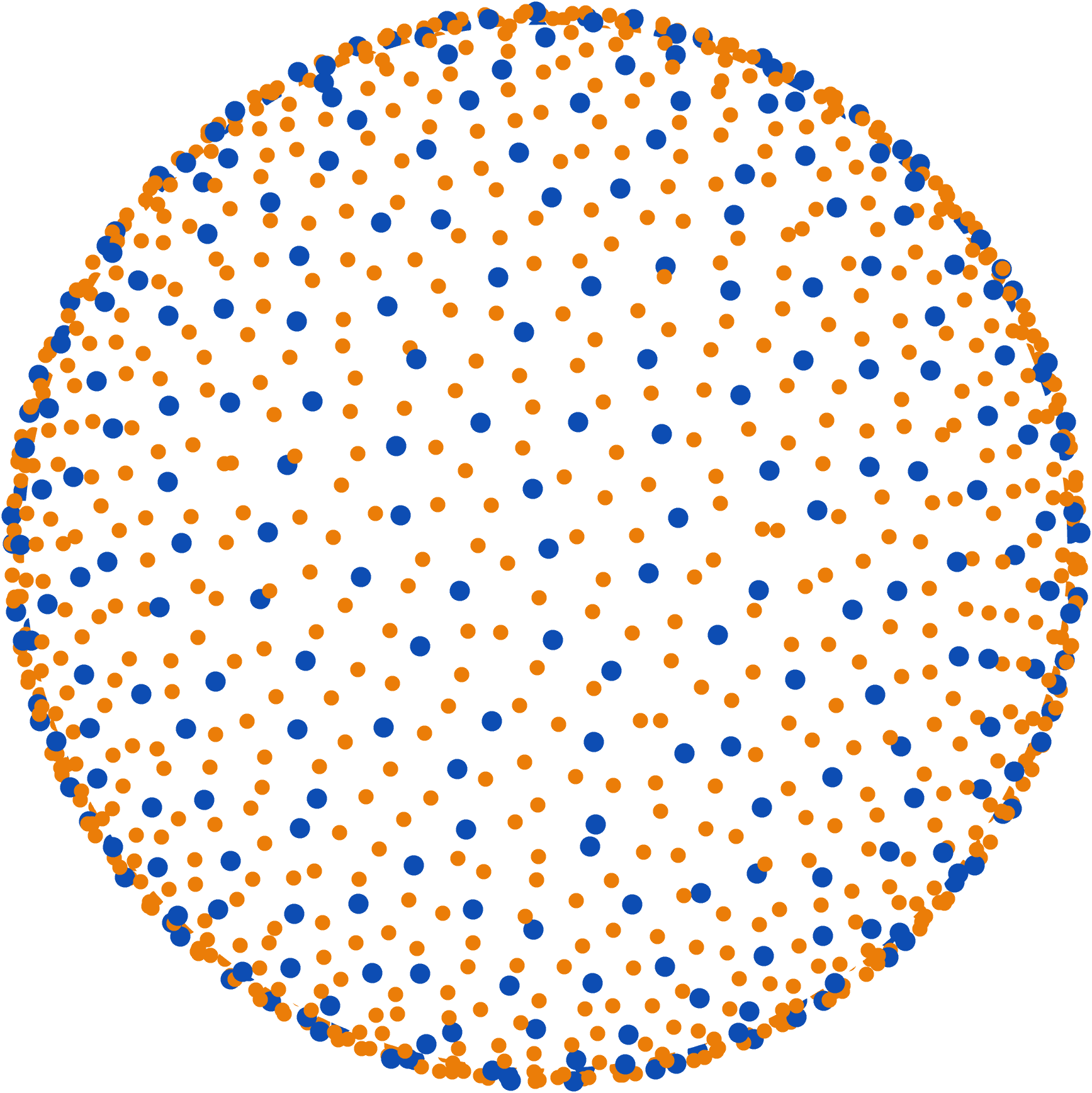}\caption{$T=40$, $1681$ nodes.}\end{subfigure}\hfill
\begin{subfigure}{0.315\textwidth}\centering\includegraphics[width=\linewidth]{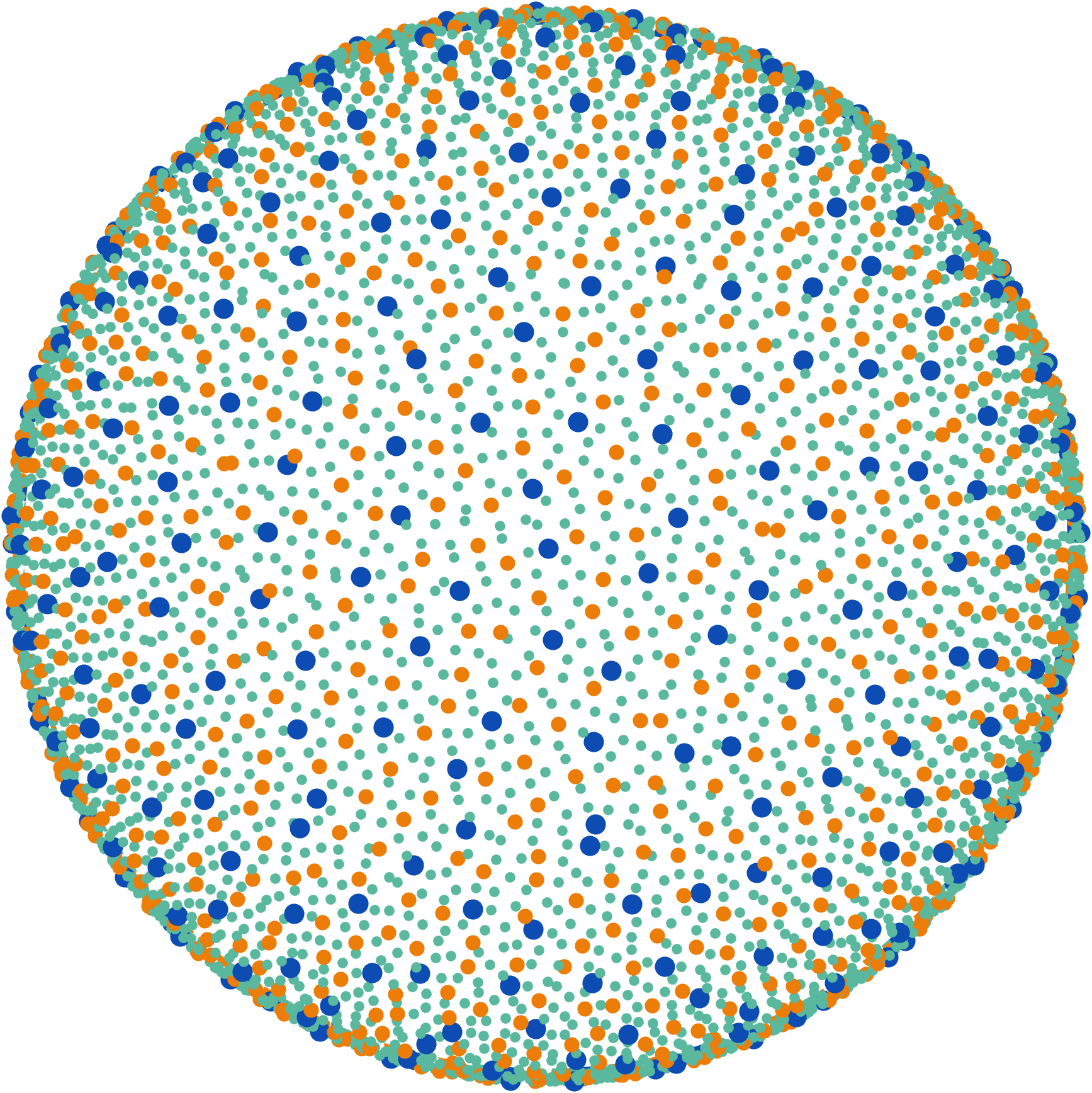}\caption{$T=80$, $6561$ nodes.}\end{subfigure}
\\[6pt]
\begin{subfigure}{0.72\textwidth}\centering\includegraphics[width=\linewidth]{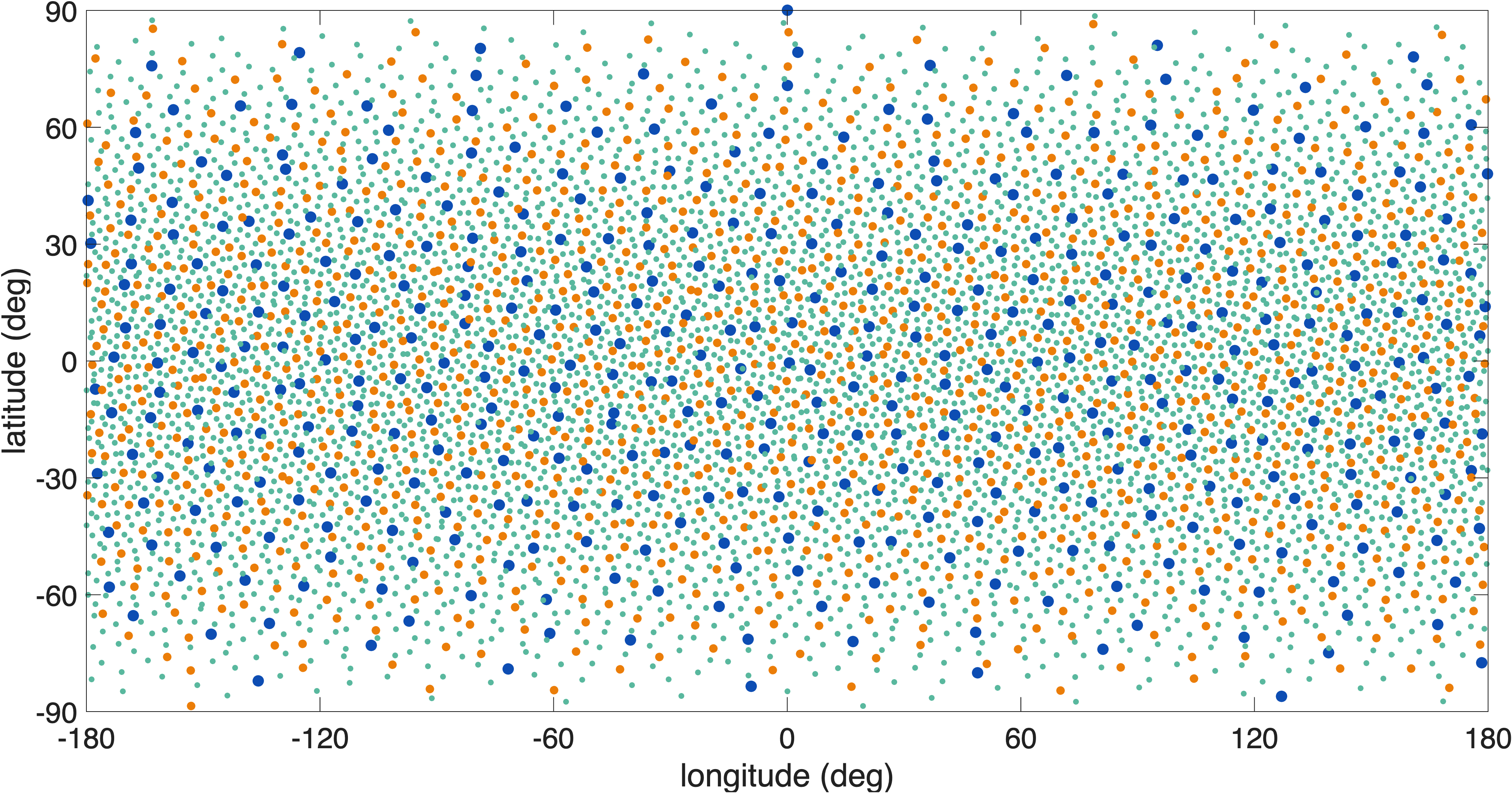}\caption{Longitude and latitude at $T=80$.}\end{subfigure}
\caption{A nested chain of the SP family: the $441$ blue nodes of the base design of degree $T=20$, the $1240$ orange nodes added at $T=40$, and the $4880$ green nodes added at $T=80$.}
\label{fig:nested-designs}
\end{figure}

\Cref{fig:nested-designs} shows the nested spherical designs chain for $T=20,40,80$ with $N=(T+1)^2$ in the SP family.
\Cref{tab:nested-designs-families} reports, for each family and level, the base $(T_b,N_b)$ that the design extends, its degree $T$ and size $N$, the total number $K_{TR}$ of trust-region CG iterations, the achieved accuracy metrics, and the time.\footnote{The nested spherical designs were constructed in MATLAB R2021b on a 64-bit Windows 10 Home desktop computer with an Intel Core i9 9820X CPU and $32$\,GB DDR4 memory.}
Besides $\sqrt{A_{N,T}(X_N)}$ and the gradient norm $\|\nabla A_{N,T}(X_N)\|_\infty$, we report the maximum relative quadrature error
\begin{equation}
\label{eq:eps-recon}
\bm\epsilon_{T,N}\coloneqq \max_{1\le i\le 100}\frac{\|\mathbf G_L\,\hat{\mathbf c}_i-\hat{\mathbf c}_i\|_2}{\|\hat{\mathbf c}_i\|_2},
\qquad
\mathbf G_L\coloneqq \tfrac{4\pi}{N}\,\mathbf Y_L^{*} \mathbf Y_L,\quad L=\lfloor T/2\rfloor.
\end{equation}
This measures how exactly the design reproduces $L^2(\mathbb S^2)$ inner products of signals bandlimited to $L=\lfloor T/2\rfloor$, the range guaranteed by Proposition~\ref{prop:design-consistency} ($T\ge 2L$).
Rows with $T_b=N_b=\text{--}$ are non-nested base designs, and $\text{--}$ in the remaining columns marks a design too small for the corresponding diagnostic. The base $(T_b,N_b)=(100,10201)$ is a standard spiral design and appears only as the base of the degree-$200$ row.

\begin{table}[p]
\centering
\caption{Nested spherical designs from four families of initial point sets (spiral SP, HEALPix HL, icosahedron vertices IV, equal-area cube centroids EC). $K_{TR}$ is the total number of trust-region CG iterations, $\bm\epsilon_{T,N}$ the quadrature reconstruction error \eqref{eq:eps-recon}, and ``s,m,h,d'' stand for second, minute, hour, day.}
\label{tab:nested-designs-families}
\resizebox{\textwidth}{!}{%
\begin{tabular}{l|cc|cc|lcccl}
\toprule
$X_N$ & $T_b$ & $N_b$ & $T$ & $N$ & $K_{TR}$ & $\sqrt{A_{N,T}(X_N)}$ & $\lVert\nabla A_{N,T}(X_N)\rVert_\infty$ & $\bm\epsilon_{T,N}$ & Time\\
\midrule
\multirow{9}{*}{SP}
 & -- & -- & 10 & 121 & 169 & 3.94E-12 & 2.44E-14 & 1.19E-11 & 5.1s\\
 & 10 & 121 & 20 & 441 & 505 & 1.89E-12 & 5.17E-15 & 9.62E-12 & 4.1m\\
 & 20 & 441 & 40 & 1681 & 1167 & 1.57E-12 & 3.77E-15 & 4.26E-12 & 6.5m\\
 & 40 & 1681 & 80 & 6561 & 3342 & 1.43E-12 & 8.30E-15 & 3.43E-12 & 11.6m\\
 & 80 & 6561 & 160 & 25921 & 5788 & 1.38E-12 & 9.17E-15 & 3.90E-12 & 27.3m\\
 & 100 & 10201 & 200 & 40401 & 4551 & 1.75E-12 & 7.02E-15 & 6.61E-12 & 48.3m\\
 & 160 & 25921 & 320 & 103041 & 22730 & 2.63E-12 & 8.28E-15 & 9.08E-12 & 8.3h\\
 & 200 & 40401 & 400 & 160801 & 27977 & 6.96E-12 & 7.59E-14 & 5.22E-11 & 13.2h\\
 & 400 & 160801 & 800 & 641601 & 97169 & 2.04E-11 & 2.84E-13 & 2.95E-10 & 8.3d\\
\midrule
\multirow{9}{*}{HL}
 & -- & -- & 2 & 12 & 44 & 7.85E-17 & 1.26E-16 & -- & 1.3s\\
 & 2 & 12 & 5 & 48 & 119 & 7.24E-12 & 3.22E-14 & 4.24E-12 & 4.6s\\
 & 5 & 48 & 12 & 192 & 262 & 3.28E-12 & 9.61E-15 & 1.39E-11 & 7.4s\\
 & 12 & 192 & 26 & 768 & 594 & 1.81E-12 & 5.96E-16 & 5.98E-12 & 21.0s\\
 & 26 & 768 & 54 & 3072 & 1849 & 1.49E-12 & 5.10E-15 & 3.83E-12 & 2.7m\\
 & 54 & 3072 & 109 & 12288 & 3999 & 1.41E-12 & 8.05E-15 & 3.27E-12 & 8.0m\\
 & 109 & 12288 & 220 & 49152 & 11530 & 1.36E-12 & 6.88E-15 & 6.26E-12 & 1.3h\\
 & 220 & 49152 & 442 & 196608 & 45561 & 5.10E-12 & 4.91E-14 & 5.46E-11 & 23.4h\\
 & 442 & 196608 & 885 & 786432 & 143209 & 3.28E-11 & 1.36E-12 & 2.52E-10 & 15.4d\\
\midrule
\multirow{8}{*}{IV}
 & -- & -- & 2 & 12 & -- & 1.22E-16 & 1.96E-16 & -- & 0.3s\\
 & 2 & 12 & 5 & 42 & 5 & 5.34E-13 & 2.84E-12 & 6.86E-16 & 1.8s\\
 & 5 & 42 & 11 & 162 & 54 & 1.19E-12 & 4.15E-14 & 1.51E-11 & 11.9s\\
 & 11 & 162 & 24 & 642 & 567 & 1.70E-12 & 1.35E-15 & 7.55E-12 & 2.5m\\
 & 24 & 642 & 49 & 2562 & 1242 & 1.56E-12 & 3.15E-15 & 4.60E-12 & 2.6m\\
 & 49 & 2562 & 100 & 10242 & 2894 & 1.40E-12 & 8.57E-15 & 3.69E-12 & 5.0m\\
 & 100 & 10242 & 201 & 40962 & 10884 & 1.66E-12 & 6.61E-15 & 6.67E-12 & 1.1h\\
 & 201 & 40962 & 403 & 163842 & 38675 & 4.23E-12 & 1.26E-13 & 3.14E-11 & 1.3d\\
\midrule
\multirow{8}{*}{EC}
 & -- & -- & 8 & 96 & 168 & 5.11E-12 & 4.69E-15 & 2.58E-12 & 19.0s\\
 & 8 & 96 & 18 & 384 & 451 & 1.85E-12 & 7.23E-15 & 9.01E-12 & 13.7s\\
 & 18 & 384 & 38 & 1536 & 968 & 1.68E-12 & 5.49E-15 & 3.98E-12 & 42.8s\\
 & 38 & 1536 & 77 & 6144 & 1982 & 1.44E-12 & 2.67E-15 & 3.60E-12 & 2.4m\\
 & 77 & 6144 & 155 & 24576 & 5954 & 1.33E-12 & 6.58E-15 & 3.19E-12 & 28.4m\\
 & 155 & 24576 & 312 & 98304 & 34627 & 4.15E-12 & 3.13E-14 & 1.03E-11 & 8.7h\\
 & 312 & 98304 & 626 & 393216 & 76582 & 4.36E-11 & 1.90E-13 & 2.14E-10 & 3.9d\\
 & 626 & 393216 & 1253 & 1572864 & 378726 & 7.06E-09 & 3.70E-12 & 3.04E-08 & 22.7d\\
\bottomrule
\end{tabular}}
\end{table}

Across all four families and up to degree $T=1253$, the nested designs reach $\sqrt{A_{N,T}}\sim10^{-12}$ (degrading to $\sim10^{-9}$ only in the largest, partially converged case), with gradient norms below $4\times10^{-12}$ and reconstruction errors $\bm\epsilon_{T,N}$ between $10^{-16}$ and $3\times10^{-10}$, rising to $3\times10^{-8}$ in that case, while exactly preserving the frozen coarse points. The levels $T=100,200,400$ thus form a single nested chain whose quadrature is exact to degree $T$, supporting the bandlimit $L=T/2$ used by the framelet transform.

\begin{rem}[Local geometry relevant to graph TV]
A small value of $A_{N,T}$ does not guarantee that the obtained nodes are locally well separated.
Since our graph TV discretization uses inverse-distance weights, such pairs can produce an abnormally large edge weight.
For the restoration graph, we therefore remove pairs whose geodesic distance is less than $h_N/2$, where $h_N=\sqrt{4\pi/N}$ denotes the nominal mean node spacing. If a node then has too few neighbors, additional neighbors satisfying the same distance condition are added.
This modification changes the graph connectivity, but not the spherical design nodes, their nesting, or the quadrature diagnostics reported above. On the degree-$400$ restoration graph, the graph directional difference and the graph distance of \cref{sec:tv-discretization-cap} follow the derivative and the geodesic distance they approximate to relative root-mean-square errors of $0.011$ and $0.005$, against $0.010$ and $0.003$ on the standard design.
\end{rem}

\subsection{Image Restoration Setup}
\label{sec:setup}
All experiments use the ETOPO1 topographic-bathymetric elevation data \cite{amante2009etopo1}, sampled on the spherical design nodes as in \cite{xiao2023spherical}.
We use the three-level hierarchy
\begin{equation}
(T_0,T_1,T_2)=(100,200,400),
\qquad
(L_0,L_1,L_2)=(50,100,200),
\end{equation}
so that the finest design has $N=160{,}801$ nodes.
 We compare two discretizations of this hierarchy: \emph{standard} spherical designs \cite{xiao2023spherical}, whose three levels are generated independently, and the \emph{nested} spherical designs from \cref{sec:res-nested-designs}, where a standard degree-$100$ base is extended by nested degree-$200$ and degree-$400$ designs (\cref{tab:nested-designs-families}).
 The framelet system uses the filter bank and subband normalization of \cite{xiao2023spherical}.

The clean reference $\mathbf u^\dagger$ is the sampled ETOPO signal, and the observations follow \eqref{eq:data-model} with the task-specific operator $\mathbf A$.
We write $\varsigma$ for the \emph{noise factor} and set the noise level to
\begin{equation}
\label{eq:noise-factor}
\sigma=\varsigma\,\max_i|(\mathbf A\mathbf u^\dagger)_i| ,
\end{equation}
evaluated on the design in use.
The tested range is $\varsigma\in\{0.05,0.075,\ldots,0.20\}$.
The solver runs on the finest level, $T=400$ and $L=200$.\footnote{The restoration experiments reported here are conducted in MATLAB R2025b on a MacBook Pro with an Apple M3 Max chip and $48$\,GB of unified memory.}

\begin{figure}[htbp]
\centering
\begin{subfigure}[t]{0.415\textwidth}
\centering
\includegraphics[width=\linewidth]{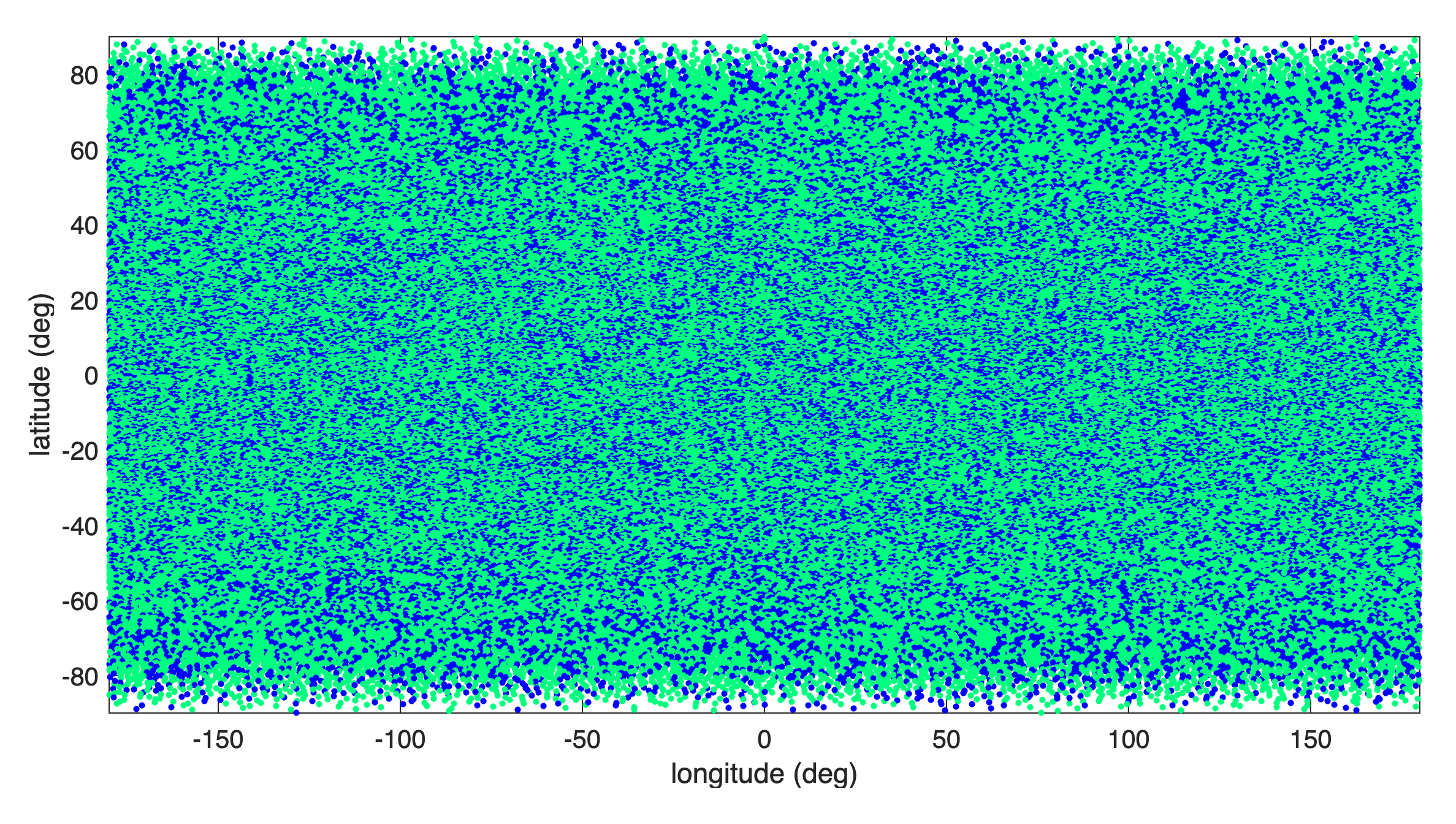}
\caption{2-D mask}
\end{subfigure}
\hfill
\begin{subfigure}[t]{0.235\textwidth}
\centering
\includegraphics[width=\linewidth]{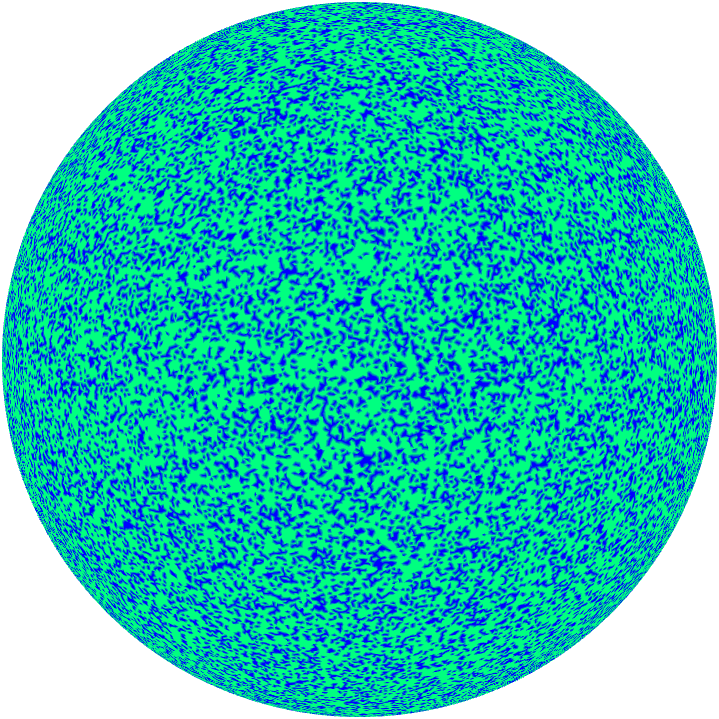}
\caption{3-D mask}
\end{subfigure}
\\[6pt]
\includegraphics[width=0.26\linewidth]{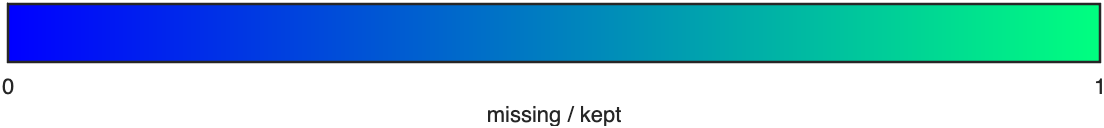}
\caption{Inpainting sampling mask on the nested design (1 for observed nodes and 0 for missing nodes) as a 2-D longitude-latitude map and a 3-D spherical view.}
\label{fig:res-inpainting-mask}
\end{figure}

The four reported tasks use the forward operators listed below, applied with $\mathbf A_1=\mathbf A_2=\mathbf A$ so that the model fits $\mathbf A(\mathbf u_1+\mathbf u_2)\approx \mathbf f$.
All operators are applied matrix-free, with the spherical Fourier transform $\mathcal F$ and its inverse evaluated by the adjoint NFSFT and the NFSFT \cite{keiner2008fast} as in \cref{sec:sph-harmonics}.
\begin{itemize}[leftmargin=*]
	\item \textbf{Denoising:} $\mathbf A=\mathbf I$, with measurement size $m=N$.
	
	\item \textbf{Inpainting:} $\mathbf A=\mathbf M$, with $m=N$. The mask, shown in \cref{fig:res-inpainting-mask}, keeps a uniformly random fraction $\rho=0.7$ of the nodes: we select an observed index set $\mathcal I_{\mathrm{obs}}\subset[N]$ uniformly without replacement, with $n_{\mathrm{obs}}=|\mathcal I_{\mathrm{obs}}|=\operatorname{round}(\rho N)$, and define
	\begin{equation}
		\label{eq:inpainting-mask}
		\mathbf M=\diag(m_1,\ldots,m_N),\qquad
		m_i=
		\begin{cases}
			1,&i\in\mathcal I_{\mathrm{obs}},\\
			0,&i\notin\mathcal I_{\mathrm{obs}}.
		\end{cases}
	\end{equation}
	Note that the noise in \eqref{eq:data-model} is $\boldsymbol\nu=\mathbf M\boldsymbol\epsilon$ with $\boldsymbol\epsilon\sim\mathcal N(0,\sigma^2\mathbf I_N)$.
	
	\item \textbf{Deblurring (zonal PSF):} $\mathbf A=\mathbf H=\mathcal F^{-1}\mathbf D_h\mathcal F$, with $m=N$. A zonal point spread function depends only on the angular distance, so by the Funk-Hecke formula \cite{freeden1998constructive} convolution with it is diagonal in the harmonic domain, with one multiplier $\widehat K_\ell$ per degree collected in $\mathbf D_h=\operatorname{diag}(\widehat K_\ell)$. We use the Gaussian multiplier $\widehat K_\ell=\exp(-\tfrac12(\ell/\ell_c)^2)$ with cutoff $\ell_c=36$ at spectral degree $200$. It is real, so $\mathbf H^*=\mathbf H$.
	
	\item \textbf{Super-resolution:} $\mathbf A=\mathbf D\mathbf H$, where $\mathbf H$ applies the zonal blur and $\mathbf D$ downsamples to the level-1 design ($T_1=200$), so that $m=N_c=40{,}401<N$. The downsampler $\mathbf D$ evaluates the bandlimited interpolant of the fine samples at the coarse nodes. On the nested design, $X_{N_1,T_1}\subset X_{N_2,T_2}$, so downsampling the blurred field amounts to restricting its fine-grid values to the coarse measurement points.
\end{itemize}

We write $\mathbf A^*$ for the Euclidean adjoint of $\mathbf A$, which is applied matrix-free with the same transforms as $\mathbf A$.
The data of the super-resolution task lie on the coarse design, whose quadrature weight $4\pi/m$ differs from the weight $4\pi/N$ of the fine design on which the penalties are measured. Writing the fidelity as the discretized $L^2(\mathbb S^2)$ norm on the measurement design, relative to the fine-design norms, introduces the factor
\begin{equation}
	\label{eq:alpha}
	\alpha\coloneqq\frac{N}{m},
\end{equation}
and all runs use the fidelity
\begin{equation}
	\label{eq:fidelity}
	F(\mathbf u_1,\mathbf u_2)
	=\frac{\alpha}{2}
	\|\mathbf A(\mathbf u_1+\mathbf u_2)-\mathbf f\|_2^2,
\end{equation}
with the framelet and TV penalties of \eqref{eq:surrogate-Jk} unchanged. For denoising, inpainting and deblurring, $m=N$, so $\alpha=1$ and \eqref{eq:fidelity} is the fidelity of \eqref{eq:surrogate-Jk}. For super-resolution, $\alpha=N/N_c=160801/40401\approx3.98012$. The factor keeps $\mu$ and $c$ on comparable scales across tasks; it is equivalent to dividing both by $\alpha$. In Algorithm~\ref{alg:joint-lv}, with $\mathbf r=\mathbf A(\mathbf u_1+\mathbf u_2)-\mathbf f$, the two data-gradient blocks are $\alpha\,\mathbf P_{\Pi_L^N}\mathbf A^*\mathbf r$ and $\alpha\,\mathbf A^*\mathbf r$, and a valid Lipschitz bound is $2\alpha\|\mathbf A\|^2$. For super-resolution, the scaled backprojection $\alpha\mathbf A^*\mathbf f$ serves as a reference reconstruction on the fine design.
For the step sizes, we estimate $\|\mathbf A\|$ and $B_{\mathcal W}$ by power iterations and infer $B_\nabla$ from \eqref{eq:K-bound}.
For the experiments in \cref{sec:results}, we take $K_{\max}=3$ and $S_{\max}=8$. As implementation checks on the nested design, the framelet and harmonic transforms invert to relative errors of $3.0\times10^{-12}$ and $2.4\times10^{-12}$, and the discrete divergence satisfies $\mathrm{div}=-\nabla^{*}$ to a relative error of $9.3\times10^{-13}$, as assumed in Theorem~\ref{thm:joint-conv}.

We write $\operatorname{Re}$ and $\operatorname{Im}$ for the real
and imaginary parts, respectively.
Let $\mathbf u^0$ and $\mathbf p$ be the image and unit-ball dual
variable obtained from the TV initialization with weight $\mu_0$,
starting from $\operatorname{Re}(\alpha\mathbf A^*\mathbf f)$
and zero dual variable.
For each task and noise level, $\mu_0$ and the number of initialization
iterations are fixed during the search for $(\mu,c)$.
We initialize Algorithm~\ref{alg:joint-lv} with
\begin{equation*}
  \mathbf u_1^0=\mathbf P_{\Pi_d^N}\mathbf u^0,\qquad
  \mathbf u_2^0=\mathbf u^0-\mathbf u_1^0,\qquad
  \boldsymbol{\Gamma}^0=\Gamma(\mathbf P_{\Pi_L^N}\mathbf u^0).
\end{equation*}
The dual variables start at $\mathbf q_1^0=\mathbf 0$ and
$\mathbf q_2^0=\mu\mathbf p$.
We use $d=25$ for all four tasks.

\paragraph{Quality Metric}
We measure reconstruction quality by the signal-to-noise ratio, in decibels,
\begin{equation}
\mathrm{SNR}(\hat{\mathbf u})=20\log_{10}\frac{\|\mathbf u^\dagger\|_2}{\|\mathbf u^\dagger-\hat{\mathbf u}\|_2},
\label{eq:snr}
\end{equation}
where $\mathbf u^\dagger$ is the clean reference and both norms run over all $N$ nodes of the design grid. For inpainting, the SNR includes the missing nodes after reconstruction. For super-resolution, the SNR is evaluated after lifting the estimate from the low-resolution grid to the design grid. For a region $\Omega\subset\mathbb S^2$, we write $\mathrm{SNR}_\Omega$ for \eqref{eq:snr} with both norms restricted to the design nodes in $\Omega$.

\paragraph{Bandlimit Ceiling}
The reference is not bandlimited: its part outside $\Pi_L^N$ has relative norm $\|\mathbf u^\dagger-\mathbf P_{\Pi_L^N}\mathbf u^\dagger\|_2/\|\mathbf u^\dagger\|_2\approx0.087$ on the nested design ($0.088$ on the standard design). Since the design is exact to degree $T=2L$, Proposition~\ref{prop:design-consistency} makes $\mathbf P_{\Pi_L^N}$ the orthogonal projection in the Euclidean inner product on the nodes, so every reconstruction $\hat{\mathbf u}\in\Pi_L^N$ satisfies
\begin{equation}
\label{eq:bandlimit-ceiling}
\mathrm{SNR}(\hat{\mathbf u})\le-20\log_{10}0.087\approx21.2\,\mathrm{dB}.
\end{equation}
A reconstruction can exceed this value only through content outside $\Pi_L^N$, which in the joint model is carried by the TV component $\mathbf u_2$.

\subsubsection{Baselines}
\label{sec:baselines}

We compare our model with the following methods.
\begin{itemize}[leftmargin=*]
\item \emph{Nearest-neighbor fill} (NN; inpainting): each missing node takes the value of the nearest observed node in the neighborhood graph of the design, found breadth-first by graph shells.
\item \emph{Tikhonov regularization} \cite{tikhonov1963solution} (deblurring, super-resolution): the minimizer of $\|\mathbf A\mathbf u-\mathbf f\|_2^2+\mu_{\mathrm{tik}}\|\mathbf u\|_2^2$, computed in closed form in the harmonic domain through the Wiener-type gain $\overline{\widehat K_\ell}/(|\widehat K_\ell|^2+\mu_{\mathrm{tik}})$, with $\mu_{\mathrm{tik}}$ selected using a rule based on the Morozov discrepancy principle \cite{engl1996regularization} from the known noise level (and $\mu_{\mathrm{tik}}=10^{-6}$ in noise-free runs, approximating the pseudo-inverse).
For super-resolution, the observation is expanded through degree $100$, with higher-degree coefficients set to zero before reconstruction on the fine design.
\item \emph{TV-only} and \emph{framelet-only}. We compare the joint reconstruction with each single prior using its own solver.
For TV-only, the primal iteration starts from the backprojection $\operatorname{Re}(\alpha\mathbf A^*\mathbf f)$ for all four tasks, with $\alpha$ defined in \eqref{eq:alpha}, and the dual variable starts from zero.
For framelet-only, on inpainting we obtain $\mathbf u_1\in\Pi_L^N$ alone; on deblurring and super-resolution we fix $\mathbf u_2=\operatorname{Re}(\alpha\mathbf A^{*}\mathbf f)$ and add to it the reconstruction obtained by thresholding the wavelet coefficients of $\mathbf u_1$, starting from $\mathbf u_1^0=\mathbf 0$; and on denoising we use the spherical framelet denoising procedure of \cite{xiao2023spherical}, which splits the data into its projection part in $\Pi_L^N$ and its residual part, and thresholds both.
\item \emph{BM3D pipelines} \cite{dabov2007image}. BM3D groups similar image patches and filters them jointly.
We linearly interpolate the node values onto an equirectangular longitude-latitude grid ($401\times802$ pixels for fine-grid inputs), apply MATLAB BM3D 4.0.3, and bilinearly interpolate the result back to the design nodes. This projection distorts the polar regions, which \cref{sec:supp-highlat} examines.
The column ``BM3D'' applies the pipeline directly to the observation, zero-filled for inpainting. For super-resolution, this column uses $\operatorname{Re}(\mathbf f)$ from the coarse design on a $201\times402$ raster. NN+BM3D applies BM3D to the nearest-neighbor fill for inpainting, and Tik+BM3D applies it to the Tikhonov estimate for deblurring and super-resolution.
We normalize the projected input and reference using the input range and clip both to $[0,1]$. The BM3D noise level is the standard deviation of their difference, with a lower bound of $10^{-6}$. The reference is the noise-free observation for BM3D applied directly to the data and the clean terrain for NN+BM3D and Tik+BM3D.
\end{itemize}
For the noisy comparisons in \cref{sec:results}, we examine whether the joint model improves reconstruction over TV-only and framelet-only when each method is tuned separately.
For each task and noise level, we use coarse-to-fine searches on the nested hierarchy for $(\mu,c)$ in the joint model, $\mu_{\mathrm{TV}}$ in TV-only, and $c_{\mathrm{framelet}}$ in \eqref{eq:threshold-map-general} for framelet-only.
All three methods use the same observation, and we select the weights and iteration counts giving the highest SNR \eqref{eq:snr} against $\mathbf u^\dagger$ among the tested settings.
For the joint model, we test $S=1,\ldots,S_{\max}$ and $K=1,\ldots,K_{\max}$.
The resulting weights for the joint model and the single priors are listed in \cref{tab:params,tab:params-single}, respectively, and reused unchanged on the standard design.

\begin{table}[htbp]
	\centering
	\small
	\caption{Weights of the joint model at the tested noise levels: TV weight $\mu$ and shrinkage scalar $c$ of \eqref{eq:threshold-map-general}.}
	\label{tab:params}
	\setlength{\tabcolsep}{2pt}
	\resizebox{\linewidth}{!}{%
	\begin{tabular}{ll|ccccccc}
		\toprule
		Task & & \multicolumn{7}{c}{$\varsigma$} \\
		\cmidrule(l){3-9}
		& & $0.05$ & $0.075$ & $0.10$ & $0.125$ & $0.15$ & $0.175$ & $0.20$ \\
		\midrule
		\multirow{2}{*}{Denoising} & $\mu$ & 0.8354 & 1.407 & 2.036 & 2.712 & 3.354 & 4.001 & 4.82 \\
		& $c$ & 0.1075 & 0.04359 & 0.02656 & 0.01183 & 0.003807 & 0.003516 & 0.002 \\
		\midrule
		\multirow{2}{*}{Inpainting} & $\mu$ & 1.3 & 2.174 & 3.083 & 4.042 & 4.936 & 5.952 & 6.94 \\
		& $c$ & 0.006719 & 0.001562 & $1.6\times10^{-5}$ & $2.5\times10^{-12}$ & $4\times10^{-6}$ & 0.04866 & 0.189 \\
		\midrule
		\multirow{2}{*}{Deblurring} & $\mu$ & 0.2688 & 0.5516 & 0.9859 & 1.567 & 1.977 & 2.576 & 3.025 \\
		& $c$ & 0.015 & $1.309\times10^{-11}$ & $2.455\times10^{-13}$ & $5.873\times10^{-14}$ & $7.319\times10^{-14}$ & $4.195\times10^{-14}$ & $1\times10^{-13}$ \\
		\midrule
		\multirow{2}{*}{Super-resolution} & $\mu$ & 0.4324 & 0.7961 & 1.713 & 2.509 & 3.27 & 4.092 & 2.805 \\
		& $c$ & 0.005 & $1.25\times10^{-7}$ & $2.46\times10^{-13}$ & $1.316\times10^{-13}$ & $1.097\times10^{-13}$ & $9.4\times10^{-14}$ & 0.01189 \\
		\bottomrule
	\end{tabular}%
	}
\end{table}

\begin{table}[htbp]
	\centering
	\small
	\caption{Weights of the single-prior methods at the tested noise levels: TV-only weight $\mu_{\mathrm{TV}}$ and framelet-only shrinkage scalar $c_{\mathrm{framelet}}$ of \eqref{eq:threshold-map-general}.}
	\label{tab:params-single}
	\setlength{\tabcolsep}{2pt}
	\resizebox{\linewidth}{!}{%
	\begin{tabular}{ll|ccccccc}
		\toprule
		Task & & \multicolumn{7}{c}{$\varsigma$} \\
		\cmidrule(l){3-9}
		& & $0.05$ & $0.075$ & $0.10$ & $0.125$ & $0.15$ & $0.175$ & $0.20$ \\
		\midrule
		\multirow{2}{*}{Denoising} & $\mu_{\mathrm{TV}}$ & 0.875 & 1.593 & 2.2 & 2.856 & 3.61 & 5.281 & 6 \\
		& $c_{\mathrm{framelet}}$ & 0.7135 & 0.78 & 0.8409 & 1 & 1.189 & 1.414 & 1.414 \\
		\midrule
		\multirow{2}{*}{Inpainting} & $\mu_{\mathrm{TV}}$ & 1.2 & 2 & 2.888 & 3.84 & 4.848 & 5.506 & 6.75 \\
		& $c_{\mathrm{framelet}}$ & 0.43 & 0.5 & 0.6 & 0.8409 & 1 & 1.189 & 1.414 \\
		\midrule
		\multirow{2}{*}{Deblurring} & $\mu_{\mathrm{TV}}$ & 0.1592 & 0.3179 & 0.5165 & 0.7129 & 1.017 & 1.257 & 1.575 \\
		& $c_{\mathrm{framelet}}$ & $8.679\times10^{-12}$ & $5.555\times10^{-12}$ & $2.946\times10^{-12}$ & $2.357\times10^{-12}$ & $1.964\times10^{-12}$ & $1.683\times10^{-12}$ & $1.534\times10^{-12}$ \\
		\midrule
		\multirow{2}{*}{Super-resolution} & $\mu_{\mathrm{TV}}$ & 0.2846 & 0.5428 & 0.8816 & 1.254 & 1.655 & 2.073 & 2.562 \\
		& $c_{\mathrm{framelet}}$ & $1.23\times10^{-11}$ & $8.199\times10^{-12}$ & $4.348\times10^{-12}$ & $3.479\times10^{-12}$ & $4.1\times10^{-12}$ & $3.514\times10^{-12}$ & $3.075\times10^{-12}$ \\
		\bottomrule
	\end{tabular}%
	}
\end{table}

\subsection{Restoration Results}

\label{sec:results}

For each task we report the joint reconstruction, the two single-prior comparison methods, the appropriate classical baselines and the BM3D pipelines of \cref{sec:baselines}. All results are reported as the SNR \eqref{eq:snr}, and \cref{sec:supp-highlat} reports the regional SNR at high latitudes together with north- and south-polar views. \Crefrange{tab:res-denoising}{tab:res-superresolution} report the four tasks on the nested design, which is the subject of this paper, and \cref{tab:supp-std-snr} reports the same comparison on the standard design. In these tables the strongest entry per row is in bold and the second strongest is underlined; the ``Observed'' and ``Adjoint'' columns are not ranked. Each design uses its own sampling of $\mathbf u^\dagger$, its own observations, and its own baselines.

\begin{table}[htbp]
\centering
\caption{Denoising: reconstruction SNR (dB) on the nested design. ``Observed'' is the noisy image.}
\label{tab:res-denoising}
\small
\begin{tabular}{cccccc}
\toprule
$\varsigma$ & Observed & Framelet-only & TV-only & Joint & BM3D \\
\midrule
 0.050 & 20.44 & 22.95 & \underline{24.34} & \textbf{24.40} & 22.24 \\
 0.075 & 16.92 & 20.39 & \underline{22.22} & \textbf{22.31} & 20.87 \\
 0.100 & 14.42 & 18.63 & \underline{20.87} & \textbf{20.96} & 19.77 \\
 0.125 & 12.49 & 17.36 & \underline{19.89} & \textbf{19.98} & 18.83 \\
 0.150 & 10.90 & 16.42 & \underline{19.15} & \textbf{19.23} & 18.01 \\
 0.175 & 9.56 & 15.74 & \underline{18.56} & \textbf{18.62} & 17.26 \\
 0.200 & 8.40 & 15.26 & \underline{18.08} & \textbf{18.12} & 16.57 \\
\bottomrule
\end{tabular}
\end{table}

\begin{table}[htbp]
\centering
\caption{Inpainting: reconstruction SNR (dB) on the nested design. ``Observed'' is the zero-filled observation.}
\label{tab:res-inpainting}
\small
\resizebox{\textwidth}{!}{%
\begin{tabular}{cccccccc}
\toprule
$\varsigma$ & Observed & NN & Framelet-only & TV-only & Joint & BM3D & NN+BM3D \\
\midrule
 0.050 & 5.03 & 15.61 & 17.96 & \underline{20.35} & \textbf{20.51} & 7.63 & 19.27 \\
 0.075 & 4.79 & 12.83 & 16.49 & \underline{19.11} & \textbf{19.28} & 7.61 & 17.94 \\
 0.100 & 4.49 & 10.63 & 15.47 & \underline{18.20} & \textbf{18.34} & 7.61 & 16.67 \\
 0.125 & 4.13 & 8.84 & 14.86 & \underline{17.49} & \textbf{17.61} & 7.63 & 15.50 \\
 0.150 & 3.72 & 7.34 & 14.47 & \underline{16.92} & \textbf{17.01} & 7.65 & 14.43 \\
 0.175 & 3.29 & 6.05 & 14.23 & \underline{16.44} & \textbf{16.54} & 7.66 & 13.46 \\
 0.200 & 2.83 & 4.92 & 14.04 & \underline{16.05} & \textbf{16.14} & 7.64 & 12.56 \\
\bottomrule
\end{tabular}}
\end{table}

\begin{table}[htbp]
\centering
\caption{Deblurring: reconstruction SNR (dB) on the nested design. ``Observed'' is the blurred noisy image.}
\label{tab:res-deblurring}
\small
\resizebox{\textwidth}{!}{%
\begin{tabular}{cccccccc}
\toprule
$\varsigma$ & Observed & Tikhonov & Framelet-only & TV-only & Joint & BM3D & Tik+BM3D \\
\midrule
 0.050 & 15.34 & 16.78 & 17.50 & \underline{17.82} & \textbf{17.84} & 16.34 & 17.22 \\
 0.075 & 14.11 & 16.20 & 17.06 & \underline{17.42} & \textbf{17.44} & 16.15 & 16.59 \\
 0.100 & 12.82 & 15.34 & 16.70 & \underline{17.09} & \textbf{17.11} & 15.92 & 15.95 \\
 0.125 & 11.57 & 14.95 & 16.39 & \underline{16.82} & \textbf{16.83} & 15.66 & 15.46 \\
 0.150 & 10.42 & 14.44 & 16.13 & \underline{16.58} & \textbf{16.59} & 15.38 & 14.93 \\
 0.175 & 9.37 & 13.90 & 15.89 & \underline{16.36} & \textbf{16.37} & 15.07 & 14.51 \\
 0.200 & 8.40 & 13.36 & 15.67 & \underline{16.16} & \textbf{16.18} & 14.74 & 14.06 \\
\bottomrule
\end{tabular}}
\end{table}

\begin{table}[htbp]
\centering
\caption{Super-resolution: reconstruction SNR (dB) on the nested design. The observation lies on the coarse grid and is not scored. ``Adjoint'' is the scaled backprojection $\alpha\mathbf A^*\mathbf f$ with $\alpha$ from \eqref{eq:alpha}.}
\label{tab:res-superresolution}
\small
\resizebox{\textwidth}{!}{%
\begin{tabular}{cccccccc}
\toprule
$\varsigma$ & Adjoint & Tikhonov & Framelet-only & TV-only & Joint & BM3D & Tik+BM3D \\
\midrule
 0.050 & 15.24 & 16.51 & 17.18 & \underline{17.48} & \textbf{17.50} & 16.05 & 16.83 \\
 0.075 & 15.20 & 15.73 & 16.67 & \underline{17.02} & \textbf{17.04} & 15.90 & 16.06 \\
 0.100 & 15.13 & 14.74 & 16.26 & \underline{16.65} & \textbf{16.67} & 15.74 & 15.27 \\
 0.125 & 15.05 & 14.26 & 15.91 & \underline{16.33} & \textbf{16.35} & 15.55 & 14.66 \\
 0.150 & 14.96 & 13.63 & 15.61 & \underline{16.05} & \textbf{16.08} & 15.35 & 14.09 \\
 0.175 & 14.85 & 13.03 & 15.34 & \underline{15.79} & \textbf{15.83} & 15.14 & 13.44 \\
 0.200 & 14.73 & 12.27 & 15.08 & \underline{15.56} & \textbf{15.58} & 14.93 & 12.95 \\
\bottomrule
\end{tabular}}
\end{table}

\begin{figure}[htbp]
\centering
\begin{subfigure}[t]{0.235\textwidth}\centering\includegraphics[width=\linewidth]{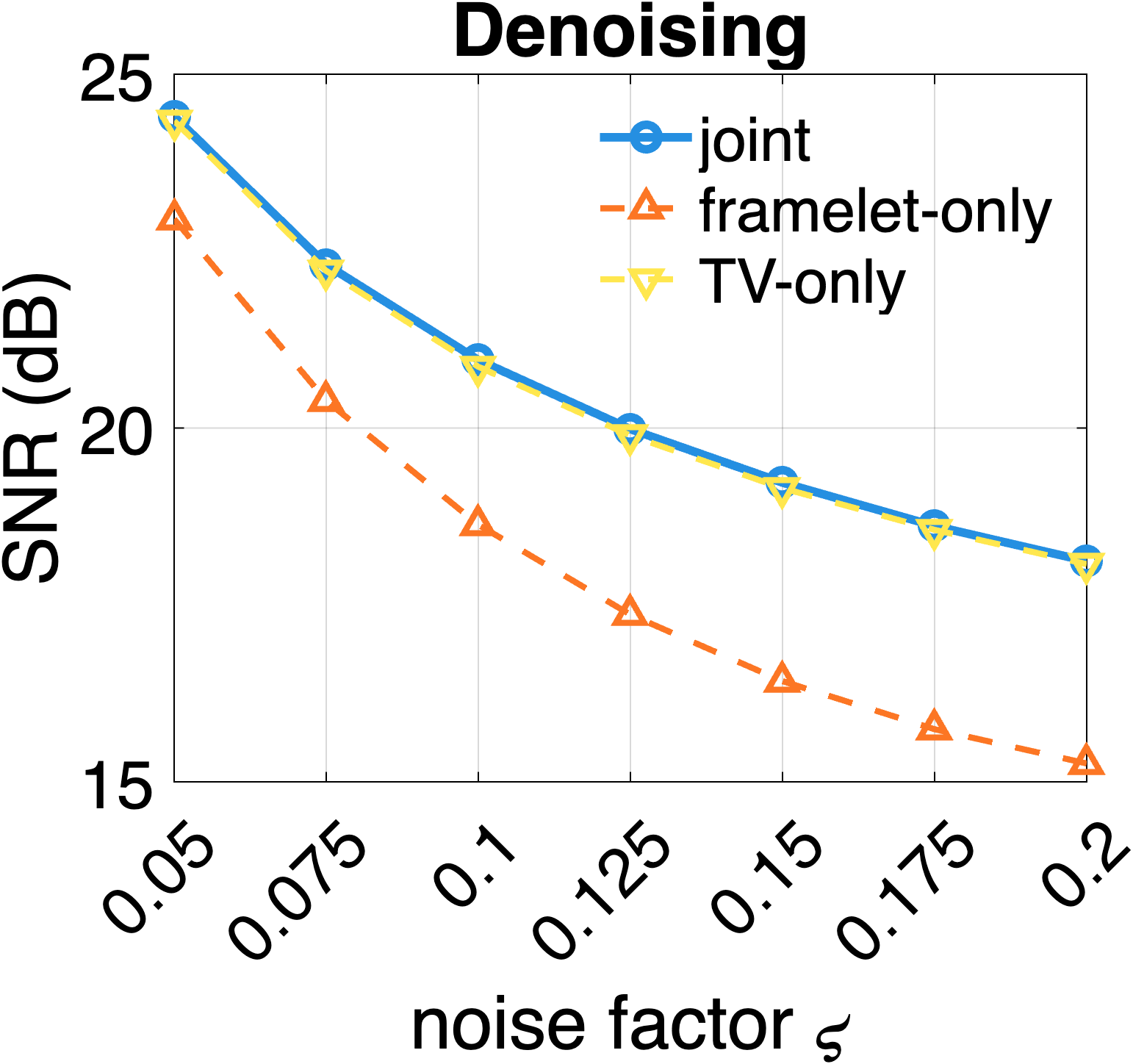}\caption{denoising}\end{subfigure}\hfill
\begin{subfigure}[t]{0.235\textwidth}\centering\includegraphics[width=\linewidth]{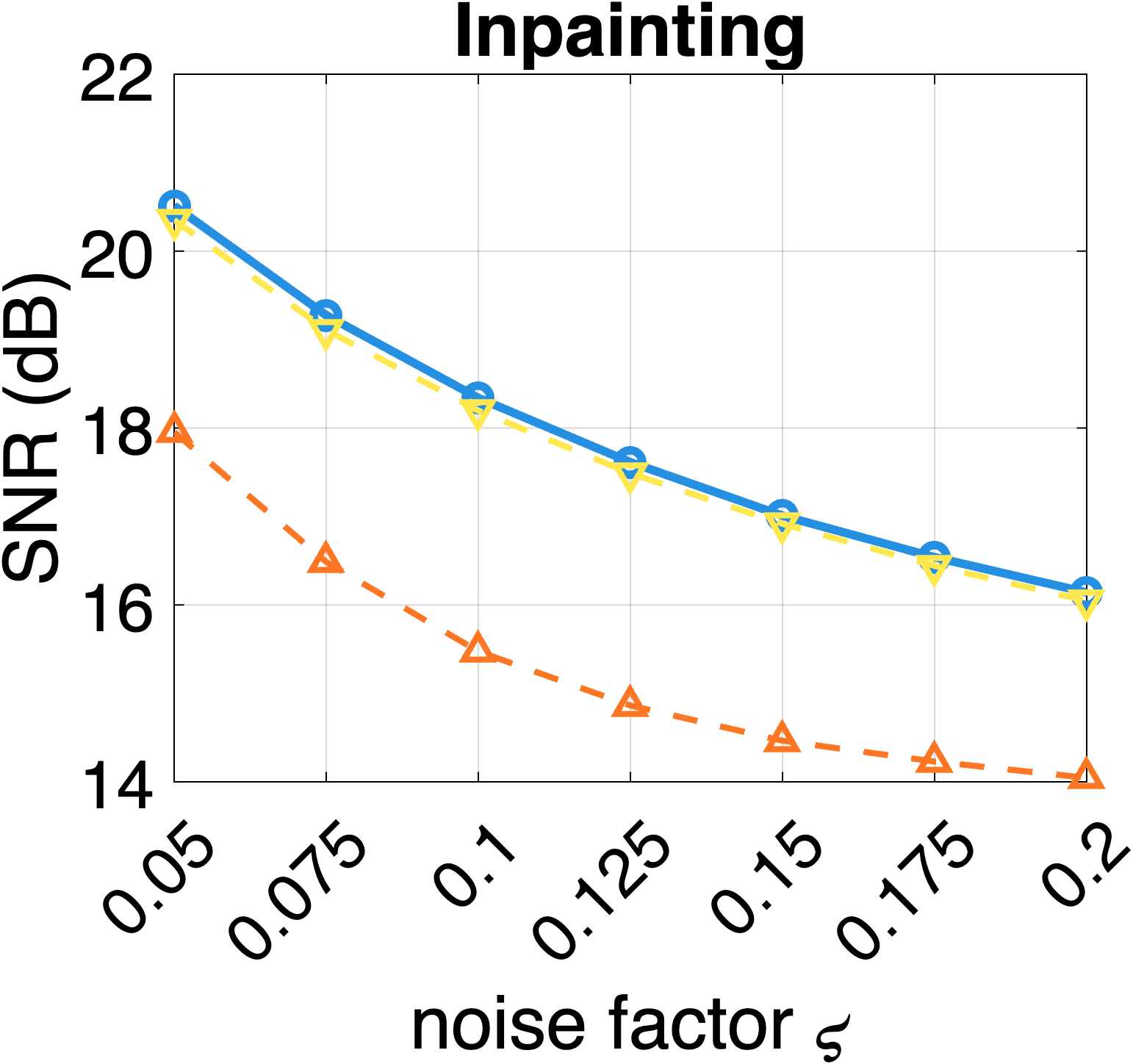}\caption{inpainting}\end{subfigure}\hfill
\begin{subfigure}[t]{0.235\textwidth}\centering\includegraphics[width=\linewidth]{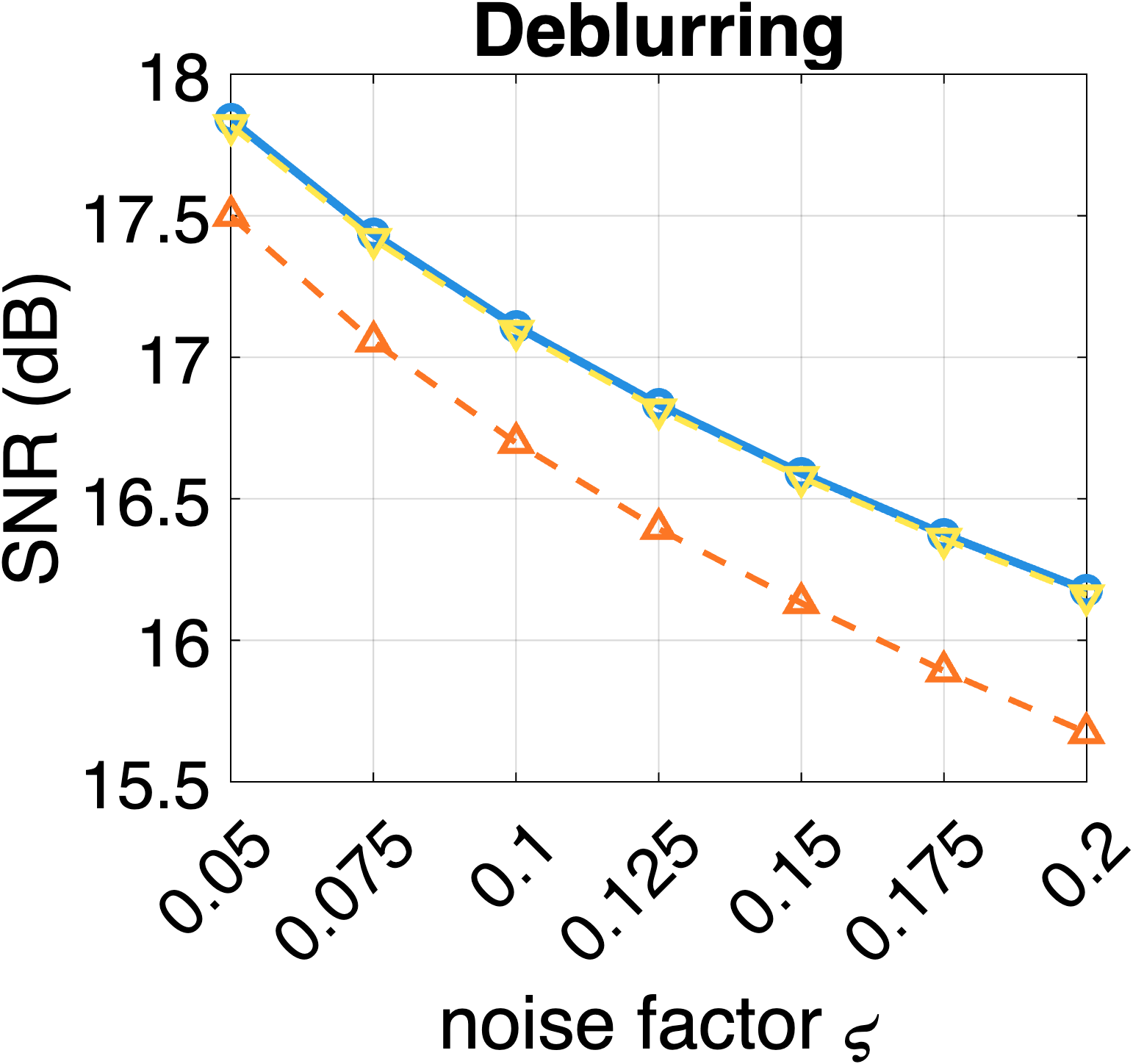}\caption{deblurring}\end{subfigure}\hfill
\begin{subfigure}[t]{0.235\textwidth}\centering\includegraphics[width=\linewidth]{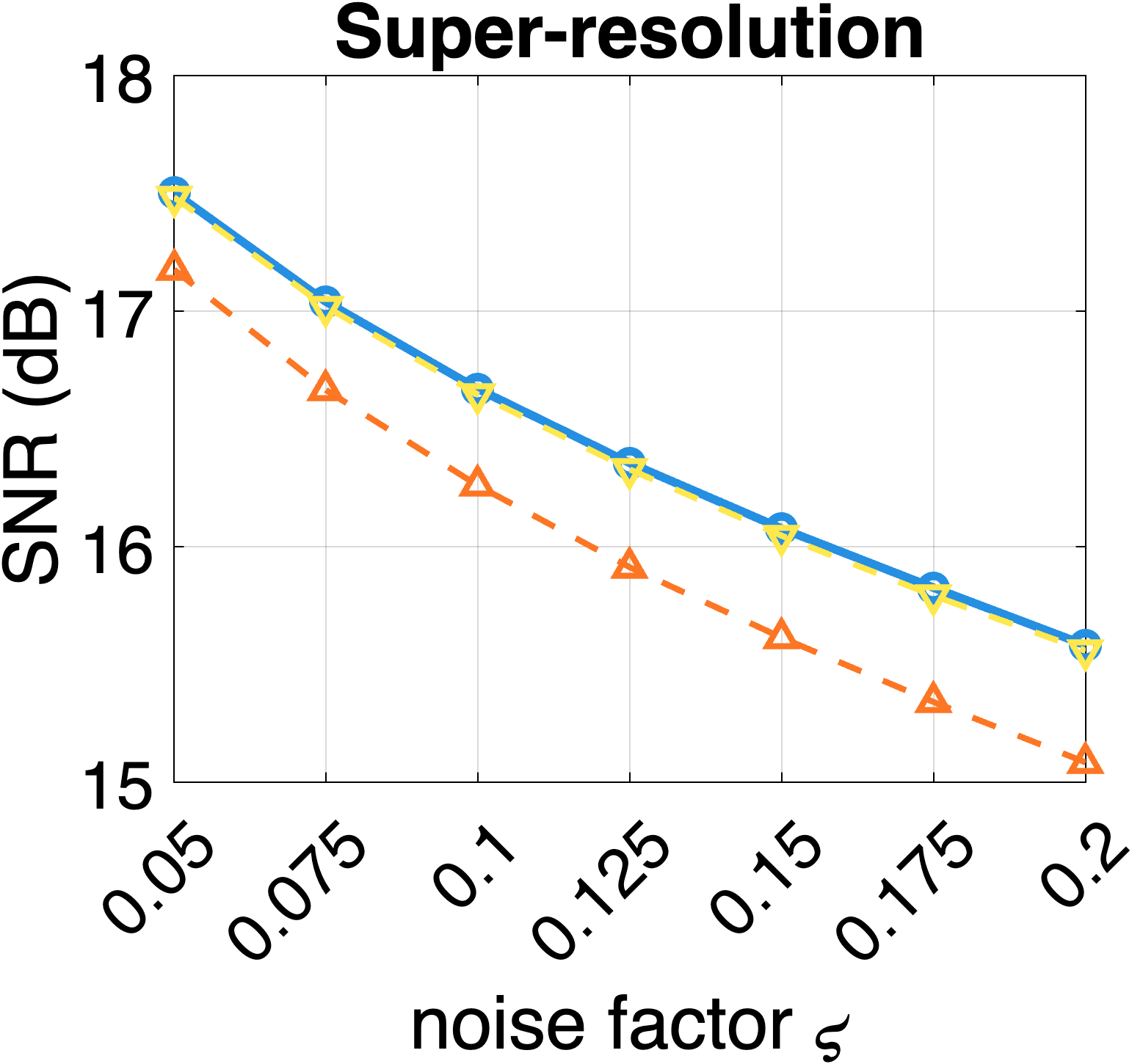}\caption{super-resolution}\end{subfigure}
\caption{Reconstruction SNR versus the noise factor $\varsigma$ on the nested design, for the separately tuned joint model, TV-only, and framelet-only.}
\label{fig:joint-snr}
\end{figure}

Across the four tasks and seven noise levels on the nested design, the joint reconstruction has higher SNR than both separately tuned single-prior methods in all $28$ cases, with gains over the stronger single prior of $0.01$ to $0.17$\,dB to the precision shown in \crefrange{tab:res-denoising}{tab:res-superresolution}. On denoising (\cref{tab:res-denoising}) the joint method leads at all seven noise levels. At $\varsigma=0.05$ and $0.075$ it reaches $24.40$ and $22.31$\,dB, above the bandlimit ceiling \eqref{eq:bandlimit-ceiling} that no reconstruction in $\Pi_L^N$ can pass, so exceeding this ceiling requires the TV component. On inpainting (\cref{tab:res-inpainting}) it also leads at all seven noise levels; at $\varsigma=0.20$ it reaches $16.14$\,dB, compared with $16.05$\,dB for TV-only and $14.04$\,dB for framelet-only. On deblurring and super-resolution (\cref{tab:res-deblurring,tab:res-superresolution}), the joint model stays close to TV-only and gives higher SNR at every tested noise level. In \cref{fig:joint-snr}, TV-only is the stronger single prior throughout, while the joint curve stays above both single-prior curves.

Every joint experiment also improves on the corresponding BM3D pipeline. For inpainting the relevant comparison is NN+BM3D, since BM3D applied to the zero-filled data is limited by the mask rather than by the noise and stays near $7.6$\,dB at every noise level.

\begin{figure}[htbp]
\centering
\begin{subfigure}[t]{0.235\textwidth}\centering\includegraphics[width=\linewidth]{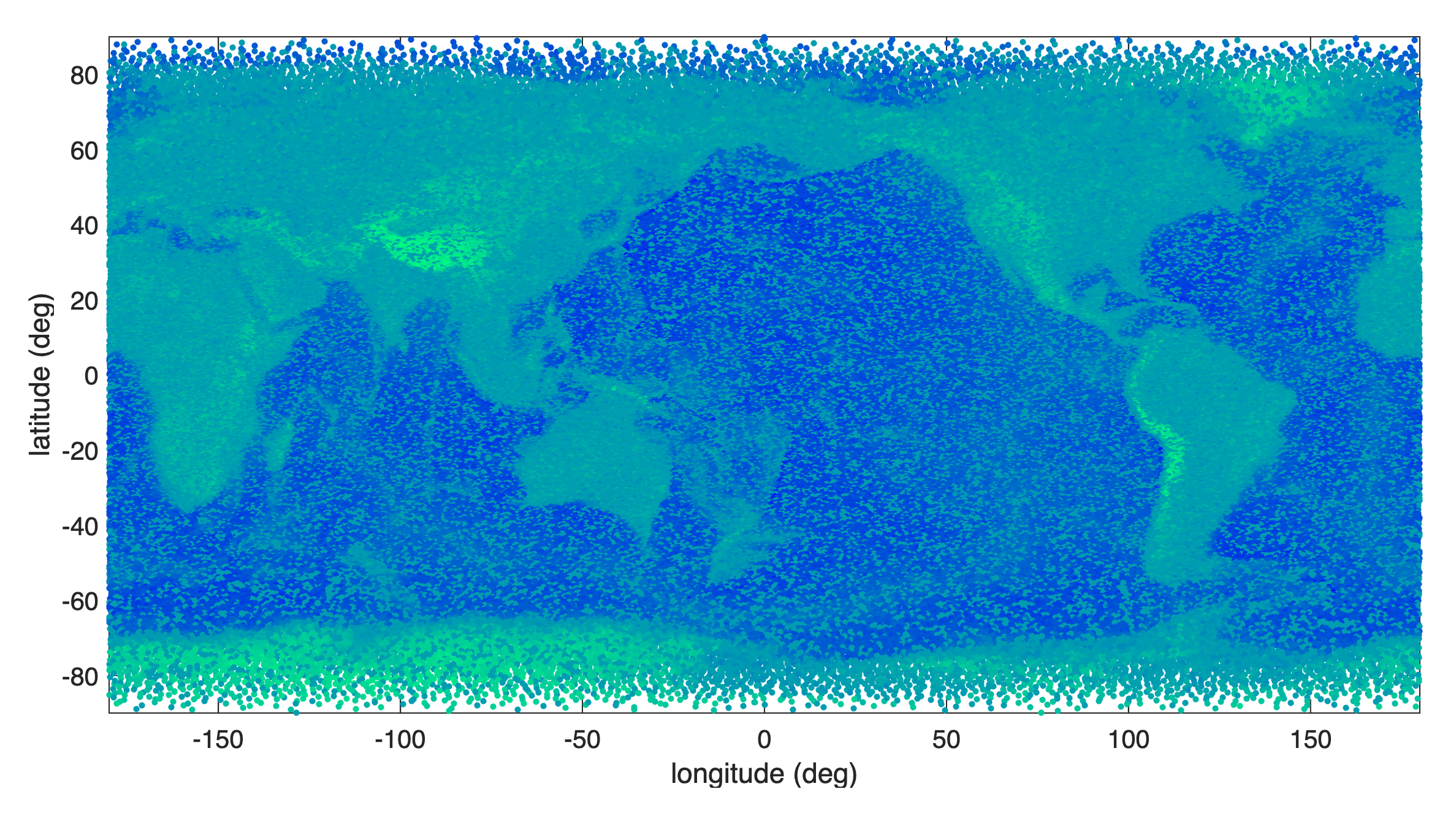}\caption{zero-filled observation}\end{subfigure}\hfill
\begin{subfigure}[t]{0.235\textwidth}\centering\includegraphics[width=\linewidth]{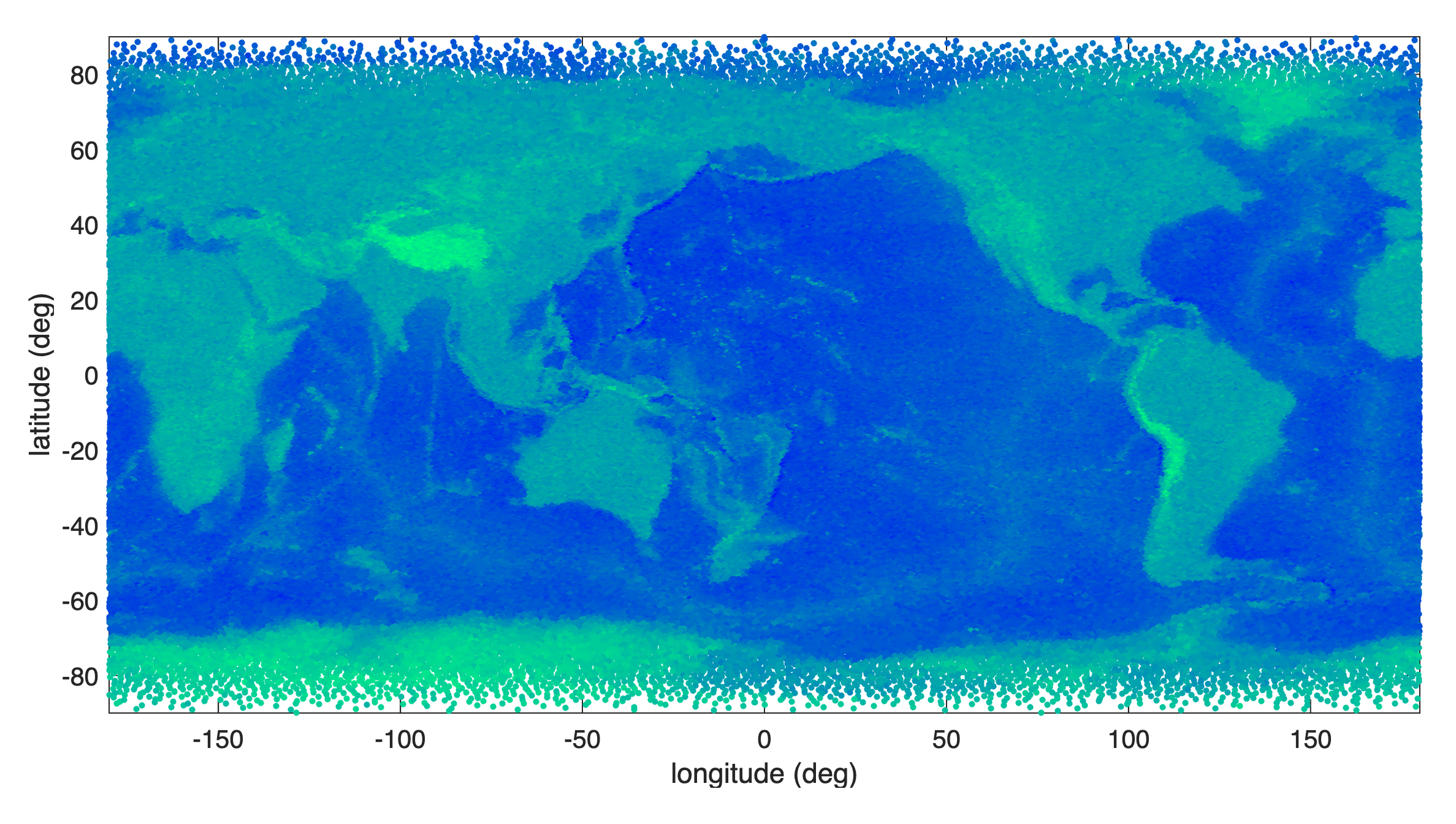}\caption{NN}\end{subfigure}\hfill
\begin{subfigure}[t]{0.235\textwidth}\centering\includegraphics[width=\linewidth]{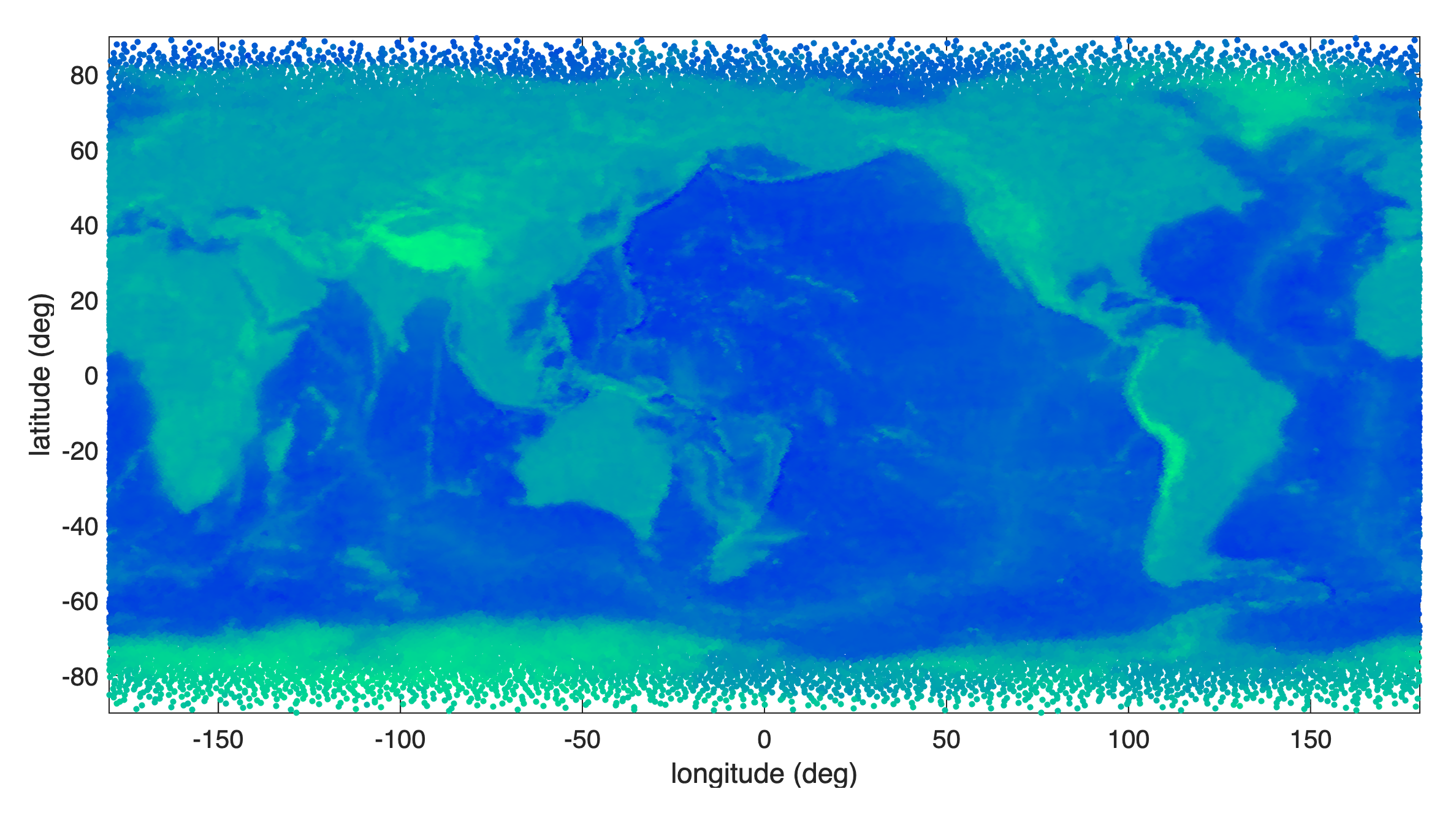}\caption{NN + BM3D}\end{subfigure}\hfill
\begin{subfigure}[t]{0.235\textwidth}\centering\includegraphics[width=\linewidth]{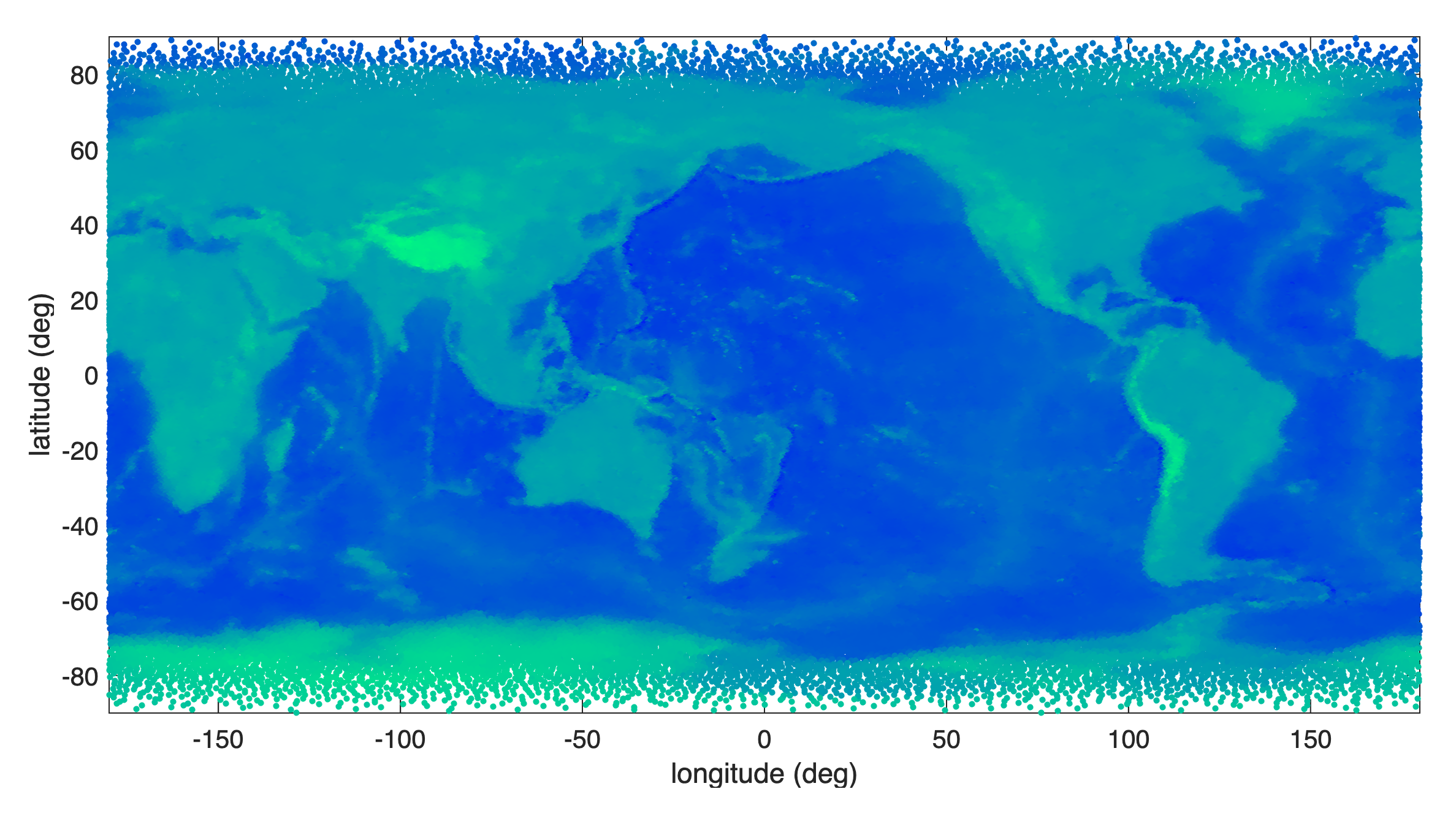}\caption{joint (ASFTV)}\end{subfigure}
\\[6pt]
\includegraphics[width=0.34\linewidth]{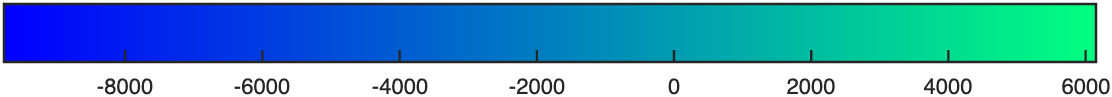}
\caption{Inpainting at $\varsigma=0.05$ with the mask of \cref{fig:res-inpainting-mask}: zero-filled observation, NN fill, the NN+BM3D baseline, and the joint reconstruction.}
\label{fig:res-inp-panels}
\end{figure}

\begin{figure}[htbp]
\centering
\begin{subfigure}[t]{0.235\textwidth}\centering\includegraphics[width=\linewidth]{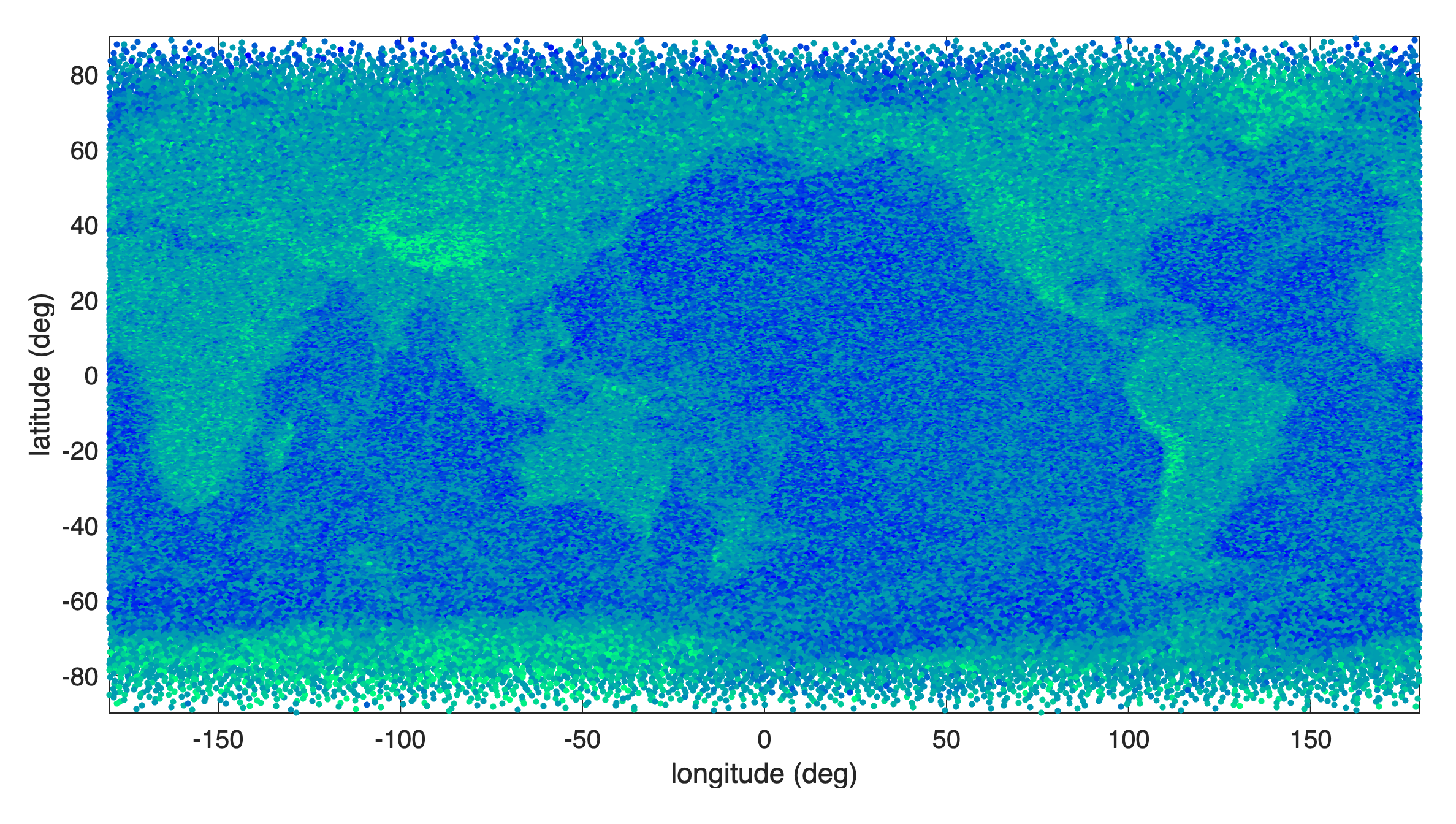}\caption{zero-filled observation}\end{subfigure}\hfill
\begin{subfigure}[t]{0.235\textwidth}\centering\includegraphics[width=\linewidth]{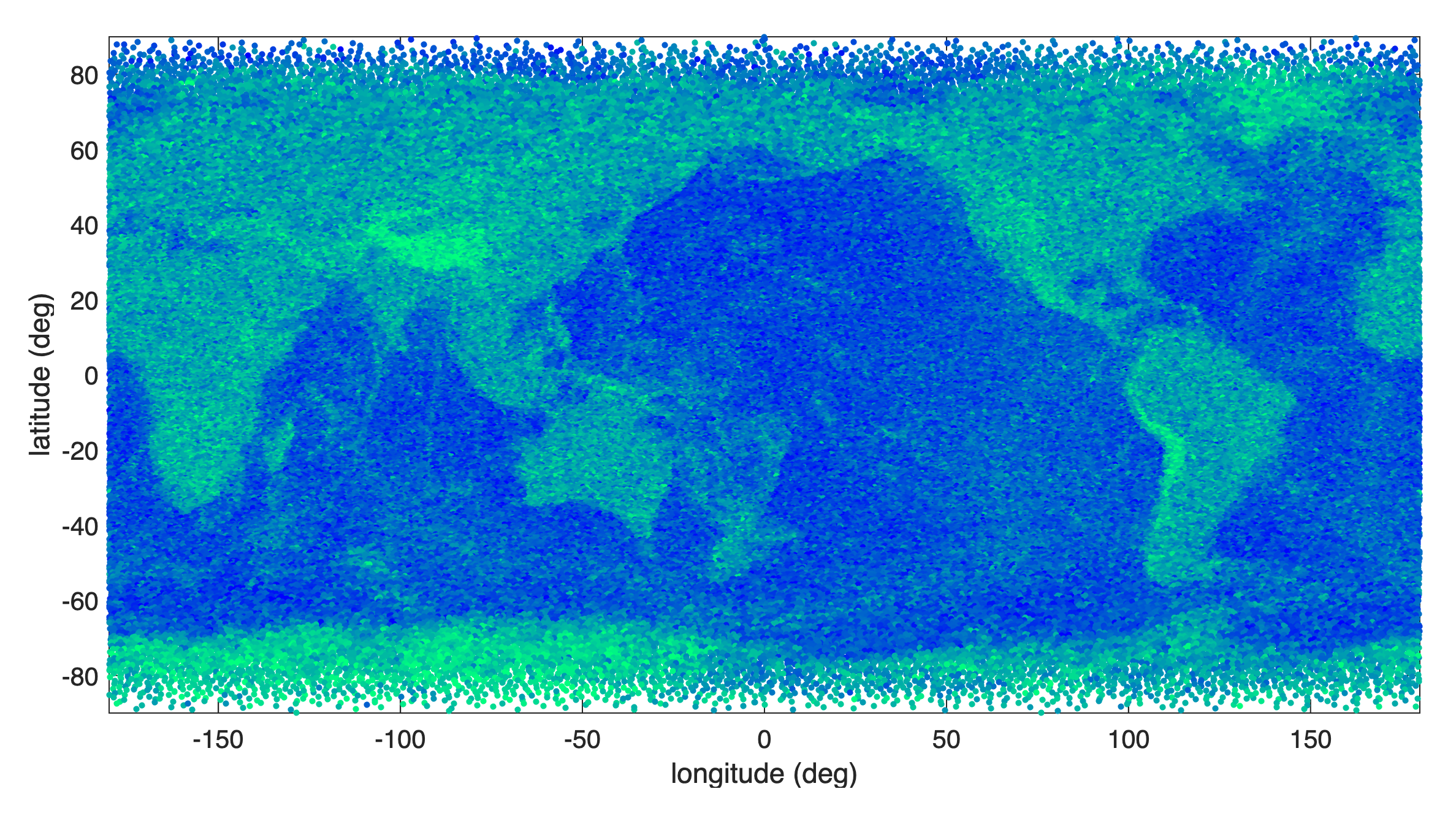}\caption{NN}\end{subfigure}\hfill
\begin{subfigure}[t]{0.235\textwidth}\centering\includegraphics[width=\linewidth]{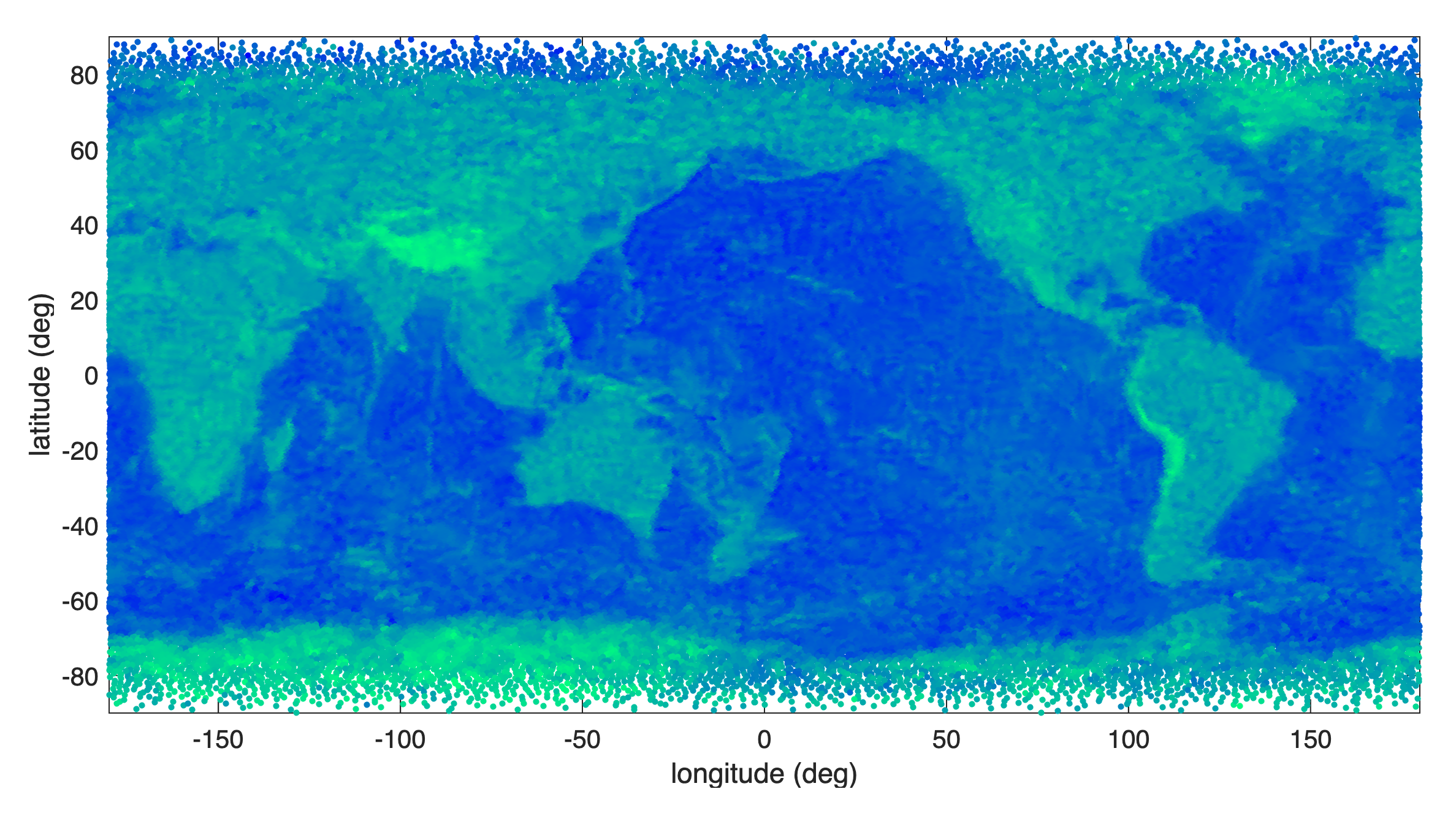}\caption{NN + BM3D}\end{subfigure}\hfill
\begin{subfigure}[t]{0.235\textwidth}\centering\includegraphics[width=\linewidth]{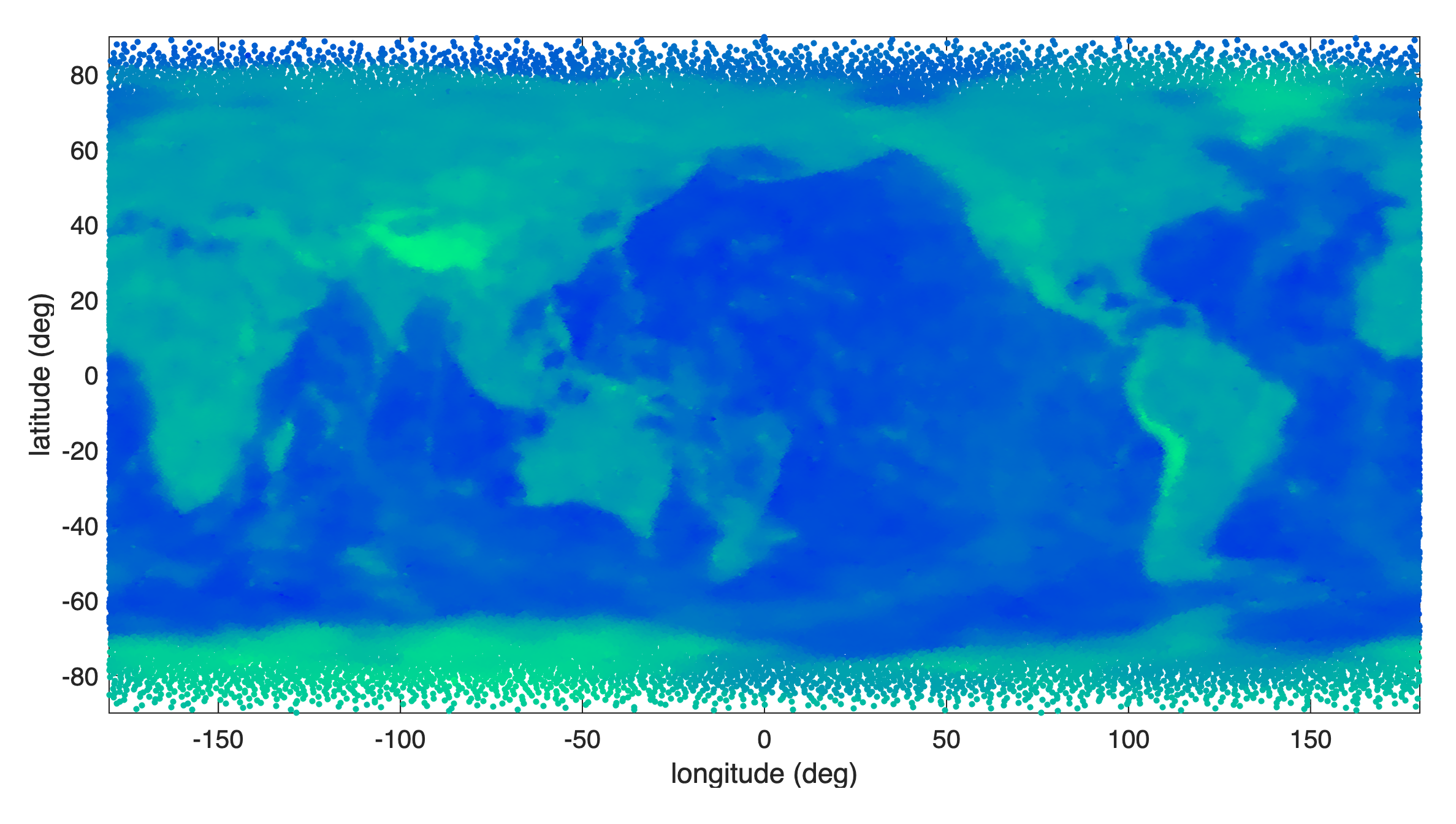}\caption{joint (ASFTV)}\end{subfigure}
\\[6pt]
\includegraphics[width=0.34\linewidth]{jr_colorbar.png}
\caption{Inpainting at the highest tested noise level $\varsigma=0.20$: the joint reconstruction compared with the NN fill and NN+BM3D.}
\label{fig:res-inp-highnoise}
\end{figure}

\Cref{fig:res-inp-panels,fig:res-inp-highnoise} show the inpainting reconstructions on the nested design at $\varsigma=0.05$ and $\varsigma=0.20$; the standard-design panels for denoising, deblurring, and super-resolution at $\varsigma=0.05$ are in \cref{sec:supp-panels}. At $\varsigma=0.20$ the joint reconstruction reaches $16.14$\,dB, against $4.92$\,dB for the nearest-neighbor fill and $12.56$\,dB for NN+BM3D.

Nested designs preserve coarse sampling points under refinement while providing polynomial-exact quadrature at each level. The comparison with independently generated designs examines the reconstruction accuracy obtained under this additional geometric constraint. Across the $28$ experiments the joint SNR on the two designs differs by $0.074$\,dB in mean absolute value and by at most $0.15$\,dB in $21$ of them. The exceptions are the seven denoising cases, whose differences range from $0.18$ to $0.34$\,dB to the precision shown in the tables; the standard-design results are in \cref{tab:supp-std-snr}.

\subsubsection{Component Decomposition}
\Cref{tab:decomposition} reports the TV-component norm share $\|\mathbf u_2\|_2/\allowbreak(\|\mathbf u_1\|_2+\|\mathbf u_2\|_2)$ of the returned pair for every task and noise level. It stays between $11.6\%$ and $18.3\%$, so neither component is close to zero. The share is a diagnostic of the returned representative rather than a property of the model: by Proposition~\ref{prop:existence} a constant may be transferred between $\mathbf u_1$ and $\mathbf u_2$ without changing the objective or the fitted image, and such a transfer changes the two norms. The two penalty values $\|\boldsymbol{\Gamma}^k\mathcal W \mathbf u_1\|_1$ and $\mu\|\nabla \mathbf u_2\|_{2,1}$ are invariant under that transfer, since a constant has no high-pass wavelet coefficients and no graph gradient. The substantive comparison between the priors is the reconstruction accuracy of \crefrange{tab:res-denoising}{tab:res-superresolution}.

\begin{table}[htbp]
\centering
\caption{TV-component norm share $\|\mathbf u_2\|_2/\allowbreak(\|\mathbf u_1\|_2+\|\mathbf u_2\|_2)$ (\%) of the returned pair on the nested design. Both components are active in all $28$ experiments.}
\label{tab:decomposition}
\small
\begin{tabular}{l|ccccccc}
\toprule
Task $\backslash$ $\varsigma$ & 0.050 & 0.075 & 0.100 & 0.125 & 0.150 & 0.175 & 0.200 \\
\midrule
Denoising & 18.3 & 17.4 & 16.7 & 16.0 & 15.5 & 15.1 & 14.5 \\
Inpainting & 16.6 & 15.7 & 15.4 & 13.8 & 14.3 & 12.2 & 11.6 \\
Deblurring & 16.4 & 15.8 & 15.2 & 14.6 & 14.3 & 13.9 & 13.6 \\
Super-resolution & 15.8 & 15.2 & 14.0 & 13.4 & 12.9 & 12.5 & 12.4 \\
\bottomrule
\end{tabular}
\end{table}

\begin{figure}[htbp]
\centering
\begin{subfigure}{0.400\textwidth}\centering\includegraphics[width=\linewidth]{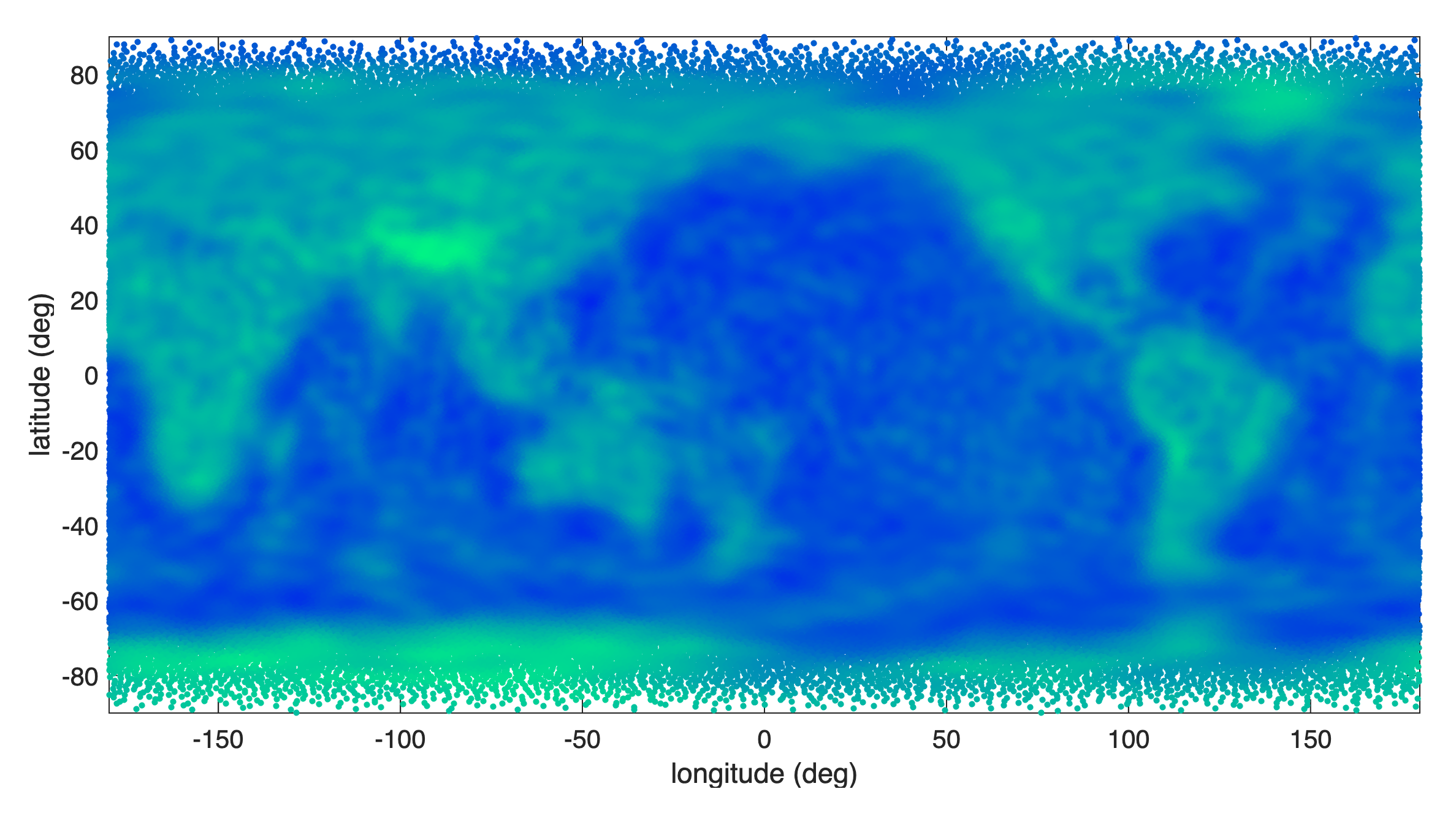}\caption{framelet component $\mathbf u_1$}\end{subfigure}\hfill
\begin{subfigure}{0.400\textwidth}\centering\includegraphics[width=\linewidth]{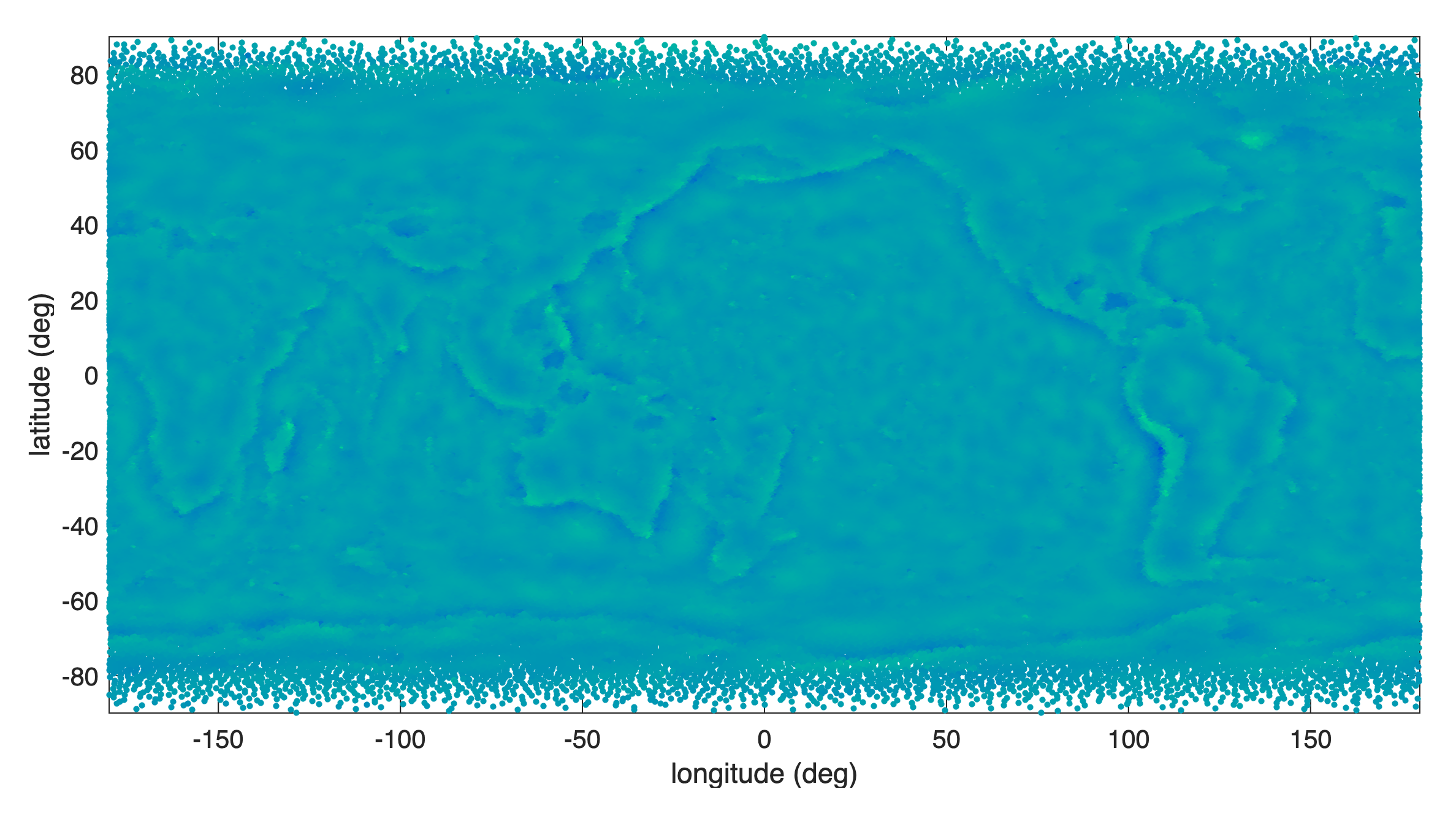}\caption{TV component $\mathbf u_2$}\end{subfigure}
\begin{subfigure}{0.34\textwidth}\centering\includegraphics[width=\linewidth]{jr_colorbar.png}\end{subfigure}
\caption{The two recovered components for inpainting at $\varsigma=0.20$.}
\label{fig:res-decomp-maps}
\end{figure}

\Cref{fig:res-decomp-maps} shows the recovered components themselves for inpainting at $\varsigma=0.20$. The framelet component $\mathbf u_1$ carries the smooth multiscale topography, while the TV component $\mathbf u_2$ carries sharper spatial variations.

\subsubsection{Algorithm Convergence}
\begin{figure}[htbp]
\centering
\includegraphics[width=0.72\linewidth]{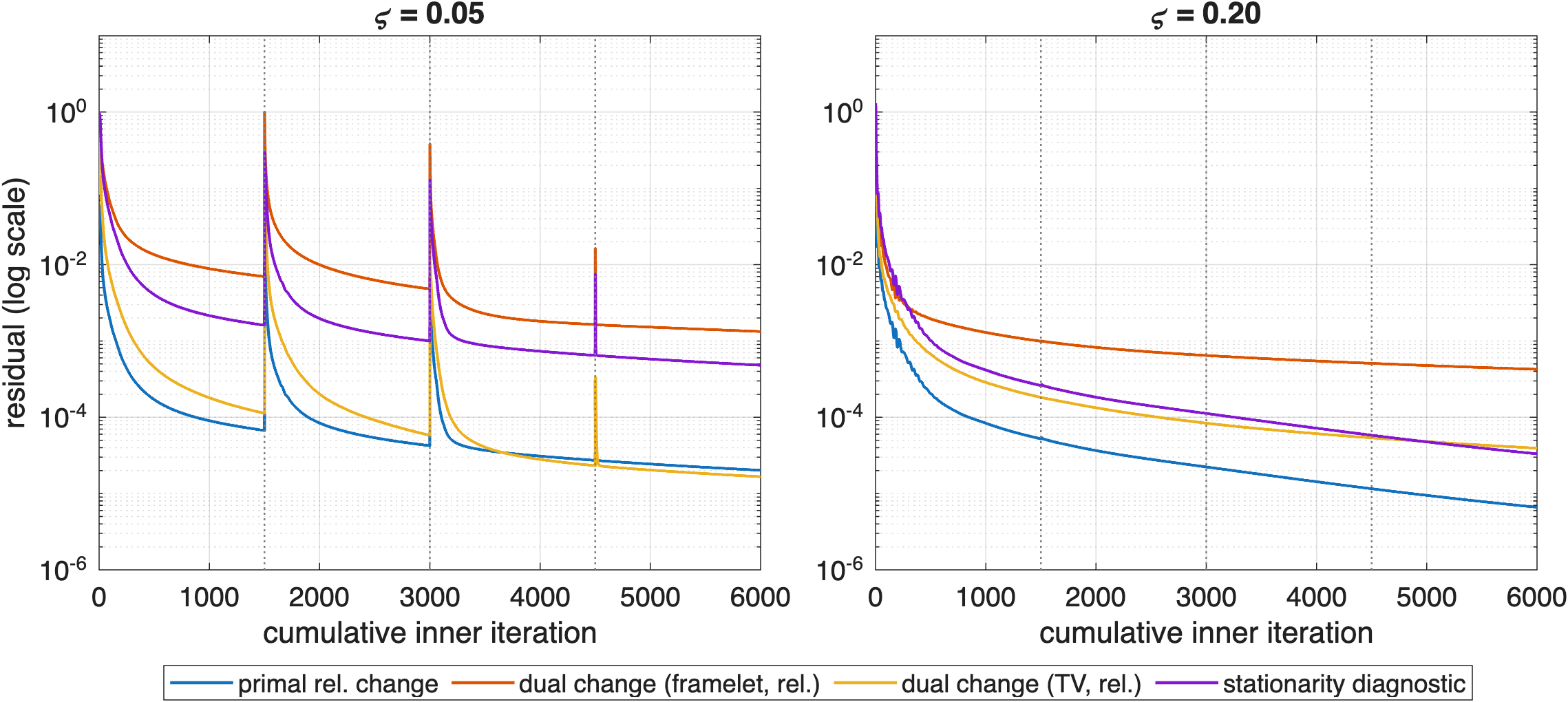}
\caption{Movement quantities of the joint iteration in a separate inpainting experiment on the nested design at $\varsigma=0.05$ (left) and $\varsigma=0.20$ (right) versus the cumulative inner iteration: primal relative change, relative dual movement of the framelet and TV blocks (each divided by its maximum over the run), and the normalized stationarity diagnostic $\widehat\rho$ of \eqref{eq:stationarity-normalized}. Vertical dotted lines mark the outer weight refreshes.}
\label{fig:res-pd}
\end{figure}

\Cref{fig:res-pd} tracks the four movement quantities of the joint iteration in a separate inpainting experiment on the nested design at $\varsigma=0.05$ and $\varsigma=0.20$: the primal relative change, the relative movement of the two dual blocks, and the normalized stationarity diagnostic $\widehat\rho$ of \eqref{eq:stationarity-normalized}. The restoration comparisons in \crefrange{tab:res-denoising}{tab:res-superresolution} select reconstructions by SNR, whereas this experiment examines the primal and dual movements and stationarity over longer runs. Here we use the weights in \cref{tab:params} and the step-size rule \eqref{eq:code-step-rule}, with $4$ outer iterations of $1500$ inner updates. The initial components are the degree-$200$ projection of the backprojection and its residual, with both dual variables zero. All four end below $2\times10^{-3}$, the smallest reaching $6.6\times10^{-6}$, a reduction by a factor between $10^{2}$ and $10^{5}$ from their starting values. The reported runs use fixed inner iteration counts, however, so they do not certify that every returned iterate minimizes its frozen surrogate.

The vertical dotted lines mark the outer weight refreshes, where the curves jump. This is expected: each refresh replaces $\boldsymbol{\Gamma}^{k}$, so the figure concatenates a sequence of \emph{different} convex problems, and the warm-started iterate need not be near-stationary for the new one. Theorem~\ref{thm:joint-conv} applies to each frozen surrogate separately. At low noise, visible jumps occur at all three refreshes.

\subsubsection{Noise-Free Recoverability}
\label{sec:res-scope}
\Cref{tab:res-noise-free} reports the noise-free experiments ($\mathbf f=\mathbf A\mathbf u^\dagger$) on the three tasks with a nontrivial forward operator. Denoising has no noise-free counterpart. These runs separate the structural recoverability of the priors from noise robustness. The noise-free TV-only and joint weights are selected by separate coarse-to-fine searches on the nested design and used unchanged on the standard design. In noise-free deblurring, framelet-only is computed by harmonic inversion. At $\sigma=0$ the cap-energy rule returns $\boldsymbol{\Gamma}=0$, so the framelet penalty is inactive in every noise-free run: the model reduces to bandlimit-constrained least squares with the TV penalty on $\mathbf u_2$, and $\mathbf u_1$ is regularized by the bandlimit alone.

The outcome follows the operator structure. On inpainting, whose forward operator has a nontrivial null space, the joint reconstruction is the strongest method on both designs. On super-resolution, framelet-only gives the highest SNR on the nested design, while joint ASFTV and framelet-only give the same SNR to the precision shown on the standard design. On deblurring, framelet-only gives the highest SNR on both designs. The joint reconstruction agrees to within $0.15$\,dB between the two discretizations on all three tasks. The nearest-neighbor fill differs by $1.02$\,dB. The bandlimit ceiling \eqref{eq:bandlimit-ceiling} explains the inpainting result: the framelet-only reconstruction lies in $\Pi_L^N$ and reaches $20.24$\,dB, within $1$\,dB of the ceiling, so it is limited by the bandlimit rather than by its prior, whereas the joint reconstruction passes the ceiling by more than $2$\,dB through its TV component.

\begin{table}[htbp]
\centering
\caption{Noise-free recoverability ($\mathbf f=\mathbf A\mathbf u^\dagger$): reconstruction SNR (dB) for the three tasks with a nontrivial forward operator. ``Observed'' is the observation on the full grid; super-resolution has none, since its data lie on the coarse grid. ``--'' marks an entry that does not apply.}
\label{tab:res-noise-free}
\small
\begin{tabular}{llcccccc}
\toprule
Design & Task & Observed & NN & Tikhonov & Framelet-only & TV-only & Joint \\
\midrule
\multirow{3}{*}{Standard} & Inpainting & 5.25 & 20.05 & -- & 20.19 & \underline{24.09} & \textbf{24.11} \\
 & Deblurring & 16.64 & -- & \underline{20.96} & \textbf{21.15} & 20.02 & 20.03 \\
 & Super-resolution & -- & -- & 18.04 & \underline{19.92} & 19.91 & \textbf{19.92} \\
\midrule
\multirow{3}{*}{Nested} & Inpainting & 5.22 & 21.07 & -- & 20.24 & \underline{23.95} & \textbf{23.97} \\
 & Deblurring & 16.66 & -- & \underline{21.04} & \textbf{21.24} & 20.02 & 20.03 \\
 & Super-resolution & -- & -- & 18.06 & \textbf{19.92} & 19.88 & \underline{19.89} \\
\bottomrule
\end{tabular}
\end{table}

\section{Conclusions}
\label{sec:conclusions}
We introduced an adaptive spherical framelet-TV (ASFTV) model on nested spherical designs for image restoration on $\mathbb S^2$, solved by a joint primal-dual algorithm, and proved existence of frozen minimizers modulo their common nullspace, convergence of the joint inner iteration under explicit step-size conditions with a computable stationarity diagnostic, and a conditional self-consistent fixed-point statement for the outer reweighting.

Experiments on ETOPO data show that the joint reconstruction is competitive with or improves on the separately tuned TV-only and framelet-only variants and on the classical linear and BM3D baselines, with framelet-only and Tikhonov ahead in noise-free deblurring on both designs and framelet-only slightly ahead in noise-free super-resolution on the nested design; both components stay active throughout the noisy sweeps, and the weights tuned on the nested hierarchy transfer unchanged to independently generated standard designs. The nested hierarchy preserves coarse sampling points under refinement and provides polynomial-exact quadrature at each level, with reconstruction accuracy comparable to that obtained on the standard designs in these experiments.

The present work suggests several directions for future research include weight maps that re-adapt within the inner iteration with guaranteed descent, sharper continuum limits for graph TV discretizations on quasi-uniform nested designs, Kurdyka-Lojasiewicz exponent analysis of the nonseparable adaptive penalty, and extensions to tensor valued spherical data.

\appendix
\section{Spherical Framelet Systems}
\label{sec:prelim_wavelet_frame}
In the following, $\widehat{h}(\xi)=\sum_{k\in\mathbb Z}h_{k}\,e^{-2\pi i k\xi}$ denotes the Fourier series of $h\in\ell^{1}(\mathbb Z)$.
Our construction of a truncated semi-discrete framelet system requires
\begin{itemize}
    \item a filter bank $\eta = \{a, b_{1},\ldots,b_{n}\}\subset \ell^{1}(\mathbb Z)$ satisfying $|\widehat a(\xi)|^2+\sum_{s=1}^n|\widehat b_s(\xi)|^2=1$ for $0\le\xi\le 1/2$ and $\widehat a(\xi)=0$ for $1/4<\xi\le 1/2$;
    \item fixed framelet scales $j=0,\ldots,J$;
    \item a sequence of quadrature rules $\{Q_{N_{j},T_{j}}\}^{J+1}_{j = 0}$ with $Q_{N_j,T_j}=\{(x_{j,k},\,w_{j,k}) : k=1,\dots,N_{j}\} \subset \mathbb S^2 \times \mathbb R_{\geq 0}$ that is exact for any $p \in \Pi_{T_j}$ (such as the nested spherical $T_{j}$-designs of \cref{sec:nested-design}), where $T_0\in\mathbb N$ and $T_{j+1}=2T_{j}$ for $j=0,\ldots,J$.
\end{itemize}
The quadrature rule at level $j$ is exact for $\Pi_{T_j}$, so it computes discrete $L^2$ inner products exactly for scaling functions bandlimited by $L_j=\lfloor T_j/2\rfloor$. Likewise, wavelets at scale $j$ are bandlimited by $T_j$ and use the level-$j+1$ quadrature, which is exact through degree $T_{j+1}=2T_j$. In computation these transforms are evaluated up to the prescribed NFSFT tolerance. The filter cutoffs $\widehat a(\ell/T_{j+1})$ and $\widehat b_s(\ell/T_{j+1})$ act on the harmonic degree $\ell$ through the level degree $T_{j+1}$.
Based on these choices, we define coefficients $\{\widehat \alpha_{\ell,J+1}\}_{\ell \in \mathbb N_0}$ with $\widehat \alpha_{\ell,J+1} = 1$ for $\ell \leq T_J$ and $\widehat \alpha_{\ell,J+1} = 0$ else.
Then, we recursively define coefficients $\{\widehat \alpha_{\ell,j}\}_{\ell \in \mathbb N_0}$ and $\{\widehat \beta_{s,\ell,j}\}_{\ell \in \mathbb N_0}$, $s=1,\ldots,n$, for the coarser scales $0 \leq j \leq J$ via
\begin{equation}\label{eq:refinementEq}
    \widehat \alpha_{\ell,j} = \widehat a \bigl(\tfrac{\ell}{T_{j+1}}\bigr) \widehat \alpha_{\ell,j+1} \qquad \text{and} \qquad \widehat \beta_{s,\ell,j} = \widehat b_s \bigl(\tfrac{\ell}{T_{j+1}}\bigr)\widehat \alpha_{\ell,j+1}.
\end{equation}
Note that \eqref{eq:refinementEq} mimics the common refinement equation of wavelet systems on a discrete level.
These coefficients lead to a system of
\emph{semi-discrete spherical framelets}
\begin{align}
  \varphi_{j,k}(x)
    &\coloneqq  \sqrt{w_{j,k}}
        \sum_{(\ell,m)\in\mathcal I_{T_{j}}}
          \widehat{\alpha}_{\ell,j}
          \overline{Y_{\ell}^{m}(x_{j,k})}
          Y_{\ell}^{m}(x) \in \Pi_{L_j},
  \label{eq:phi_atom}\\
  \psi_{j,k}^{(s)}(x)
    &\coloneqq  \sqrt{w_{j+1,k}}
        \sum_{(\ell,m)\in\mathcal I_{T_{j+1}}}
          \widehat{\beta}_{s, \ell, j}
          \overline{Y_{\ell}^{m}(x_{j+1,k})}
          Y_{\ell}^{m}(x) \in \Pi_{T_{j}}
  \label{eq:psi_atom}
\end{align}
with index set $\mathcal I_{T_{j}}\coloneqq \{(\ell,m) \in \mathbb Z^2: 0\le\ell\le T_{j},|m|\le\ell\}$.
As shown in \cite[Thm.\ 4.3]{xiao2023spherical}, this system forms a tight frame.
In particular, we have for any $u\in \Pi_{T_J}$ that $u= \sum_{k=1}^{N_{J+1}} \langle u, \varphi_{J+1,k} \rangle \varphi_{J+1,k}$ and
\begin{equation}
    u= \sum_{k=1}^{N_0} \langle u,\varphi_{0,k}\rangle \varphi_{0,k} + \sum_{j=0}^{J} \sum_{k=1}^{N_{j+1}} \sum_{s=1}^{n} \langle u,\psi^{(s)}_{j,k}\rangle \psi^{(s)}_{j,k}.
\end{equation}
Now, given $u = \sum_{\ell=0}^{T_J} \sum_{m=-\ell}^\ell c^m_\ell Y^m_\ell \in \Pi_{T_J}$, we have to compute the \emph{scaling coefficients}
\smash{$\bm{\mathpzc V}_{j}\coloneqq  \{\langle u,\varphi_{j,k}\rangle\}_{k} \subset \mathbb C^{N_{j}}$}
and \emph{wavelet coefficients}
\smash{$\bm{\mathpzc W}_{j}^{(s)} \coloneqq  \{\langle u,\psi_{j,k}^{(s)}\rangle \}_{k} \subset \mathbb C^{N_{j+1}}$},
$s=1,\dots,n$.
By \eqref{eq:phi_atom}, $\bm{\mathpzc V}_{J+1}=\{\sqrt{w_{J+1,k}}\,u(x_{J+1,k})\}_k$; we then proceed recursively.
For $\bm c = \{c_{\ell}^{m}\}_{(\ell,m)\in\mathcal I_{T_{j+1}}}$, we define the \emph{downsampling operator}
$\bm c \downarrow_{j} \coloneqq  \{c_{\ell}^{m}\}_{(\ell,m)\in\mathcal I_{T_{j}}}$, which discards the coefficients with
$\ell>T_{j}$.
Using the discrete filters
\begin{align}\label{def:eta:a:b}
\widehat{\bm{a}}_{j}\coloneqq \bigl\{\widehat a\bigl(\tfrac{\ell}{T_{j+1}}\bigr)\bigr\}_{(\ell,m)\in\mathcal I_{T_{j+1}}},\qquad
\widehat{\bm{b}}^{(s)}_{j}\coloneqq \{\widehat b_s(\tfrac{\ell}{T_{j+1}})\}_{(\ell,m)\in\mathcal I_{T_{j+1}}}
\end{align}
together with the weighted spherical harmonics sampling matrix $\widetilde{\mathbf Y}_{N_j,T_j}\coloneqq \mathbf W_{j}\mathbf Y_{N_j,T_j} \in \mathbb C^{N_j \times \vert \mathcal I_{T_{j}} \vert}$, where $(\mathbf Y_{N_j,T_j})_{k,q}=Y_q(x_{j,k})$ and $\mathbf W_{j}\coloneqq \operatorname{diag}\bigl(\sqrt{w_{j,1}},\dots, \sqrt{w_{j,N_{j}}}\bigr) \in \mathbb R^{N_j \times N_j}$, the \emph{one-level framelet decomposition}
(from scale $j+1$ to $j$) is
\begin{align}
\label{eq:fmt_dec}
\bm{\mathpzc V}_{j}
  &=
    \widetilde{\mathbf Y}_{N_j,T_j}
     \bigl[
      \bigl(
        (\widetilde{\mathbf Y}_{N_{j+1},T_{j+1}}^{*}\bm{\mathpzc V}_{j+1})
        \odot \overline{\widehat{\bm a}_{j}}
      \bigr)\downarrow_{j}
     \bigr]\\
\bm{\mathpzc W}_{j}^{(s)}
  &=
    \widetilde{\mathbf Y}_{N_{j+1},T_{j+1}}
    \bigl[
      \bigl(
        \widetilde{\mathbf Y}_{N_{j+1},T_{j+1}}^{*}\bm{\mathpzc V}_{j+1}
      \bigr)
      \odot \overline{\widehat{\bm b}_{j}^{(s)}}
    \bigr],
    \qquad s=1,\dots,n,
\end{align}
where $^{*}$ denotes the conjugate transpose and
$\odot$ the Hadamard (entry-wise) product.
Conversely, using the (zero-padded) \emph{upsampling operator}
\begin{equation}
  \widehat{\bm c}\,\uparrow_{\,j+1}
  \coloneqq  (\widetilde c_{\ell}^{m})_{(\ell,m)\in\mathcal I_{T_{j+1}}},
  \qquad
  \widetilde c_{\ell}^{m}
     =
     \begin{cases}
        c_{\ell}^{m}, & \ell\le T_{j},\\
       0,                     & \ell> T_{j},
     \end{cases}
\end{equation}
the \emph{one-level framelet reconstruction}
(from scale $j$ back to $j+1$) is
\begin{equation}\label{eq:fmt_rec}
\begin{aligned}
  \bm{\mathpzc V}_{j+1}
    =
    \widetilde{\mathbf Y}_{N_{j+1},T_{j+1}}
    \Bigl\{
      \bigl[
        \widetilde{\mathbf Y}_{N_j,T_j}^{*}\bm{\mathpzc V}_{j}
      \bigr]\uparrow_{j+1}
      \odot\, \widehat{\bm a}_{j}
      +
      \sum_{s=1}^{n}
        \bigl[
          \widetilde{\mathbf Y}_{N_{j+1},T_{j+1}}^{*}\bm{\mathpzc W}_{j}^{(s)}
        \bigr]
        \odot \widehat{\bm b}_{j}^{(s)}
    \Bigr\}.
\end{aligned}
\end{equation}

\section{Additional Numerical Results}
\label{sec:additional-results}

\subsection{High-Latitude (Polar) Comparison}
\label{sec:supp-highlat}

The equirectangular projection used by the BM3D pipelines distorts the polar regions. The band $|\mathrm{lat}|\ge60^\circ$ holds $13.4\%$ of the $N$ nodes and the south cap $\mathrm{lat}\le-60^\circ$ holds $6.7\%$, the uniform area fractions $1-\sin60^\circ$ and half of it. The reconstructions are those computed on the full nested design in \cref{sec:results}. Only the evaluation is restricted, through the regional $\mathrm{SNR}_\Omega$ of \cref{sec:setup}. \Cref{tab:supp-highlat} compares, at $\varsigma=0.20$, the full-sphere SNR with the SNR on the high-latitude band $|\mathrm{lat}|\ge60^\circ$ and on the south cap $\mathrm{lat}\le-60^\circ$ containing Antarctica. The joint reconstruction loses $0.90$ to $1.40$\,dB from the full sphere to the high-latitude band, and on the south cap it exceeds its own full-sphere SNR on every task, while the projection-based BM3D pipelines lose $1.64$ to $4.80$\,dB at high latitudes.

\begin{table}[htbp]
	\centering
	\caption{High-latitude accuracy at $\varsigma=0.20$ on the nested spherical design: SNR (dB) on the full sphere, and $\mathrm{SNR}_\Omega$ on the band $\Omega=\{|\mathrm{lat}|\ge60^\circ\}$ and on the south cap $\Omega=\{\mathrm{lat}\le-60^\circ\}$ (Antarctica), for the joint reconstruction and the corresponding BM3D pipeline.}
	\label{tab:supp-highlat}
	\small
	\begin{tabular}{lccc|ccc}
		\toprule
		& \multicolumn{3}{c|}{Joint (ASFTV)} & \multicolumn{3}{c}{BM3D pipeline} \\
		Task & SNR & SNR$_{\ge60}$ & SNR$_{\mathrm{south}}$ & SNR & SNR$_{\ge60}$ & SNR$_{\mathrm{south}}$ \\
		\midrule
		Denoising & 18.12 & 16.72 & 18.63 & 16.57 & 12.02 & 14.22 \\
		Inpainting & 16.14 & 14.77 & 16.64 & 12.56 & 7.76 & 9.93 \\
		Deblurring & 16.18 & 15.25 & 17.14 & 14.06 & 12.42 & 14.29 \\
		Super-resolution & 15.58 & 14.68 & 16.65 & 12.95 & 11.21 & 13.05 \\
\bottomrule
	\end{tabular}
\end{table}

\begin{figure}[!htbp]
	\centering
	\begin{subfigure}[t]{0.225\textwidth}\centering\includegraphics[width=\linewidth]{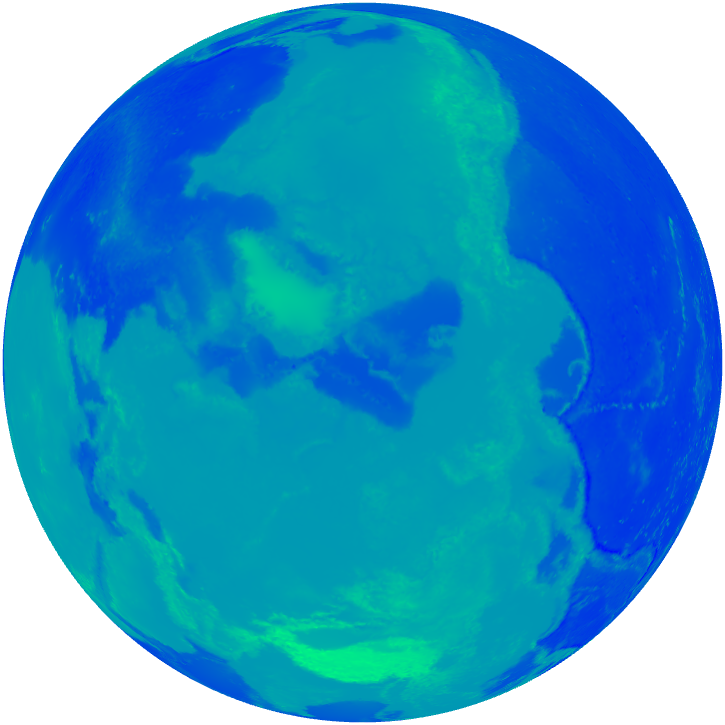}\caption{ground truth}\end{subfigure}\hfill
	\begin{subfigure}[t]{0.225\textwidth}\centering\includegraphics[width=\linewidth]{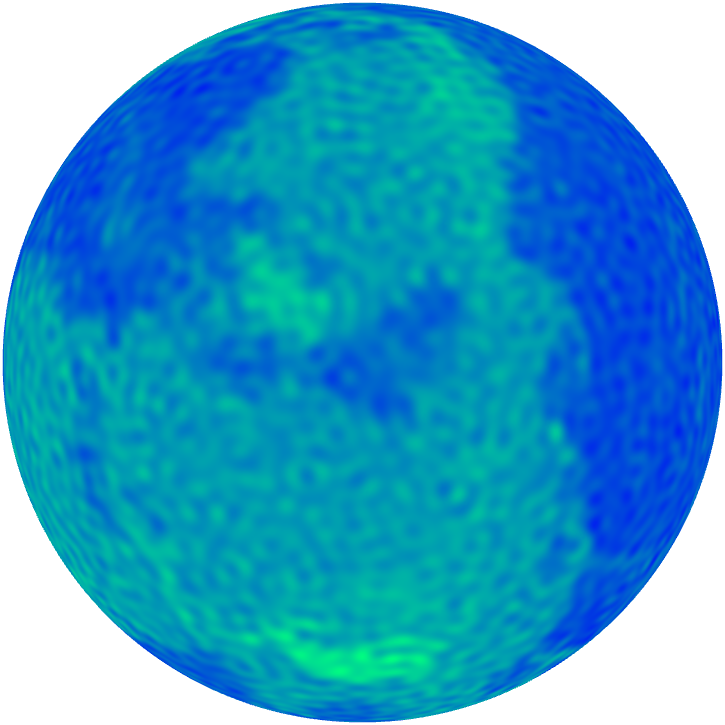}\caption{Tikhonov}\end{subfigure}\hfill
	\begin{subfigure}[t]{0.225\textwidth}\centering\includegraphics[width=\linewidth]{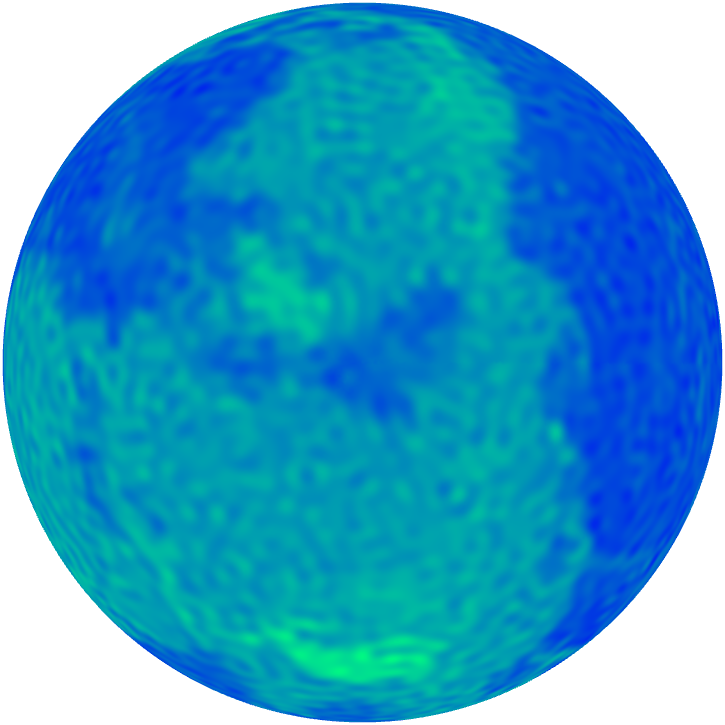}\caption{Tik+BM3D}\end{subfigure}\hfill
	\begin{subfigure}[t]{0.225\textwidth}\centering\includegraphics[width=\linewidth]{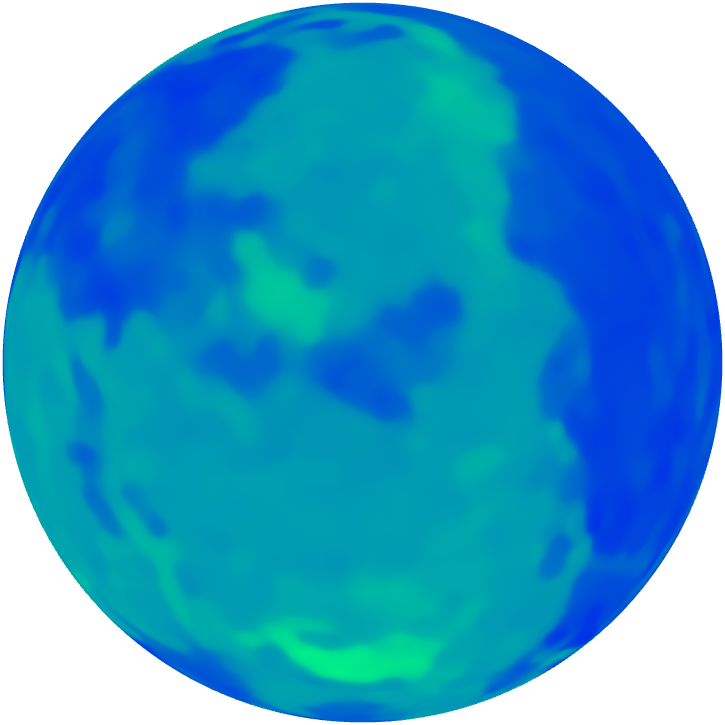}\caption{joint (ASFTV)}\end{subfigure}
	\\[3pt]
	\includegraphics[width=0.40\linewidth]{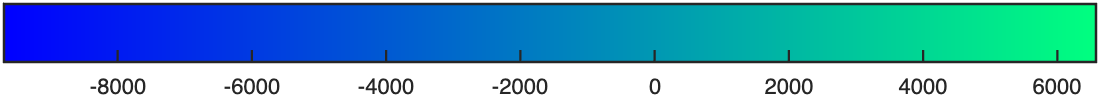}
	\caption{North-polar view of the super-resolution reconstructions on the nested design at $\varsigma=0.20$.}
	\label{fig:supp-hl-north}
\end{figure}

\begin{figure}[!htbp]
	\centering
	\begin{subfigure}[t]{0.225\textwidth}\centering\includegraphics[width=\linewidth]{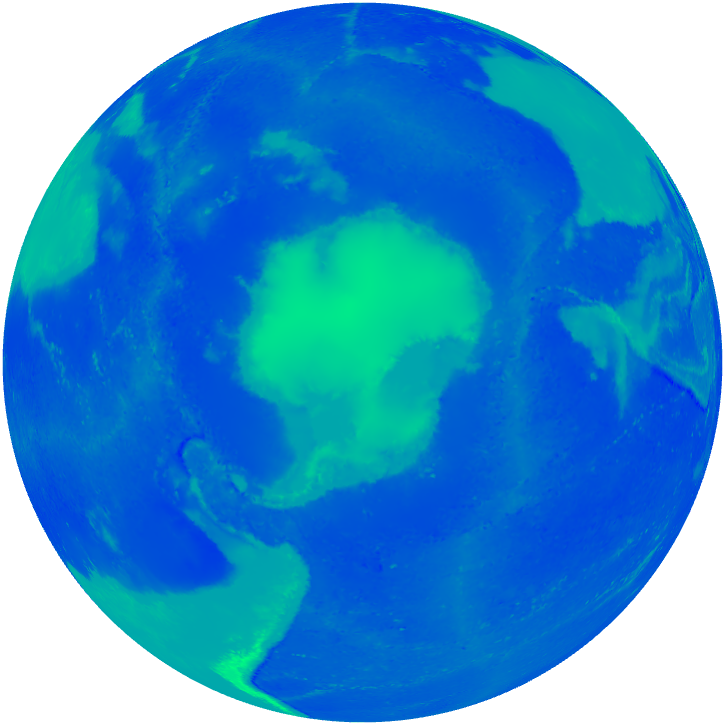}\caption{ground truth}\end{subfigure}\hfill
	\begin{subfigure}[t]{0.225\textwidth}\centering\includegraphics[width=\linewidth]{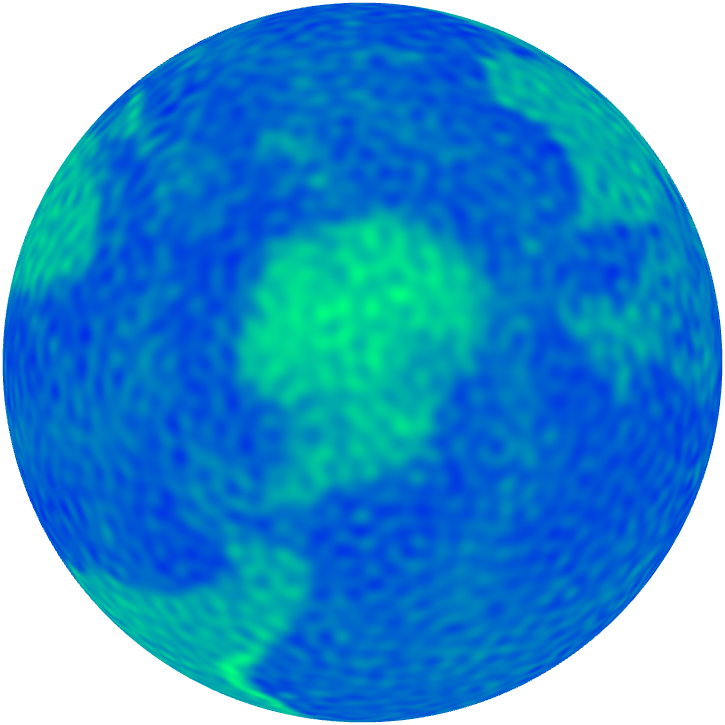}\caption{Tikhonov}\end{subfigure}\hfill
	\begin{subfigure}[t]{0.225\textwidth}\centering\includegraphics[width=\linewidth]{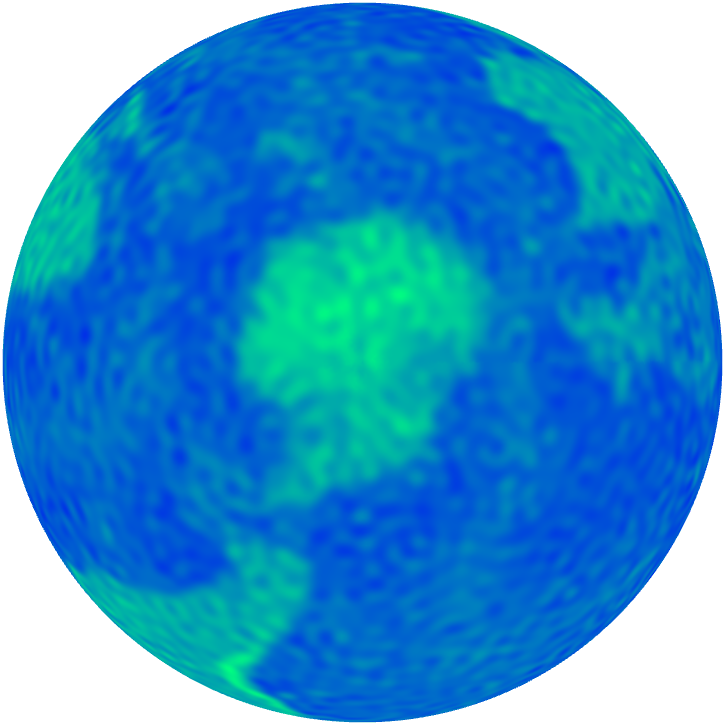}\caption{Tik+BM3D}\end{subfigure}\hfill
	\begin{subfigure}[t]{0.225\textwidth}\centering\includegraphics[width=\linewidth]{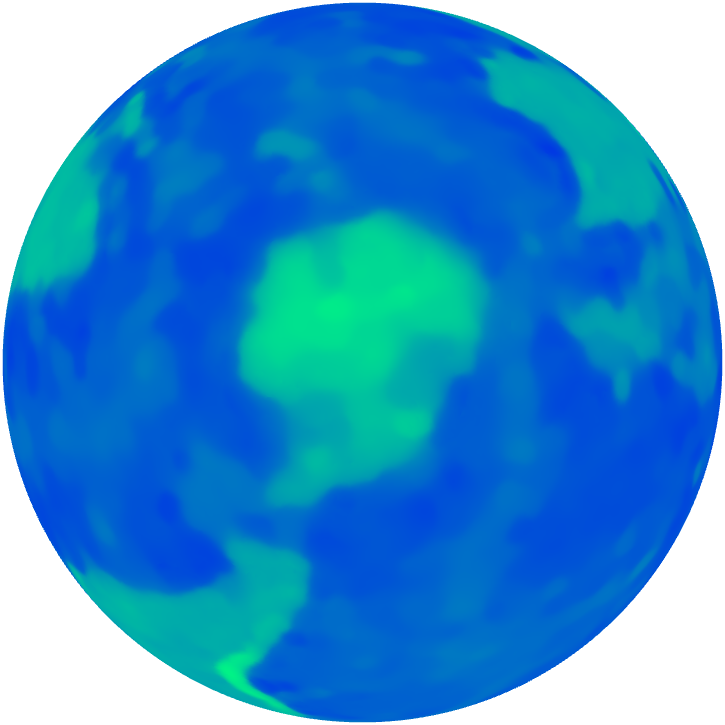}\caption{joint (ASFTV)}\end{subfigure}
	\\[3pt]
	\includegraphics[width=0.40\linewidth]{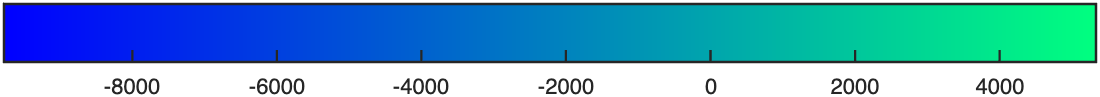}
	\caption{South-polar view (Antarctica at the center) of the super-resolution reconstructions on the nested design at $\varsigma=0.20$.}
	\label{fig:supp-hl-south}
\end{figure}

\Crefrange{fig:supp-hl-north}{fig:supp-hl-south} show the super-resolution reconstructions at $\varsigma=0.20$ viewed straight down the north pole and up the south pole (Antarctica). Within each polar view, all four panels use the color range of the ground truth on the visible hemisphere. The joint reconstruction shows the Antarctic interior and coastline with less mottling than the Tikhonov and Tik+BM3D panels.

\subsection{Reconstructions at \texorpdfstring{$\varsigma=0.05$}{noise factor 0.05} for the Remaining Tasks}
\label{sec:supp-panels}

\begin{figure}[!htbp]
	\centering
	\begin{subfigure}[t]{0.235\textwidth}\centering\includegraphics[width=\linewidth]{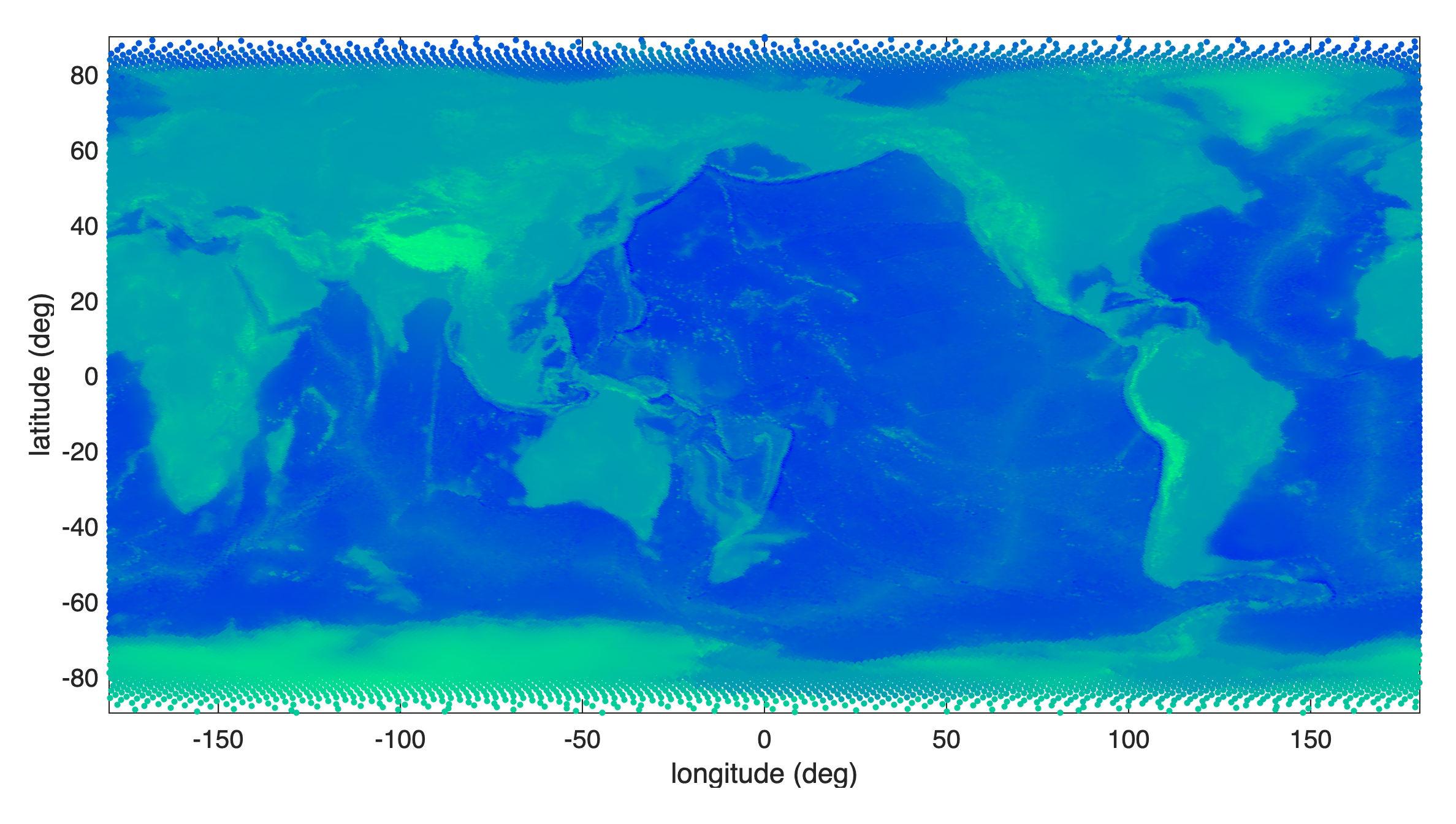}\caption{ground truth}\end{subfigure}\hfill
	\begin{subfigure}[t]{0.235\textwidth}\centering\includegraphics[width=\linewidth]{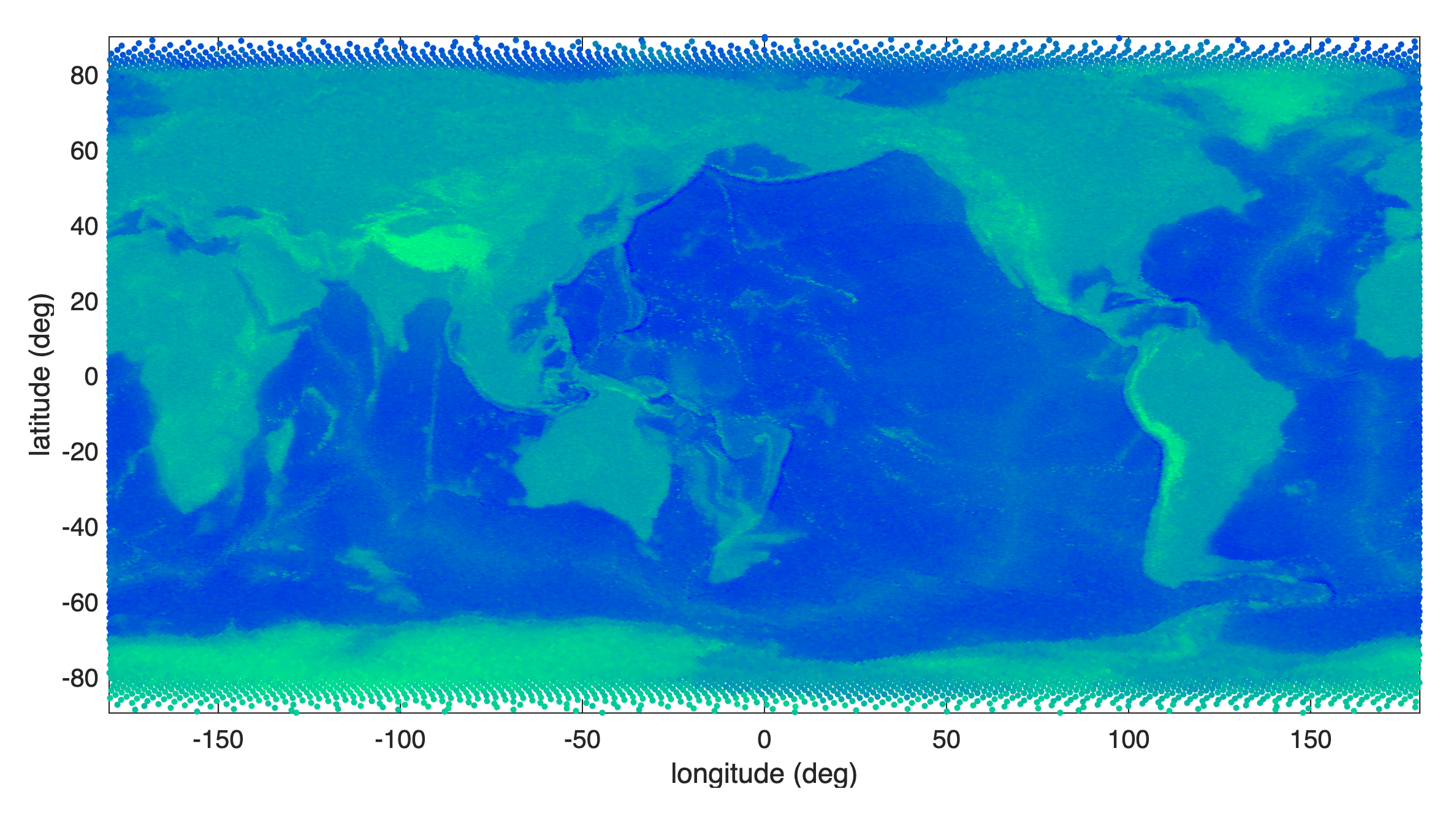}\caption{noisy observation}\end{subfigure}\hfill
	\begin{subfigure}[t]{0.235\textwidth}\centering\includegraphics[width=\linewidth]{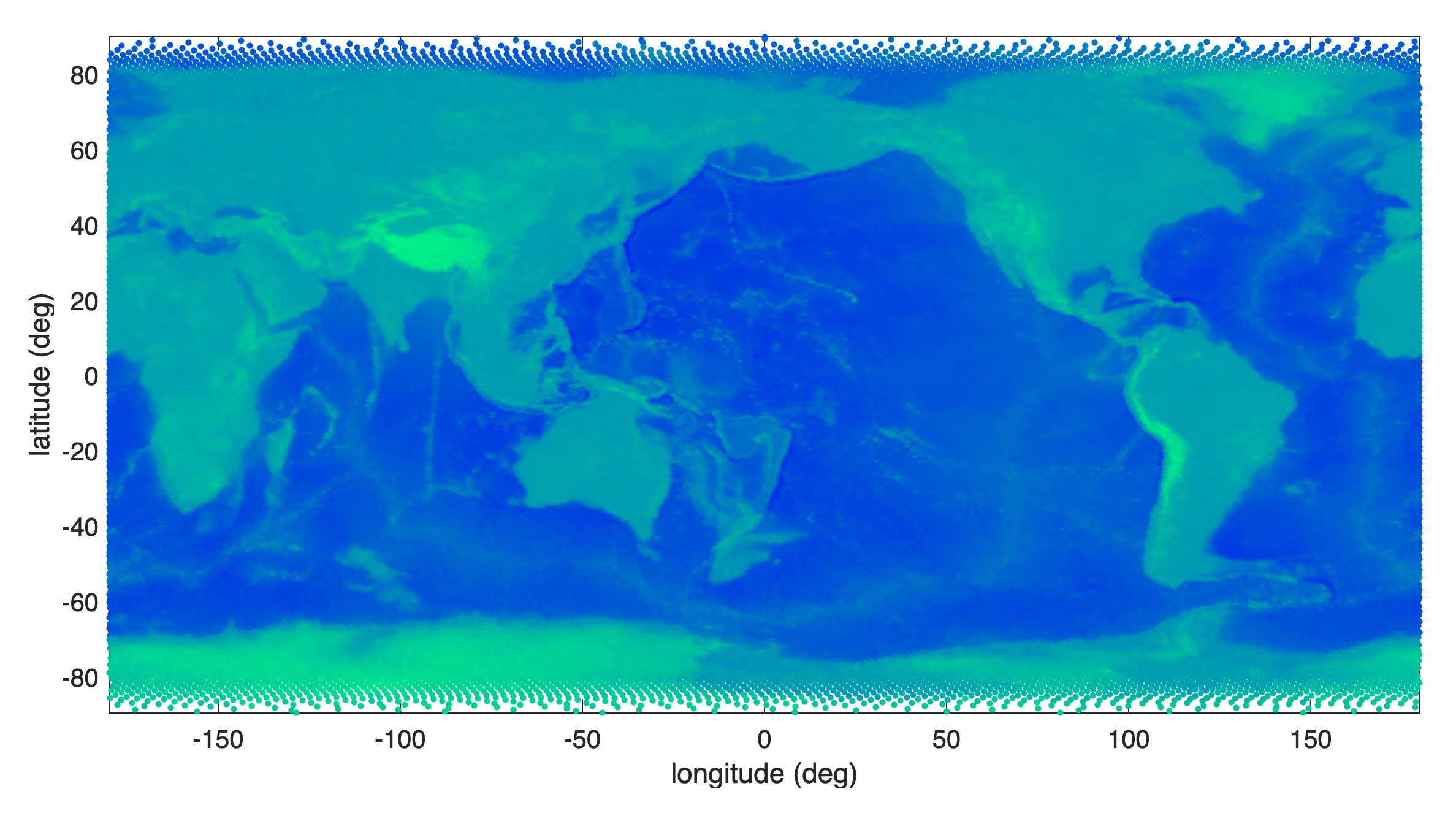}\caption{BM3D}\end{subfigure}\hfill
	\begin{subfigure}[t]{0.235\textwidth}\centering\includegraphics[width=\linewidth]{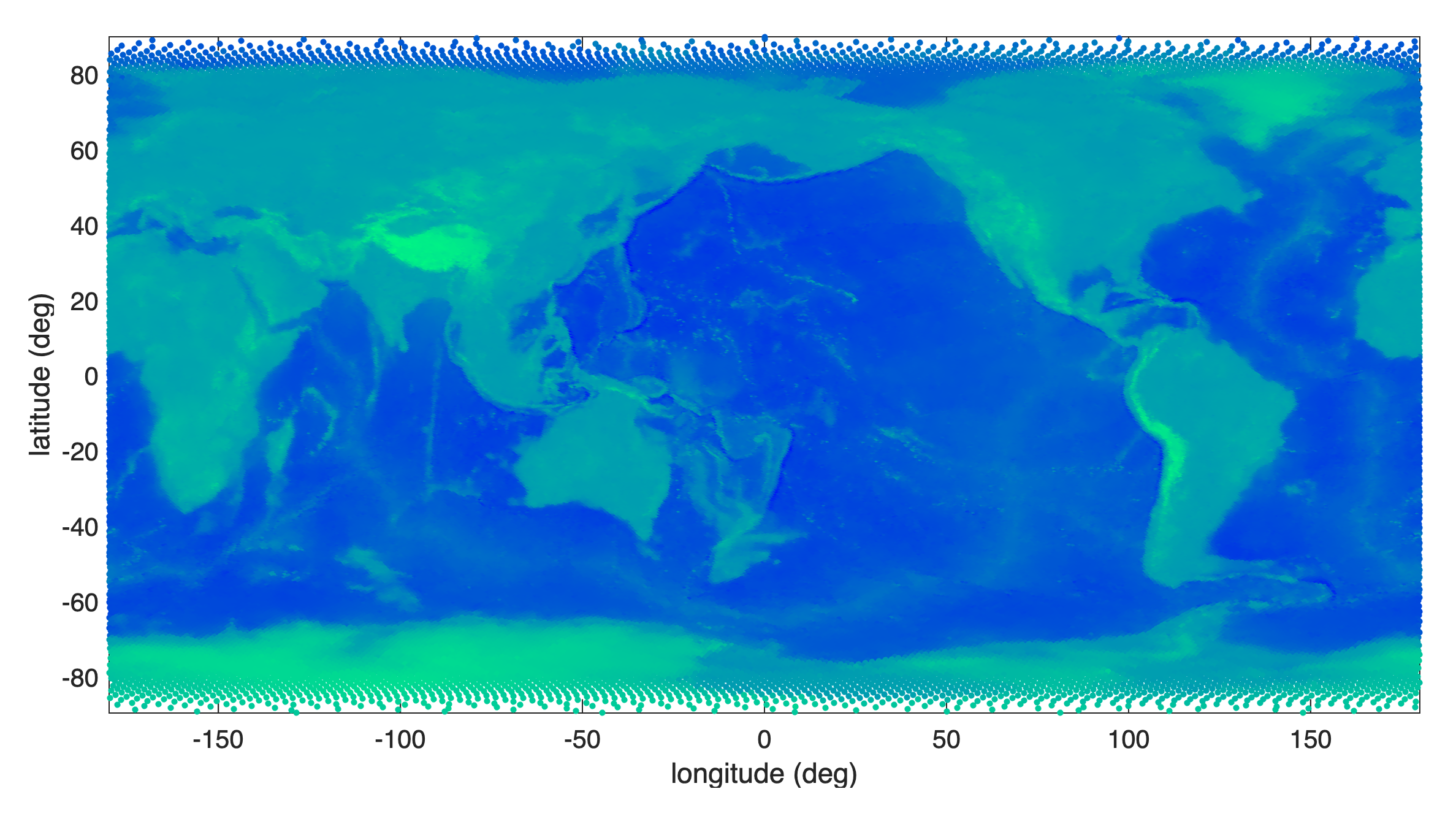}\caption{joint (ASFTV)}\end{subfigure}
	\\[3pt]
	\includegraphics[width=0.40\linewidth]{jr_colorbar.png}
	\caption{Denoising at $\varsigma=0.05$: ground truth, the noisy observation, the BM3D baseline, and the joint reconstruction.}
	\label{fig:res-den-panels}
\end{figure}

\begin{figure}[!htbp]
	\centering
	\begin{subfigure}[t]{0.235\textwidth}\centering\includegraphics[width=\linewidth]{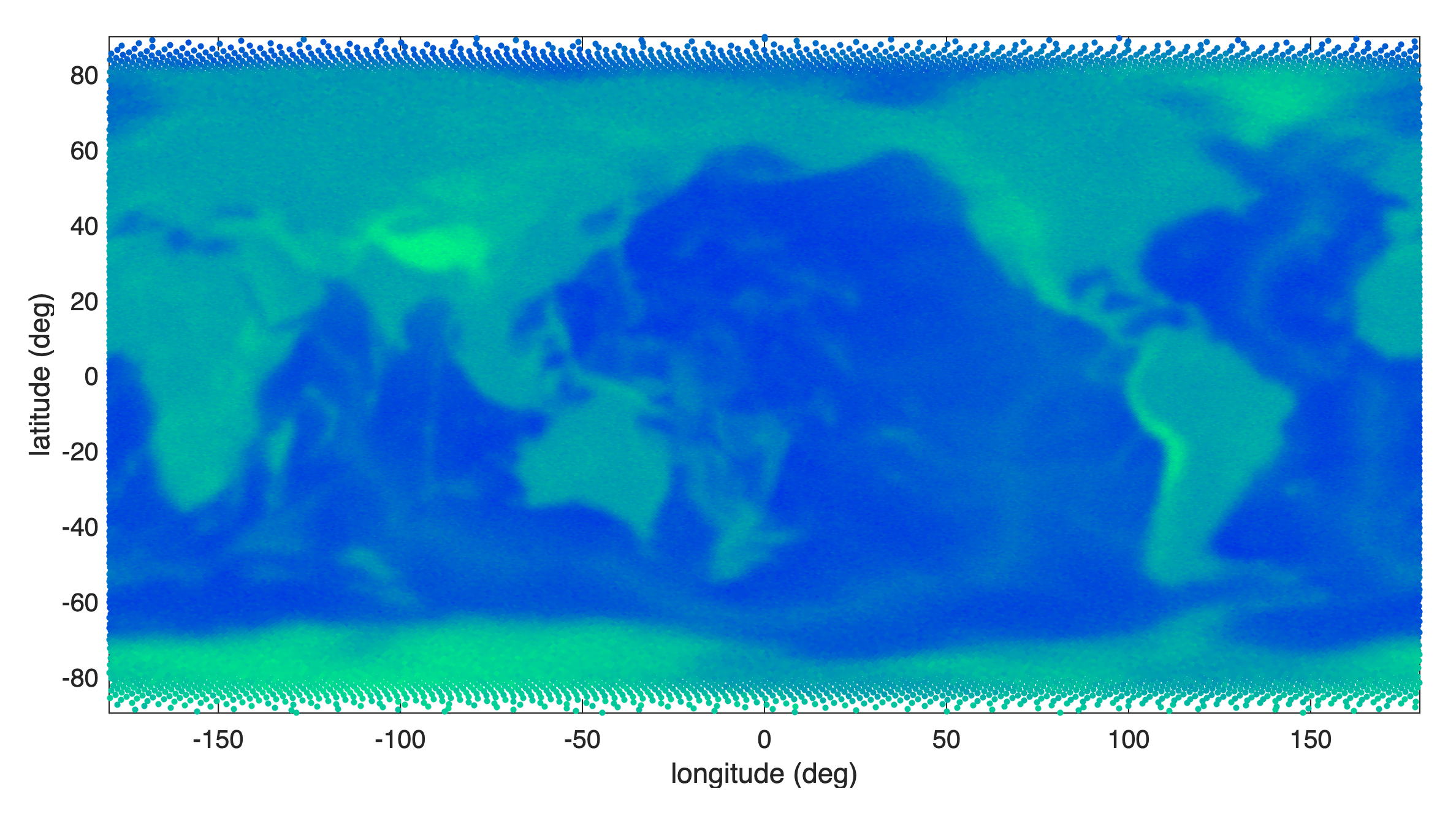}\caption{noisy observation}\end{subfigure}\hfill
	\begin{subfigure}[t]{0.235\textwidth}\centering\includegraphics[width=\linewidth]{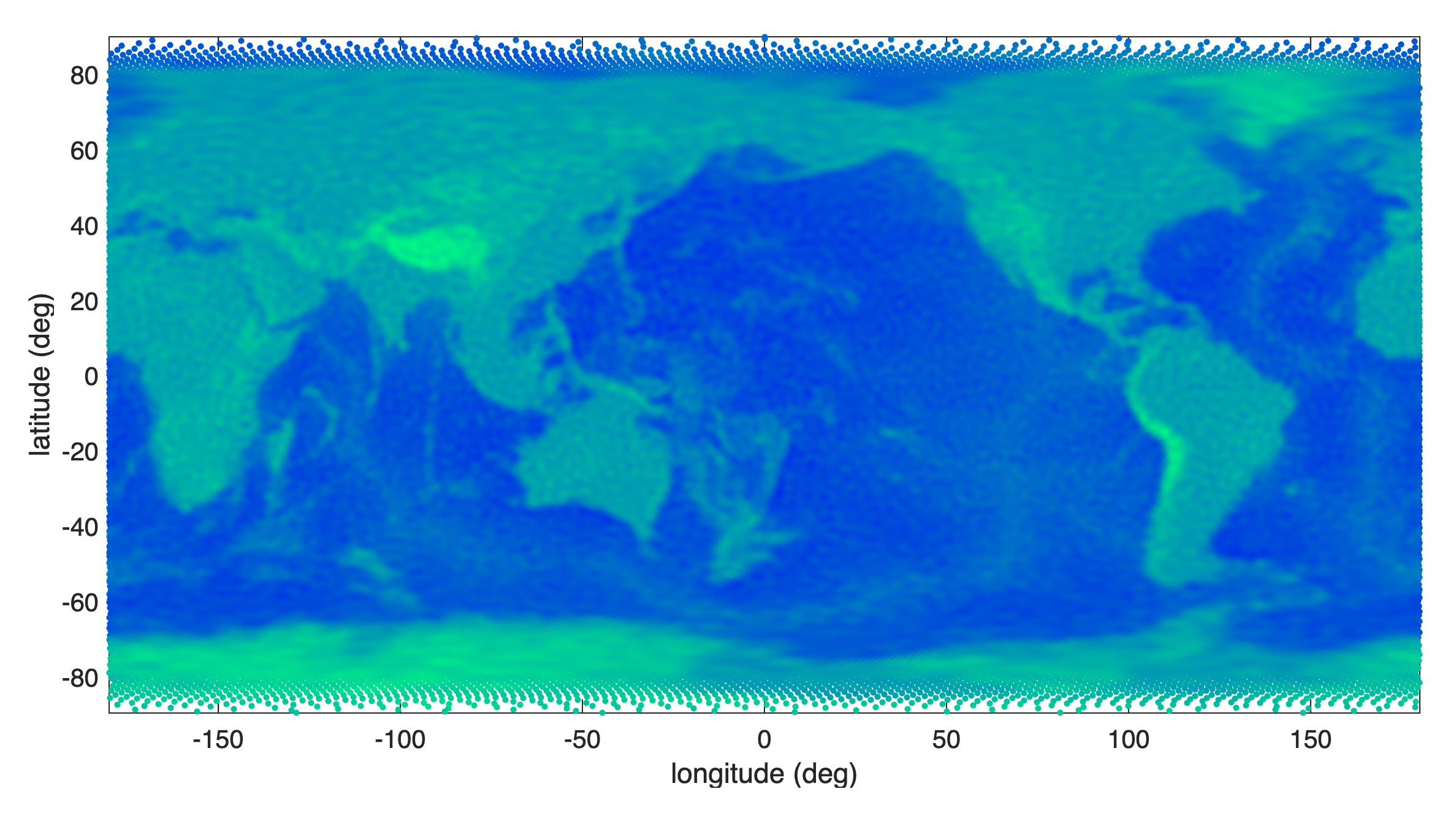}\caption{Tikhonov}\end{subfigure}\hfill
	\begin{subfigure}[t]{0.235\textwidth}\centering\includegraphics[width=\linewidth]{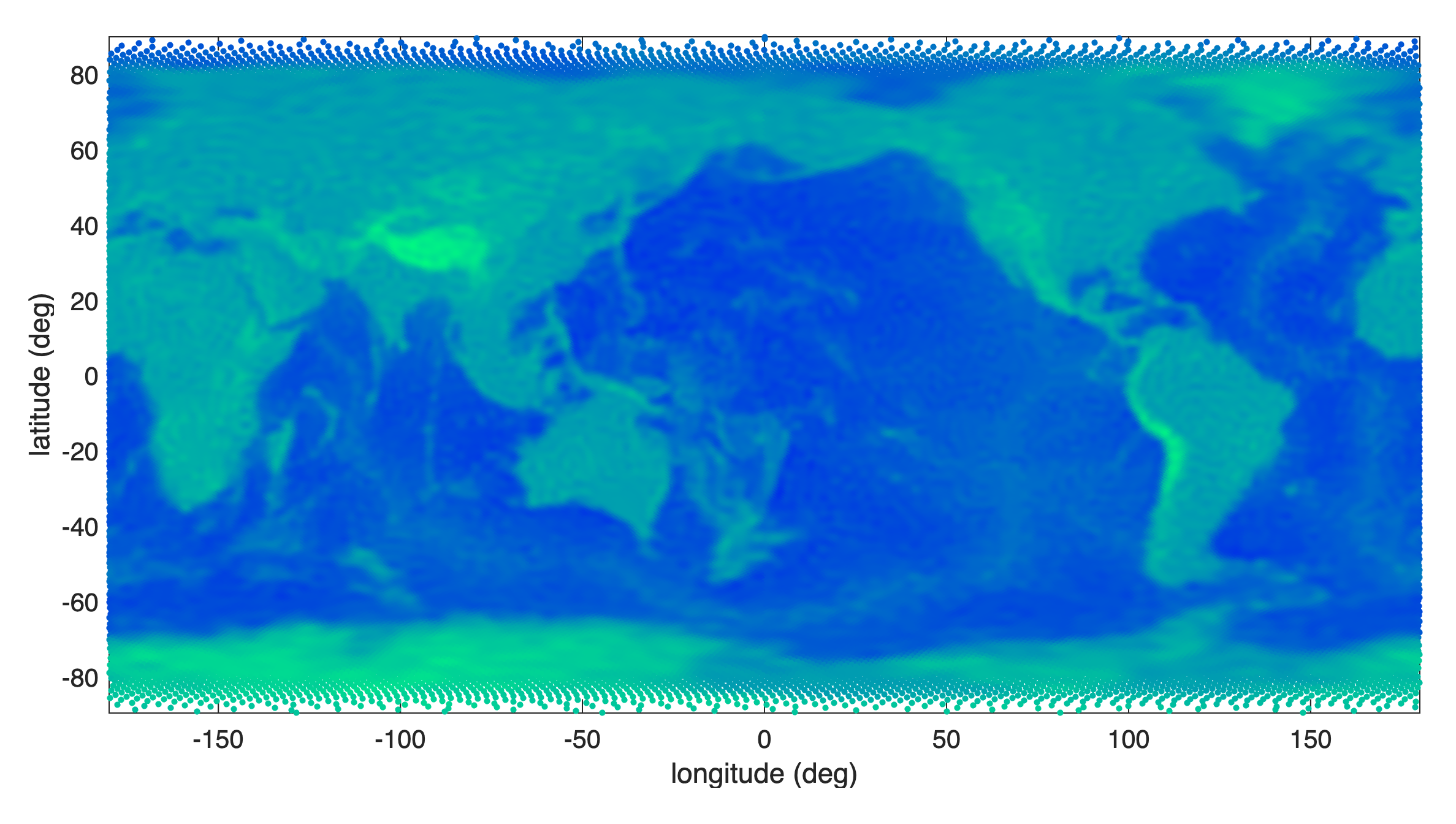}\caption{Tik+BM3D}\end{subfigure}\hfill
	\begin{subfigure}[t]{0.235\textwidth}\centering\includegraphics[width=\linewidth]{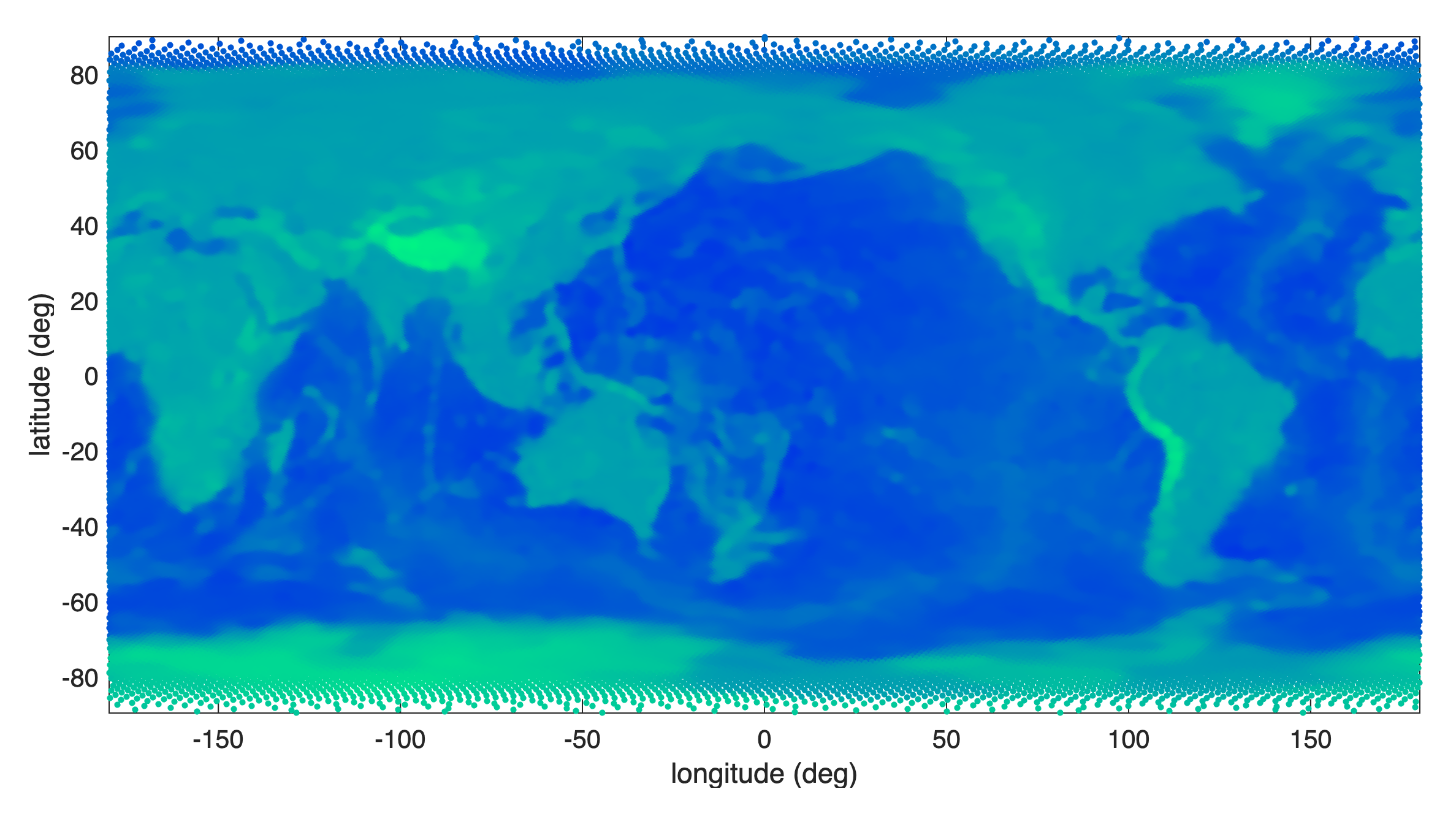}\caption{joint (ASFTV)}\end{subfigure}
	\includegraphics[width=0.40\linewidth]{jr_colorbar.png}
	\caption{Deblurring at $\varsigma=0.05$: blurred noisy observation, the Tikhonov baseline, the Tik+BM3D baseline, and the joint reconstruction.}
	\label{fig:res-deb-panels}
\end{figure}

\begin{figure}[!htbp]
	\centering
	\begin{subfigure}[t]{0.235\textwidth}\centering\includegraphics[width=\linewidth]{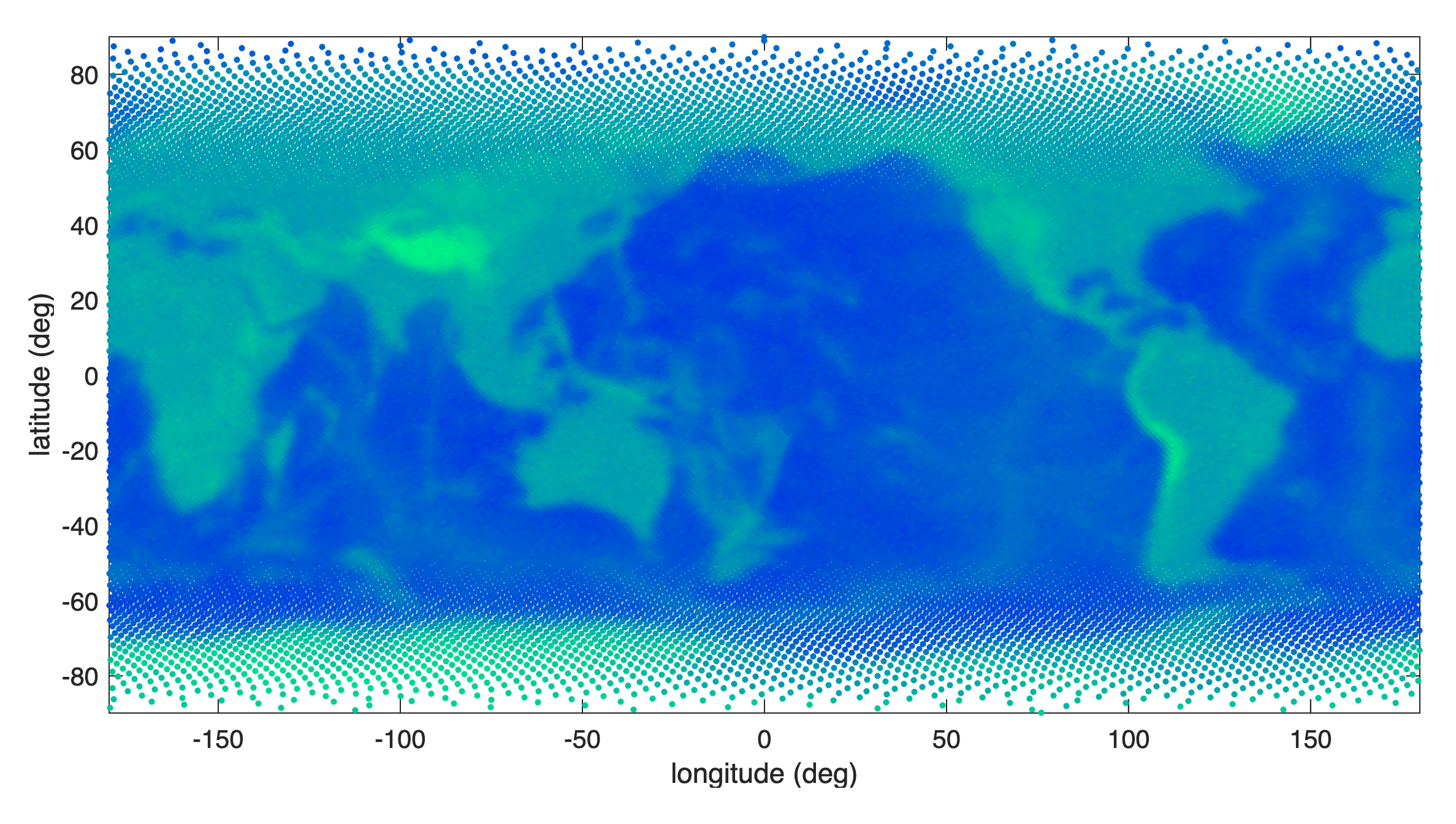}\caption{coarse observation}\end{subfigure}\hfill
	\begin{subfigure}[t]{0.235\textwidth}\centering\includegraphics[width=\linewidth]{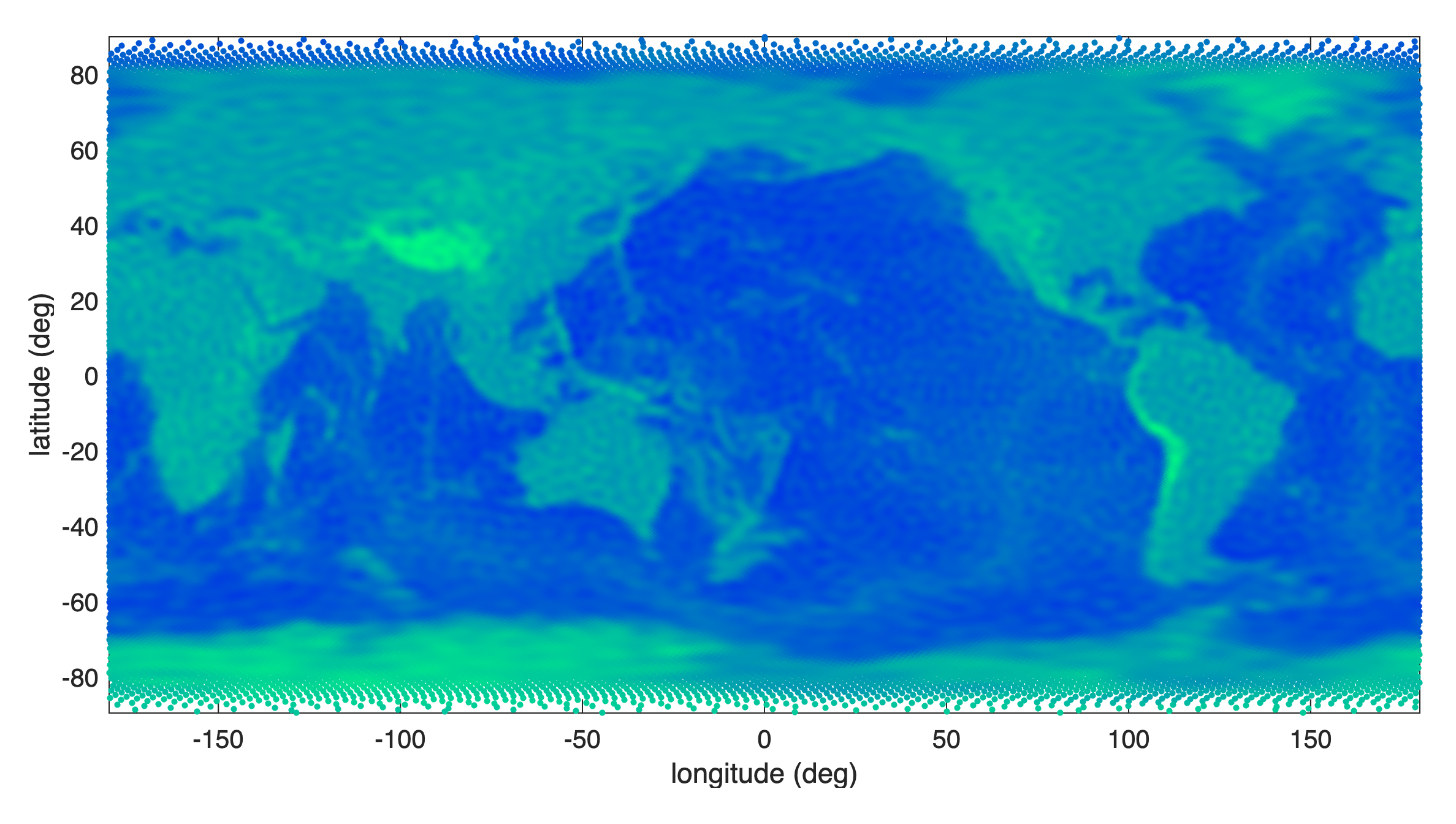}\caption{Tikhonov}\end{subfigure}\hfill
	\begin{subfigure}[t]{0.235\textwidth}\centering\includegraphics[width=\linewidth]{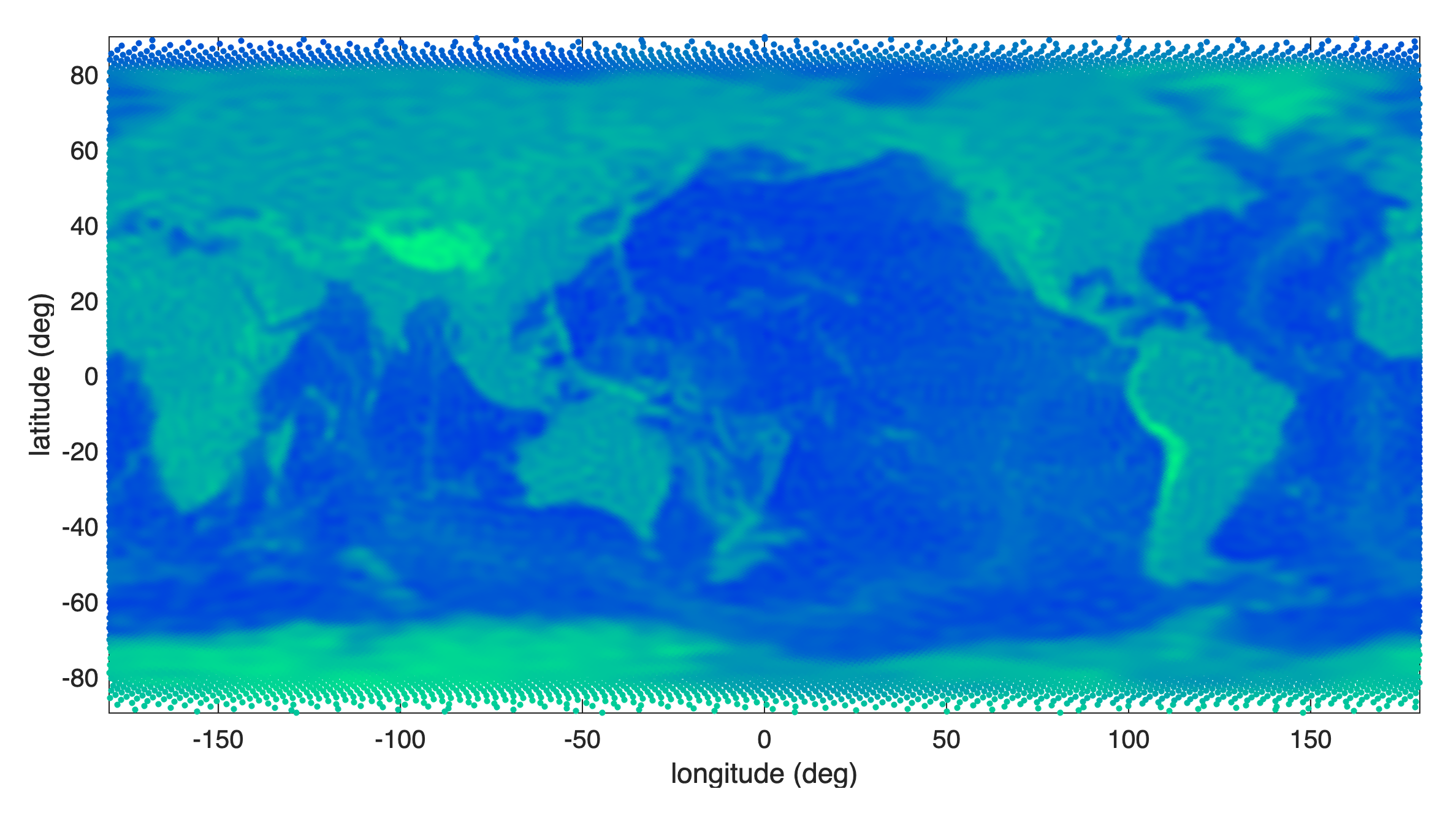}\caption{Tik+BM3D}\end{subfigure}\hfill
	\begin{subfigure}[t]{0.235\textwidth}\centering\includegraphics[width=\linewidth]{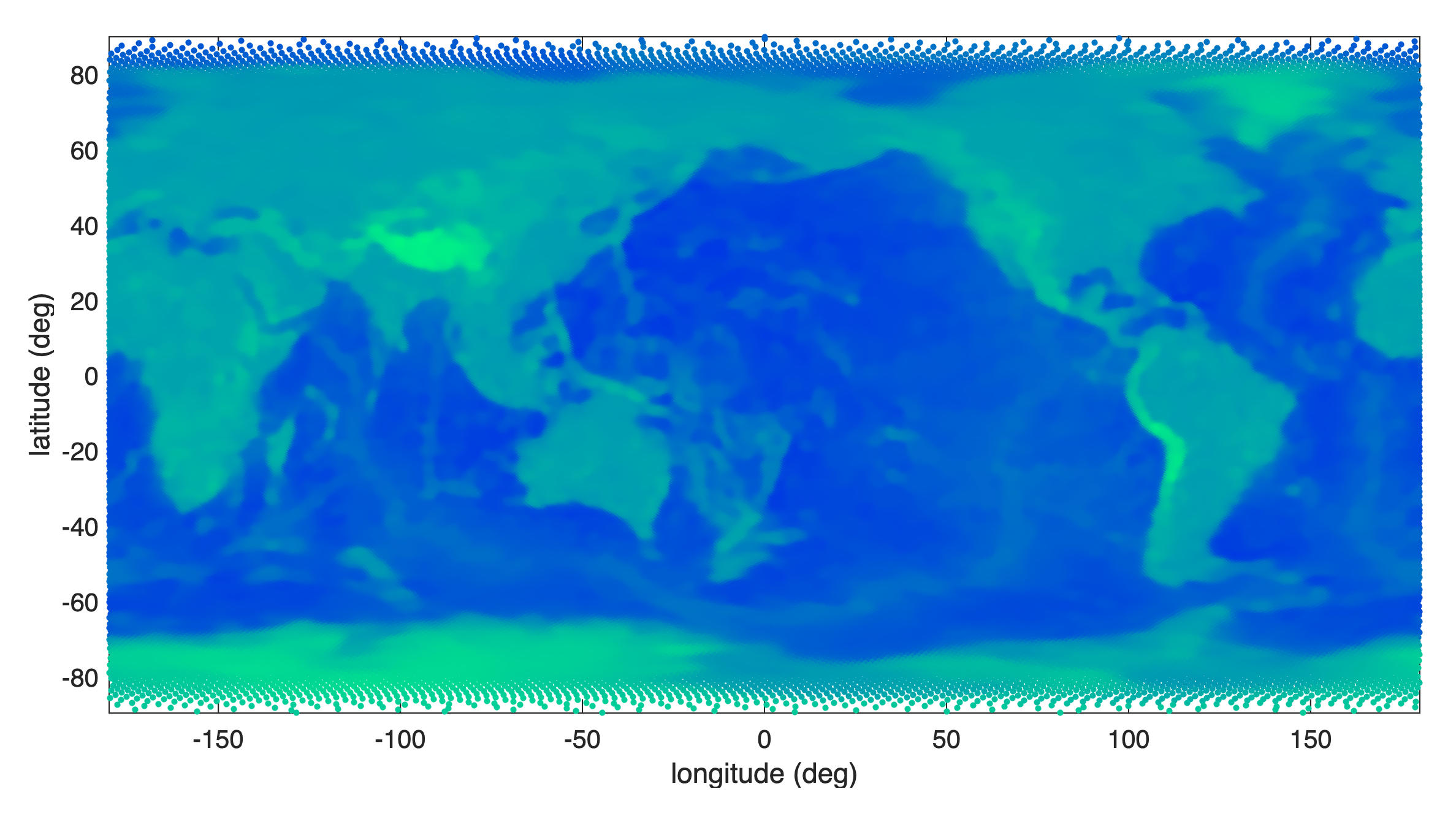}\caption{joint (ASFTV)}\end{subfigure}
	\includegraphics[width=0.40\linewidth]{jr_colorbar.png}
	\caption{Super-resolution at $\varsigma=0.05$: coarse blurred observation (on its own grid), the Tikhonov baseline, the Tik+BM3D baseline, and the joint reconstruction.}
	\label{fig:res-sup-panels}
\end{figure}

The main text shows the inpainting reconstructions. \Crefrange{fig:res-den-panels}{fig:res-sup-panels} show the reconstructions at $\varsigma=0.05$ for denoising, deblurring, and super-resolution.


\subsection{Restoration Results on the Standard Spherical Design}
\label{sec:supp-standard}

\Cref{tab:supp-std-snr} gives the comparison of \cref{sec:results} on the independently generated standard designs and is the source of the paired differences quoted there. It lists the classical baselines, both single-prior methods, the joint method, and the BM3D pipelines.

\begin{table}[!t]
	\centering
	\caption{Reconstruction SNR (dB) on the standard spherical design versus the noise factor $\varsigma$. For super-resolution the ``Observed'' column is the scaled backprojection $\alpha\mathbf A^*\mathbf f$; ``$+$BM3D'' is NN+BM3D for inpainting and Tik+BM3D for deblurring and super-resolution.}
	\label{tab:supp-std-snr}
	\small
	\resizebox{\textwidth}{!}{%
		\begin{tabular}{ll|cc|cc|c|cc}
			\toprule
			Task & $\varsigma$ & Observed & NN / Tik. & Framelet-only & TV-only & Joint & BM3D & $+$BM3D \\
			\midrule
			\multirow{7}{*}{Denoising} & 0.050 & 21.03 & -- & 23.38 & \underline{24.67} & \textbf{24.74} & 22.48 & -- \\
			 & 0.075 & 17.51 & -- & 20.81 & \underline{22.47} & \textbf{22.58} & 21.12 & -- \\
			 & 0.100 & 15.01 & -- & 19.03 & \underline{21.08} & \textbf{21.21} & 20.04 & -- \\
			 & 0.125 & 13.07 & -- & 17.73 & \underline{20.09} & \textbf{20.20} & 19.13 & -- \\
			 & 0.150 & 11.49 & -- & 16.74 & \underline{19.31} & \textbf{19.44} & 18.33 & -- \\
			 & 0.175 & 10.15 & -- & 15.98 & \underline{18.70} & \textbf{18.83} & 17.60 & -- \\
			 & 0.200 & 8.99 & -- & 15.46 & \underline{18.20} & \textbf{18.30} & 16.93 & -- \\
			\midrule
			\multirow{7}{*}{Inpainting} & 0.050 & 5.05 & 15.27 & 17.94 & \underline{20.38} & \textbf{20.54} & 7.62 & 18.95 \\
			 & 0.075 & 4.81 & 12.63 & 16.50 & \underline{19.10} & \textbf{19.27} & 7.62 & 17.75 \\
			 & 0.100 & 4.50 & 10.48 & 15.45 & \underline{18.17} & \textbf{18.33} & 7.63 & 16.57 \\
			 & 0.125 & 4.14 & 8.72 & 14.84 & \underline{17.44} & \textbf{17.59} & 7.66 & 15.45 \\
			 & 0.150 & 3.72 & 7.23 & 14.45 & \underline{16.85} & \textbf{16.98} & 7.67 & 14.43 \\
			 & 0.175 & 3.28 & 5.95 & 14.19 & \underline{16.36} & \textbf{16.47} & 7.66 & 13.48 \\
			 & 0.200 & 2.82 & 4.83 & 14.01 & \underline{15.93} & \textbf{16.05} & 7.62 & 12.61 \\
			\midrule
			\multirow{7}{*}{Deblurring} & 0.050 & 15.30 & 16.75 & 17.48 & \underline{17.81} & \textbf{17.83} & 16.32 & 17.19 \\
			 & 0.075 & 14.07 & 16.17 & 17.03 & \underline{17.41} & \textbf{17.42} & 16.13 & 16.56 \\
			 & 0.100 & 12.78 & 15.31 & 16.69 & \underline{17.08} & \textbf{17.10} & 15.89 & 15.92 \\
			 & 0.125 & 11.54 & 14.92 & 16.39 & \underline{16.81} & \textbf{16.82} & 15.63 & 15.43 \\
			 & 0.150 & 10.39 & 14.42 & 16.13 & \underline{16.57} & \textbf{16.58} & 15.34 & 14.91 \\
			 & 0.175 & 9.34 & 13.89 & 15.90 & \underline{16.35} & \textbf{16.36} & 15.02 & 14.49 \\
			 & 0.200 & 8.37 & 13.35 & 15.68 & \underline{16.15} & \textbf{16.17} & 14.70 & 14.05 \\
			\midrule
			\multirow{7}{*}{Super-resolution} & 0.050 & 15.23 & 16.50 & 17.14 & \underline{17.48} & \textbf{17.49} & 16.05 & 16.82 \\
			 & 0.075 & 15.18 & 15.72 & 16.64 & \underline{17.01} & \textbf{17.03} & 15.91 & 16.04 \\
			 & 0.100 & 15.12 & 14.73 & 16.24 & \underline{16.65} & \textbf{16.66} & 15.75 & 15.26 \\
			 & 0.125 & 15.05 & 14.26 & 15.89 & \underline{16.34} & \textbf{16.35} & 15.57 & 14.66 \\
			 & 0.150 & 14.95 & 13.64 & 15.59 & \underline{16.07} & \textbf{16.08} & 15.37 & 14.09 \\
			 & 0.175 & 14.85 & 13.04 & 15.32 & \underline{15.82} & \textbf{15.84} & 15.17 & 13.45 \\
			 & 0.200 & 14.73 & 12.29 & 15.07 & \textbf{15.59} & \underline{15.57} & 14.96 & 12.95 \\
\bottomrule
	\end{tabular}}
\end{table}

\clearpage

\bibliographystyle{siamplain}
\bibliography{references}

\end{document}

%% file: ASFTV_shared.tex
\usepackage{amssymb}
\usepackage{amsmath}
\usepackage{amsfonts}
\usepackage{mathtools}

\DeclareMathOperator*{\argmin}{arg\,min}

\DeclareMathOperator{\diag}{diag}

\usepackage{algpseudocode}

\usepackage{graphicx}
\usepackage{subcaption}
\graphicspath{{figures/}}
\usepackage{booktabs}
\usepackage{multirow}
\usepackage{enumitem}

\usepackage{bm}
\DeclareMathAlphabet{\mathpzc}{OT1}{pzc}{m}{it}
\usepackage{todonotes}

\newsiamthm{thm}{Theorem}
\newsiamthm{lem}{Lemma}
\newsiamthm{prop}{Proposition}
\newsiamthm{cor}{Corollary}
\newsiamthm{assump}{Assumption}
\newsiamthm{Def}{Definition}
\newsiamremark{rem}{Remark}
\newsiamremark{exmp}{Example}

\newcommand{\Llo}{\Lambda_{\mathrm{low}}}   
\newcommand{\Lhi}{\Lambda_{\mathrm{high}}}  

\newcommand{\dist}{\mathrm{dist}_{\mathbb S^2}}
\newcommand{\scap}{\mathrm{C}}

\headers{Adaptive spherical framelet-TV on nested spherical designs}{S. Neumayer, Y. Xiao, and X. Zhuang}

\title{Adaptive Spherical Framelet-TV Regularization on Nested Spherical Designs}

\makeatletter
\newcommand{\addauthnote}[1]{\stepcounter{footnote}%
  \protected@xdef\@thanks{\@thanks
    \protect\footnotetext[\the\c@footnote]{#1}}}
\newcommand{\authmark}[1]{\hbox{$\m@th^{#1}$}}
\newcommand{\sharedaffiliations}[2]{%
  \addauthnote{#1}\xdef\chemnitznote{\the\c@footnote}%
  \addauthnote{#2}\xdef\cityunote{\the\c@footnote}%
  \authmark{\@fnsymbol\chemnitznote}}
\newcommand{\bothaffiliations}[1]{%
  \addauthnote{#1}\edef\correspondingnote{\the\c@footnote}%
  \authmark{\@fnsymbol\chemnitznote,\@fnsymbol\cityunote,\@fnsymbol\correspondingnote}}
\newcommand{\cityuaffiliation}{\authmark{\@fnsymbol\cityunote}}
\makeatother

\author{Sebastian Neumayer\sharedaffiliations{Faculty of Mathematics, Chemnitz University of Technology, Reichenhainer Str. 39, 09126 Chemnitz, Germany (\email{sebastian.neumayer@mathematik.tu-chemnitz.de}, \email{yuchen.xiao@mathematik.tu-chemnitz.de}).}{Department of Mathematics, City University of Hong Kong, Tat Chee Avenue, Kowloon Tong, Hong Kong (\email{yc.xiao@my.cityu.edu.hk}, \email{xzhuang7@cityu.edu.hk}).}
\and Yuchen Xiao\bothaffiliations{Corresponding author.}
\and Xiaosheng Zhuang\cityuaffiliation}